\documentclass[10pt,english,reqno]{amsart}
\usepackage[T1]{fontenc}
\usepackage[latin9]{inputenc}
\usepackage[letterpaper, margin=4.1cm]{geometry}
\usepackage{verbatim} 
\usepackage{amsthm}
\usepackage{amssymb}
\usepackage{setspace}
\usepackage{enumerate}
\usepackage{fancyhdr}
\usepackage{xcolor}
\usepackage{cancel}
\usepackage{upgreek} 
\numberwithin{equation}{section}
\theoremstyle{plain}
\newtheorem{thm}{Theorem}[section]
\newtheorem{lem}[thm]{Lemma}
\newtheorem{prop}[thm]{Proposition}
\newtheorem{cor}[thm]{Corollary}
\newtheorem{claim}[thm]{Claim}
\newtheorem{rem}{Remark}[thm]

\theoremstyle{definition}

\theoremstyle{remark}

\newcommand{\ca}[1]{{\mathcal{#1}}}
\newcommand{\R}{\mathbb{R}}

\newcommand{\I}{\mathcal{I}(t)}
\newcommand{\LL}{\mathcal{L}}
\newcommand{\J}{\mathcal{J}(t)}

\newcommand{\Jap}[2]{\langle {#1}, {#2} \rangle}

\newcommand{\Q}{\boldsymbol{Q}}
\newcommand{\QQr}{\boldsymbol{Q}_{c,\rho}}

\newcommand{\Qc}{Q_c}
\newcommand{\Rc}{{R_{c}}}
\newcommand{\JJ}{\boldsymbol{J}}
\newcommand{\NN}{{\bf{N}}}
\newcommand{\T}{{\bf{T}}_{c,\rho}}
\newcommand{\D}{{\bf{D}}_{c,\rho}}
\newcommand{\G}{{\bf{G}}_{c,\rho}}

\newcommand{\dt}{\dfrac{d}{dt}}
\newcommand{\vv}{\boldsymbol{v}}

\newcommand{\bd}[1]{\boldsymbol{#1}}
\newcommand{\QQc}{\boldsymbol{Q}_{c}}
\newcommand{\vA}{\varphi_A}
\newcommand{\pB}{\psi_{A,B}}
\newcommand{\vB}{\varphi_B}
\newcommand{\zA}{\zeta_A}
\newcommand{\zB}{\zeta_B}
\newcommand{\QQrt}{\boldsymbol{Q}_{c(t),\rho(t)}}
\newcommand{\Qr}{Q_{c,\rho}}

\newcommand{\gar}{\varepsilon}
\newcommand{\Opg}{(1-\gar\partial_y^2)^{-1}}

\newcommand{\Lt}{\widetilde{\mathcal L}}
\newcommand{\Lz}{\widetilde{\mathcal L}_0}
\newcommand{\Qt}{\widetilde Q_{c,0}}

\newcommand{\bL}{\boldsymbol L}

\newcommand{\bv}{\boldsymbol v}
\newcommand{\bQ}{\boldsymbol Q}
\newcommand{\bT}{\boldsymbol T}
\newcommand{\bD}{\boldsymbol D}
\newcommand{\bJ}{\boldsymbol J}
\newcommand{\ip}[2]{\langle #1,#2\rangle}
\newcommand{\sech}{\operatorname{sech}}

\newcommand{\we}{\theta_1} 
\newcommand{\wu}{V_1}
\newcommand{\w}{(\we,\wu)}
\newcommand{\z}{z}
\newcommand{\zb}{z_1}
\newcommand{\zc}{z_2}
\newcommand{\et}{\upsilon} %
\newcommand{\etb}{\upsilon_1} 
\newcommand{\etc}{\upsilon_2} 

\makeatother

\usepackage{babel}
\addto\shorthandsspanish{\spanishdeactivate{~<>}}

\addto\captionsenglish{}
\addto\captionsenglish{}
\addto\captionsenglish{}
\addto\captionsenglish{}
\addto\captionsenglish{}
\addto\captionsenglish{}
\addto\captionsenglish{}
\addto\captionsspanish{}
\addto\captionsspanish{}
\addto\captionsspanish{}
\addto\captionsspanish{}
\addto\captionsspanish{}
\addto\captionsspanish{}
\addto\captionsspanish{}

\newcommand{\be}{\begin{equation}}
\newcommand{\ee}{\end{equation}}
\newcommand{\ba}{\begin{aligned}}
\newcommand{\ea}{\end{aligned}}
\newcommand{\bpm}{\begin{pmatrix}}
\newcommand{\epm}{\end{pmatrix}}

\newcommand{\ben}{\begin{enumerate}}
\newcommand{\een}{\end{enumerate}}

\usepackage{graphicx}
\usepackage[colorlinks=true]{hyperref}
\hypersetup{linkcolor=red,citecolor=blue,filecolor=dullmagenta,urlcolor=blue}

\title[Asymptotic stability of KBK solitary waves]{On asymptotic stability of abcd solitary waves: the Kaup-Broer-Kupershmidt case}

\author[Maul\'en]{Christopher Maul\'en}  
\address{
CI${}^2$MA \& Departamento de Ingenier\'ia Matem\'atica, Facultad de Ciencias F\'isicas y Matem\'aticas, Universidad de Concepci\'on, Concepci\'on, Chile.}
\email{chrismaulen@udec.cl}

\author[Mu\~noz]{Claudio Mu\~noz}  
\address{Departamento de Ingenier\'{\i}a Matem\'atica and Centro de Modelamiento Matem\'atico (UMI 2807 CNRS), Universidad de Chile, Casilla 170 Correo 3, Santiago, Chile.}
\email{cmunoz@dim.uchile.cl}

\thanks{Ch.Ma. was funded by the Deutsche Forschungsgemeinschaft (DFG, German Research Foundation) -- Project-ID 317210226 -- SFB 1283, and Chilean research grants ANID Exploration project 13220060 and FONDECYT 1231250. Cl.Mu. was partially funded by Chilean research grants FONDECYT 1231250 and Basal CMM FB210005.}


\begin{document}

\begin{abstract}
We consider the Kaup-Broer-Kupershmidt (KBK) model in one dimension and data in the second energy space $H^1\times H^2$. The KBK model represents one of the most relevant {\tt abcd} Boussinesq models \cite{Bous,BCS1,BCS2}, which describe Boussinesq type shallow water waves regimes under the influence of dispersion and large amplitude waves. Among these {\tt abcd}  models, KBK is characterized by parameters ${\tt b=d=c=0}$ and ${\tt a=-1}$, but also as one of the few integrable models in the large {\tt abcd} family. In this paper, our objective is to describe in detail the long time dynamics of nonlinear KBK waves for perturbations merely in the energy space. KBK has distinctive solitary waves with speeds $c\in (-1,1)$.  Angulo \cite{Angulo} showed the orbital stability of such waves in $L^2\times H^1$, assuming local well-posedness in $H^1\times H^2$.  In this paper we prove that these stable KBK solitary waves are asymptotically stable in a range $c\in (-1,c^{\ast\ast})$, for some $c^{\ast\ast}\sim 0.41$.  The proof involves the introduction of a new set of virial estimates specifically adapted to the KBK system in a moving setting. In particular, a  virial estimate with mixed variables and new in the abcd setting is considered to treat arbitrary scaling and shift modulations. Another new ingredient is the understanding of the corresponding linear matrix operator under mixed orthogonality conditions. 
\end{abstract}

\maketitle

\tableofcontents

\section{Introduction}

\subsection{Setting}
 This paper is concerned with the long-time dynamics of the Kaup--Broer--Kupershmidt (KBK) system posed on the real line:
 \begin{equation}
 \label{eq:KBK}
 \left\{ \begin{aligned}
 &\partial_{t}\eta+\partial_{x}(-\partial_{x}^{2}u+u+\eta u) =0,\\
 &\partial_{t}u+\partial_{x}\left( \eta+\frac{1}{2}u^{2} \right) =0,
 \end{aligned}\right.  \quad (t,x) \in \R \times \R.
 \end{equation}

Here $u=u(t,x)$ and $\eta=\eta(t,x)$ are real-valued unknowns representing, respectively, the horizontal fluid velocity and the free-surface elevation in a shallow-water, long-wave regime. The KBK system is an exceptional model that was introduced by Broer \cite{Broer1,Broer2} as a model of surface long waves, and by Kaup \cite{Kaup} and Kupershmidt \cite{Kauper} as an example of integrable model. It is a member of the larger family of {\tt abcd} Boussinesq models
\begin{equation}\label{boussinesq_0}
\begin{cases}
(1- {\tt b}\,\partial_x^2)\partial_t \eta  + \partial_x\!\left( {\tt a}\, \partial_x^2 u +u + \eta u \right) = 0 , \quad (t,x)\in \R\times\R, \\
(1- {\tt d}\,\partial_x^2)\partial_t u  + \partial_x\! \left( {\tt c}\, \partial_x^2 \eta + \eta  + \frac12 u^2 \right) = 0.
\end{cases}
\end{equation}
introduced by Bona, Chen and Saut \cite{Bous,BCS1,BCS2} as a systematic generalization of Boussinesq's original equations \cite{Bous} for two-dimensional (horizontal length and vertical depth) surface waves of an incompressible, irrotational fluid. The asymptotic expansion is controlled by the two small physical parameters
\[
\alpha := \frac Ah \ll 1, \quad \beta := \frac{h^2}{\ell^2} \ll 1, \quad \alpha \sim \beta,
\]
in which $A$ and $\ell$ denote the typical wave amplitude and wavelength and $h$ the constant depth; $\alpha$ measures the strength of nonlinearity, $\beta$ measures shallowness, and the balance $\alpha\sim\beta$ identifies the weakly nonlinear, weakly dispersive regime. The system \eqref{boussinesq_0} is the leading-order member of a hierarchy of Boussinesq-type models that includes higher-order systems derived in \cite{BCS1,BCL}. The KBK system corresponds to the choice ${\tt b=c=d=0}$, ${\tt a=-1}$ (the case in which all ``BBM-type'' regularizing terms vanish) while Boussinesq's original model is recovered as the Amick--Schonbek model \cite{Amick,Schonbek}, given by ${\tt a=b=c=0}$, ${\tt d=\frac13}$, which is structurally closer to the hyperbolic Saint-Venant system. These three regimes exhibit qualitatively distinct dynamics and require different analytic techniques.  Here we approach KBK system through its solitary waves.

\subsection{The {\tt abcd} models}

Our main goal in this work is to describe the long-time dynamics of the KBK system as part of the broader {\tt abcd} family. Interest in the {\tt abcd} Boussinesq-type equations \eqref{boussinesq_0} and in the foundational models of \cite{Bous,SR,BCS1,BCS2} has grown steadily over the past decades, largely because of how flexibly they capture nonlinear shallow-water phenomena. The original derivation in \cite{BCS1,BCS2} set out to revisit the work of Boussinesq \cite{Bous} and, under the simplest physically reasonable assumptions, to identify the widest class of shallow-water models consistent with the underlying free-surface Euler dynamics. At the first nontrivial order, this procedure yields \eqref{boussinesq_0}, which is already a fairly complex system and encodes a wide variety of regimes. Bona, Colin and Lannes \cite{BCL} gave a rigorous justification of the {\tt abcd} model starting from the free-surface Euler equations, together with extensions to higher dimensions, and sharper versions were later obtained by Alvarez-Samaniego and Lannes \cite{ASL}. Since then, these models have generated an extensive literature, and we refer the reader to \cite{BLS,BCL,LPS,Saut} and the references therein for detailed surveys. For the low-regularity Cauchy problem associated with \eqref{boussinesq_0} and its higher-dimensional generalizations, Saut and his collaborators \cite{SX,SX1,SWX} studied long-time existence for fully nonlinear Boussinesq systems. They isolated the small physical parameter $\varepsilon$ coming from the asymptotic expansion and proved well-posedness on time scales of order $1/\varepsilon$. Earlier, Schonbek \cite{Schonbek} and Amick \cite{Amick} dealt with the case ${\tt a=c=b=0}$, ${\tt d=\frac13}$, a version of the original Boussinesq system. Using parabolic regularization, they established global well-posedness under a non-cavitation condition, and, as far as we know, this is still the only large-data, global-in-time result for {\tt abcd} models outside neighborhoods of stable solitary waves. Linares, Pilod and Saut \cite{LPS} treated the higher-dimensional KdV--KdV regime $({\tt b=d=0})$ and obtained existence on time scales of order $\varepsilon^{-1/2}$, while further low-regularity progress is due to Burtea \cite{Burtea}. On the negative side, ill-posedness phenomena and blow-up criteria for the regime ${\tt b=1}$, ${\tt a=c=0}$ were obtained in \cite{CL}, building on the work of Bona and Tzvetkov \cite{BT}. This overview is necessarily brief; for a more comprehensive treatment, we refer the reader to the recent monographs and surveys by Klein and Saut \cite{KS0,KS1,KS2}.

The dynamics of solutions of \eqref{boussinesq_0} remains far from being fully understood, and constitutes a substantial analytic challenge given the diversity of admissible regimes. The large parameter region $({\tt a,b,c,d})$ produces qualitatively different behaviors, and a uniform statement valid across the entire family appears to be out of reach: the well-posedness theory of \cite{BCS1,BCS2} already does not cover all parameter values, and, as Boussinesq himself observed long ago, certain natural simplifications lead to ill-posed problems. It is therefore essential to keep in mind that not every reduction inside the {\tt abcd} family is physically admissible, in particular, the passage from a system to a scalar model frequently destroys well-posedness. In this sense, the {\tt abcd} models are intrinsically vector-valued. The most favorable regime is ${\tt a,c<0}$, in which local well-posedness holds and the natural energy space is $H^1\times H^1$.

Concerning long-time dynamics, much recent progress has focused on the so-called \emph{Hamiltonian generic} case \cite[p.\ 932]{BCS2},
\be\label{Conds2}
{\tt b,d} >0, \quad {\tt a,~c} <0, \quad {\tt b=d}.
\ee
Under \eqref{Conds2} it is classical \cite{BCS2} that \eqref{boussinesq_0} is globally well-posed in $H^s \times H^s$, $s\geq 1$, for small data, by virtue of the conserved energy
\be\label{Energy}
H[u ,\eta ](t):= \frac12\int \left( -{\tt a} (\partial_x u)^2 - {\tt c} (\partial_x \eta)^2  + u^2+ \eta^2 + u^2\eta \right)(t,x)\,dx.
\ee
In \cite{KMPP} the authors proved that, in the additional dispersive range $3({\tt a} +{\tt c}) + 2  < 8{\tt ac}$, every global small solution $(u,\eta)\in C(\R, H^1\times H^1)$ of \eqref{boussinesq_0}--\eqref{Conds2} satisfies
\[
\lim_{t \to \pm\infty}   \|(u,\eta)(t)\|_{(H^1\times H^1)(I(t))} =0,\qquad I(t):=\Big(-\tfrac{|t|}{\log^2 |t|},\tfrac{|t|}{\log^2 |t|}\Big).
\]
This decay of small solutions is a natural first step toward the asymptotic stability of more complex nonlinear {\tt abcd} waves. The result was subsequently sharpened in \cite{KM20}, where a larger range of {\tt abcd} parameters and a finer description of the decay regions were obtained. The 2D case has been recently considered in \cite{KM26}, introducing new ideas and methods. Similar ideas has proved fruitful for the decay of large data in other fluid models, such as the Zakharov--Kuznetsov and Kadomtsev--Petviashvili equations \cite{MMPP1,MMPP2}. More recently, the case of a variable bottom was treated in \cite{DGMMP}, improving all previously known small-data decay statements for Hamiltonian, sufficiently dispersive {\tt abcd} models.

The blow-up problem has been investigated by Bona and Chen \cite{BC} and by Bae and Granero-Belinch\'on \cite{BGB}: the former presents numerical evidence of possible blow-up in BBM--BBM systems, while the latter outlines a candidate scenario leading to singularity formation. To date, no blow-up theorem starting from information solely on the initial data is available.

\subsection{{\tt abcd} solitary waves}

In many dispersive models, particular solutions occupy a privileged role because of the \emph{soliton resolution conjecture}, which predicts that, generically, large solutions decompose at large times into a finite superposition of coherent structures plus a dispersive remainder. The {\tt abcd} family is no exception, and the existence and dynamical behavior of its simplest solutions---namely, vector-valued traveling profiles known as \emph{solitary waves}---together with their orbital and asymptotic stability properties, has been the subject of an active line of research. As one would expect, both the existence theory and the stability picture depend strongly on the parameters $({\tt a,b,c,d})$, with some regimes considerably more favorable than others. Of particular interest is the Hamiltonian regime ${\tt b=d}$, in which stable solitary waves are known to exist \cite{BCL0,CNS1,CNS2,HSS,Oliveira}.

The construction in \cite{BCL0} produces ground-state solitary waves of the form
\begin{equation}\label{eq:QQ}
\begin{aligned}
(\eta, u) (t,x) = \Q_c(t,x)=(R_c, Q_c)(x-ct -x_0), \quad x_0\in\mathbb R, \quad |c|<1.
\end{aligned}
\end{equation}
where the profiles $(R_c,Q_c)$ are smooth, decay to zero at infinity, and admit a variational characterization. They proved the existence of nontrivial ground states $(R_c, Q_c)\in H^1\times H^1$ in the regime
\[
{\tt a},\, {\tt c} <0, \quad {\tt b=d}, \quad | c|<c_0,\quad c_0 := \begin{cases} \min\{1,\sqrt{\tt ac}\} , & {\tt b} \neq 0, \\ 1, & {\tt b}=0. \end{cases}
\]
Their argument is delicate and combines elliptic regularity theory with constrained minimization on suitably chosen admissible manifolds. Further existence results for {\tt abcd} solitary waves can be found in \cite{CNS1,CNS2,Oliveira}. While these waves are not explicit in general, several distinguished cases admit closed-form expressions; for example \cite{HSS}, when $c=0$ and ${\tt a=c}<0$ one has
\[
\begin{aligned}
(R_0, Q_0)(x):=&~ {} \left( -Q \left(\frac{x}{\sqrt{| {\tt a} |}}\right) , \sqrt{2}\, Q \left(\frac{x}{\sqrt{| {\tt a} |}}\right)   \right), \\
 Q(x): =&~ {} \frac{3}{2\cosh^2 \big(\frac x2\big)}, \qquad Q>0 ~\hbox{ $H^1$ solution of }~ Q''-Q + Q^2=0,
\end{aligned}
\]
which yields an {\tt abcd} standing wave; we refer to \cite{HSS} for additional explicit profiles and a thorough analysis of their linear and nonlinear stability. Recently, the dynamics of {\tt abcd} solitary waves over a slowly varying uneven bottom has been investigated in \cite{DGMMP2}, demonstrating that these structures are robust enough to survive small topographic perturbations.

\subsection{Advances on the asymptotic stability of Boussinesq's solitary waves}

The asymptotic stability of solitary waves in Boussinesq-type models has seen substantial progress in recent years. The pioneering work in this direction is due to Pego and Weinstein \cite{PW2}, who established the linear asymptotic stability of various Boussinesq-type waves in the vicinity of the KdV regime. We highlight two recent developments most directly relevant to the present paper. The first concerns the fourth-order $\phi^4$ model
\begin{equation}\label{eq:WCH}
\partial_t^2 \phi+\partial^2_x \left( \partial^2_x \phi+ \phi-\phi^3 \right)=0, \quad (t,x)\in \R^2,
\end{equation}
 with $\phi=\phi(t,x)$ real-valued, which generalizes the classical $\phi^4$ field theory and serves as the dispersive counterpart of the parabolic Cahn--Hilliard equation. In our previous work \cite{MaMu}, we proved both orbital and asymptotic stability of the associated kink for arbitrary perturbations in the energy space. Rewritten as a $2\times 2$ system, \eqref{eq:WCH} admits kink solutions of the form
\be\label{eq:H_c}
{\boldsymbol{H}_c}=(H_c,-cH_c)(x-ct-x_0), \quad c\in\R, \quad x_0\in\R,
\ee
 where $\pm H_c$ solves the ODE
\[
 H''_c+(c^2+1)H_c-H_c^3 =0,\quad H_c(\pm\infty) =\pm \sigma= \pm\sqrt{1+c^{2}}. 
\]
Equivalently, $H_c$ is a rescaled $\phi^4$ kink:
\[
H_c(x)=\sigma H(\sigma x), \quad H(x) =\tanh \left(\frac{x}{\sqrt{2}}\right).
\]
The orbital and asymptotic stability of this kink can be stated as follows.

\begin{thm}[\cite{MaMu}]\label{4thphi4}
 Let $\bd{H}$ denote the kink introduced in \eqref{eq:H_c}, and let $\bd{E_H}$ be the natural energy space. There exists $\delta>0$ such that, whenever the initial datum $\bd{\phi^{in}}$ satisfies $\|\bd{\phi^{in}}-\bd{H}\|_{\bd{E_H}}<\delta$, there exists a unique global solution $\bd{\phi}\in C(\R, \bd{E_{H}})$ of the system associated to \eqref{eq:WCH} with $\bd{\phi}(0)=\bd{\phi^{in}}$, together with a $C^1$ shift $\rho:\R\to\R$, such that, for every bounded interval $I\subset\R$,
\begin{equation}\label{AS4}
\lim_{t\to\pm\infty} \|\bd{\phi}(t,\cdot +\rho(t))-{\bf H} \|_{L^\infty(I)}=0.
\end{equation}
\end{thm}
The distinguishing feature of \eqref{AS4} is the careful treatment of the shift instability that arises from working with general (non-symmetric) initial data. Theorem~\ref{4thphi4} is established via a new family of virial identities tailored to the kink. At the linearized level only shift modulations need to be controlled: scaling modulations are forbidden, since the rescaled kink would carry infinite energy. The virial functionals employed are extensions of those introduced for the Good Boussinesq model in \cite{MPP} to study the decay of small solutions.

The second example concerns the solitary waves of the generalized Good--Boussinesq (GB) model on the real line,
\begin{align}
 \partial_t^2 \phi+\partial^4_x \phi-\partial^2_x \phi+\partial_{x}^2(|\phi|^{p-1}\phi)=0, \label{eq:GB}
\end{align}
with subcritical power nonlinearity $1<p<5$ and data in the energy space $H^1\times L^2$. This model admits a one-parameter family of solitary waves with speeds $c\in (-1,1)$. After rewriting \eqref{eq:GB} as a $2\times 2$ system, the solitary waves take the explicit form
	\begin{equation}\label{eq:QQ_GB}
	\begin{aligned}
	\Q_c(t,x)=(Q_c, -cQ_c)(x-ct -x_0), \quad x_0\in\mathbb R, \quad |c|<1.
	\end{aligned}
	\end{equation}
	Here,
	\[
	Q_c(x)=\gamma^{\frac{2}{p-1}}Q(\gamma x),\quad \gamma=\sqrt{1-c^2},\quad 	Q(x)=\left(\frac{p+1}{2\cosh^{2}\left(\frac{p-1}{2}x\right)}\right)^{1/(p-1)}.
	\]
Bona and Sachs \cite{Bona-Sachs} proved orbital stability of these waves whenever $1<p<5$ and $(p-1)/4<c^2<1$, leaving open the question of asymptotic stability; a problem that has remained unresolved since 1988. As a partial answer, one of the present authors \cite{Mau} exhibited an odd--even submanifold of the energy space on which the unstable standing wave ($c=0$) becomes asymptotically stable, for $p\geq 2$. In \cite{MaMu2}, we proved asymptotic stability of stable GB solitary waves in the full energy space, for every $2\leq p<5$ and every speed $|c|>c_+(p)\geq \sqrt{(p-1)/4}$. More precisely:

\begin{thm}[\cite{Mau,MaMu2}]\label{MTGB}
 Let $2\leq p< 5$. Then:
\begin{itemize}
\item[\rm (i)] At zero speed, there exists an odd--even submanifold of the energy space on which the (otherwise unstable) standing wave $\Q_0$ is asymptotically stable.
\item[\rm (ii)] There exists a threshold speed $c_+(p)$ with $\sqrt{(p-1)/4}\leq c_+(p)<1$ such that, for every $c_+(p)<|c|<1$, the soliton $\Q_c$ given by \eqref{eq:QQ_GB} is asymptotically stable.
\end{itemize}
\end{thm}

The proof of Theorem~\ref{MTGB} relies on a new family of virial estimates tailored to the GB system in a moving frame. Unlike the fourth-order $\phi^4$ setting, both shift and scaling instabilities are now present, and in particular a virial estimate involving mixed variables is required to absorb arbitrary scaling and shift modulations. Another novelty is the spectral analysis of the corresponding matrix linear operator under mixed orthogonality conditions, a feature that was absent in the previous Boussinesq-type works. The flexibility of these virial techniques has subsequently been exploited to attack the substantially more delicate weakly dispersive nonlinear Dirac models \cite{HMM1,HMM2}, where we established local decay of small solutions both in 1D and 3D and in the massless and massive cases. Recently \cite{BCSM2026}, the asymptotic stability in Theorem~\ref{MTGB} has been obtained for the full range of speeds. 

The present paper addresses the asymptotic stability of {\tt abcd} solitary waves in their natural energy space. By \emph{asymptotic stability in the energy space} we mean that, on every bounded spatial window, the local $L^2\times H^1$ distance between the solution and a modulated solitary wave converges to zero as $t\to+\infty$. Compared with the dispersive models discussed above, the {\tt abcd} setting is considerably more demanding: the system is fully coupled, and instead of a single canonical virial identity one has, depending on the values of $({\tt a,b,c,d})$, a whole family of admissible virial identities, none of which is sharp \cite{KMPP}. As we explain below, the most favorable representative of the family for our purposes is the KBK system \eqref{eq:KBK}.

\subsection{KBK solitary waves, integrable structure, and Angulo's orbital stability}
The KBK system has been the subject of an active mathematical literature, in particular concerning the existence and long-time dynamics of its solitary waves; the analysis of the latter in the natural energy space $L^2\times H^1$ has proved to be highly nontrivial. On the favorable side, KBK enjoys a rich structure: it is locally well-posed, completely integrable, and admits a Hamiltonian formulation,
 \[
 \begin{aligned}
 \eta_{t}=-\partial_{x}\frac{\delta H}{\delta u}, \quad u_{t}=-\partial_{x} \frac{\delta H}{\delta \eta}.
 \end{aligned}
 \]
 where the Hamiltonian $H$ and the momentum $P$ are given by
 \begin{equation}\label{Hamiltonian}
{H}[\eta,u]=\frac12 \int [\eta^2+(\partial_{x}u)^{2}+(1+\eta)u^{2}]\,dx,
\quad P[\eta,u]=  \int \eta u\,dx.
\end{equation}
Compared with the energy \eqref{Energy} of the Hamiltonian regime treated in \cite{KMPP}, the functional $H$ here is weaker: it does not directly control the $H^1\times H^1$ norm. To compensate for this loss of coercivity, Angulo \cite{Angulo} exploited the integrability of KBK to exhibit a third conserved quantity,
 \begin{equation}\label{I_3}
 \begin{aligned}
 I_{3}(\eta,u)=&\int \big[4(\partial_{x}^{2} u)^{2}+8(\partial_{x} u)^{2}+4 u^{2}+4(\partial_x \eta)^{2}+4\eta^2+6u^{2}(\partial_{x} u)^{2} \\
 & \quad \quad -16 \eta u \partial_{x}^{2} u-4\eta (\partial_{x} u)^{2}+10 \eta u^{2}+2\eta^{3}+u^{4} +6\eta^{2} u^{2}+\eta u^{4}\big],
\end{aligned}
 \end{equation}
 which he used to establish local and global well-posedness in $H^1\times H^2$ in a neighborhood of the solitary wave; the conservation of \eqref{I_3} is decisive at the global stage, since \eqref{Hamiltonian} alone does not control the $H^1\times H^1$ norm. By means of a suitable diagonalization of the linearized operator at the solitary wave, Angulo also proved $L^2\times H^1$ orbital stability of the KBK solitary waves for data in $H^1\times H^2$.

 Following \cite{Angulo}, KBK traveling waves take the form \eqref{eq:QQ}, with profiles $(R_c,Q_c)$ satisfying the nonlinear coupled system
\begin{equation}\label{eq:soliton_eq}
\begin{aligned}
-Q_c''+\Qc (\Rc +1)-c\Rc =0, \quad \Rc -c \Qc+\frac12 \Qc^2=0,
\end{aligned}
\end{equation}
or equivalently, after eliminating $R_c$, the scalar elliptic equation $-Q_c''+(1-c^{2})\Qc+\tfrac{3c}{2}\Qc^{2} -\tfrac12 \Qc^{3}=0$. Modulo translations, this equation admits the explicit family of solutions
\begin{equation}\label{eq:scaling_Q}
\begin{aligned}
& \Qc(s)=\frac{2(1-c^{2})}{\cosh(\sqrt{1-c^{2}}s)-c},\\
&  \Rc(s)= 
\frac{2(1-c^2)(c\cosh(\sqrt{1-c^{2}}s)-1)}{(\cosh(\sqrt{1-c^{2}}s)-c)^2}. 
\end{aligned}
\end{equation}
Note that $Q_c$ is well-defined only in the range $c\in(-1,1)$. Despite the apparent simplicity of these expressions, the family $(Q_c)_{c\in(-1,1)}$ does not obey a single rescaling law, and a unified treatment is not available: one is forced to distinguish a ``simple'' regime $c\leq 0$, in which the solitary waves behave essentially as KdV-like profiles, from a substantially more delicate regime $c>0$, in which the waves enter a degenerate limiting process as $c\nearrow 1$ and exhibit increasingly intricate dynamics. The boundary case $c$ close to $1$ is of independent interest and has been studied in \cite{DGM}. A detailed numerical analysis of the 2D KBK case has been recently carried out in \cite{GKSS}, showing that KBK waves have an unprecedented long time behavior.

\subsection{Main result}  Our principal result is the local-in-space asymptotic stability, in the $L^2\times L^2$ topology, of KBK solitary waves under perturbations of regularity $H^1\times H^2$, and for speeds in the interval $-1<c<c^{\ast\ast}$, for some positive number $c^{\ast\ast}$.

\begin{thm}[{\rm Asymptotic stability of KBK solitary waves}]\label{MT}
There exists $c^{\ast\ast}\in (0,1)$ such that, for all $c\in(-1,c^{\ast\ast})$, the following holds. Fix $x_0\in\R$, and let $\Q_c$ denote the solitary wave introduced in \eqref{eq:QQ}. There exist constants $C_0,\delta_0>0$, depending only on $c$, such that the following holds for every $\delta\in(0,\delta_0)$. If the initial datum $(\eta_0, u_0)\in H^1\times H^2$ satisfies
\be\label{eq:small}
\| (\eta_{0},u_{0})- \Q_c(0,\cdot)\|_{L^2\times H^1}<\delta,
\ee
then the unique solution $(\eta,u)\in C(\R_+, H^1\times H^2)$ of \eqref{eq:KBK} with initial data $(\eta_0,u_0)$ is globally bounded in $L^2\times H^1$, and there exist a limiting speed $c_+\in (-1,1)$ with $|c_+-c|\leq C_0\delta$ and a $C^1$ shift $\rho:\R_+\to\R$ such that, for every bounded interval $I\subset\R$,
\begin{equation}\label{AS}
\lim_{t\to +\infty} \left\| (\eta,u) (t,\cdot + \rho(t))- {\bf Q}_{c_+}\right\|_{(L^2 \times L^2)(I)}=0.
\end{equation}
\end{thm}

Theorem~\ref{MT} asserts that any small $L^2\times H^1$-perturbation of a KBK solitary wave persists for all positive times and converges, on every bounded window, to a (possibly different) solitary wave with a slightly modulated speed. The result holds in the explicit range $c\in(-1, c^{\ast\ast})$ with $c^{\ast\ast}\approx 0.41327$, in which the coercivity argument of Section~\ref{Sec:6} produces a uniform positivity threshold $C_1=C_1(c)>0$ for the matricial virial form (see Lemma~\ref{lemy2p2} and \eqref{cstarstar-numeric} below for further details). This result is in agreement with several numerical and theoretical results indicating that at higher speeds instability results hold, see \cite{DGM}. The proof relies on a unified treatment of the entire range $c\in(-1, c^{\ast\ast})$: both orthogonality conditions generated by the modulation parameters (translation $\rho$ and scaling $c$) are simultaneously active, and the coercivity is reduced to the positivity of an explicit rank-2 perturbation $\mathcal M(c)$ of the rescaled scalar operator $\widetilde{\mathcal L}_0$, whose positivity threshold is determined and verified numerically (cf.\ Section~\ref{sec:strategy} below).
 To our knowledge, no statement of this kind was previously available for KBK waves with positive speeds, nor for any other solitary wave in the {\tt abcd} family.
For speeds $c\in(-1,-\frac12)$, asymptotic stability of KBK solitary waves was recently obtained in \cite{ZGX} by means of a Liouville property for the limit profile, in the spirit of Martel and Merle \cite{MM1,MM2}. The condition $c<-\frac12$ is needed there to ensure the positivity of a virial quadratic form; in our case this pointwise condition is replaced by the spectral condition on $\mathcal M(c)$, which allows us to reach also the range $c\in[-\frac12,c^{\ast\ast})$. Theorem~\ref{MT} is sharp for this strategy in two aspects: $(a)$ no convergence in $L^2(\R)$ is possible; and $(b)$ $c^{**}$ is optimal for this strategy. Indeed, the upper bound $c^{\ast\ast}$ on the speed is tied to the present Weinstein-type strategy and cannot be improved without using a refined set of orthogonality conditions or different method (notice that the spectral stability holds for $c$ larger).

\subsection{Rewriting of the problem} 

 Let $\bd\eta=(\eta,u)$ be a solution of \eqref{eq:KBK}, and let $c=c(t)\in(-1,1)$ and $\rho=\rho(t)\in\R$ be modulation parameters governing scaling/speed and translation, to be determined at a later stage. For the moment we only retain the restriction $c(t)\in(-1,1)$ for all $t$. Set
\begin{equation}\label{v_u}
(\eta,u)(t,x):= (\tilde\eta,\tilde u)(t,y),\quad y := x-\rho(t).
\end{equation}
 so that, in the moving variable $y=x-\rho(t)$, the system \eqref{eq:KBK} becomes
\[
\begin{cases}
\partial_t \tilde \eta=\partial_y (\partial_y^2 \tilde u - \tilde u  +c \tilde \eta -\tilde u\tilde \eta) +(\dot\rho-c) \partial_y \tilde \eta \\
\partial_t \tilde u= \partial_y \left(c \tilde u -\tilde\eta  -\frac12 \tilde u^2 \right) +(\dot\rho-c) \partial_y \tilde u.
\end{cases}
\]
which will be the working form of \eqref{eq:KBK} throughout this paper. The convergence statement \eqref{AS} now reads
\begin{equation}\label{AS_new}
\lim_{t\to +\infty} \left\| (\tilde \eta, \tilde u) (t)- {\bf Q}_{c_+}\right\|_{(L^2 \times L^2)(I)}=0.
\end{equation}
 so it suffices to prove that the convergence dynamics is centered at the origin as in \eqref{AS_new}. To lighten notation we drop the tildes whenever no confusion can arise. Recalling the explicit profiles $(Q_c, R_c)$ from \eqref{eq:scaling_Q}, we introduce the modulated solitary wave and the corresponding decomposition of the solution,
\begin{equation}\label{Mod_soliton}
\begin{aligned}
\Q_c :=  \begin{pmatrix} R_c  \\ Q_c \end{pmatrix}(y), \qquad \bd{\eta} = \Q_c + \bd{v}.
\end{aligned}
\end{equation}
A direct computation replacing \eqref{Mod_soliton} shows that the perturbation $\bd{v}=(\eta_1,u_1)^T$ obeys the coupled system
\begin{align} \label{eq:eq_lin}
\begin{cases}
\partial_t \eta_1  = -\partial_y ( L u_1 +( Q_c-c) \eta_1 ) +N_1 +(\dot\rho-c)\partial_y (R_c+\eta_1)-\dot c~\Lambda R_c\\
\partial_t u_1 = -\partial_y \left( \eta_1 + (Q_c-c)  u_1 \right) + N_2+(\dot\rho-c)\partial_y(Q_c+ u_1)- \dot c~\Lambda Q_c, 
\end{cases}
\end{align}
where 
\begin{equation}\label{eq:L_N}
\begin{aligned}
\Lambda f_c := \partial_c f_c, \quad L:= -\partial_y^2+1 +R_c, 
\quad 
{\bf N}= \begin{pmatrix} N_1 \\ N_2 \end{pmatrix} : =  -\partial_y \begin{pmatrix} \eta_1 u_1 \\  \frac12 u_1^2 \end{pmatrix}.
\end{aligned}
\end{equation}
 It will be convenient to introduce the directions $\bd D_c$ and $\bd T_c$ associated to the scaling and translation symmetries, together with an auxiliary direction $\bd G_c$:
 \begin{equation}\label{eq:TDGF}
 \begin{aligned}
{\bf D}_c =\Lambda \Q_c:= \partial_c \Q_c,\qquad  {\bf T}_c = \Q_c', \qquad {\bf G}_c=\JJ\partial_y^{-1}{\bf T}_c =\JJ\Q_c.
 \end{aligned}
 \end{equation}
where $\bd J$ is the swap operator defined in \eqref{eq:LL}. We also introduce the diagonalized operator
\begin{equation}\label{eq:Lc}
\mathcal L=-\partial_y^2+1-c^2  +3 \left( cQ_c-\frac12Q_c^2 \right)=-\partial_y^2+1-c^2  +3R_c,
\end{equation}
which already appears in Angulo \cite{Angulo}, and the matrix-valued operators
\begin{equation}\label{eq:LL}
\JJ= \begin{pmatrix}
0&1\\ 1&0
\end{pmatrix}, \quad 
\bd{L}=\begin{pmatrix} 1&~{}& Q_c-c  \\ Q_c-c &~{}& L \end{pmatrix}. 
\end{equation}

Three operators appear here, each playing a distinct role. The matrix operator $\bd L$ arises as the second variation of the constrained functional ``Hamiltonian minus momentum'' evaluated at the solitary wave; it is the natural object encoding the variational structure of $\bd Q_c$ and contains $L$ as a sub-block. The scalar operator $\mathcal L$ is obtained from $\bd L$ via a suitable diagonalization (see \eqref{caliL}), a procedure that goes back to Bona and Sachs \cite{Bona-Sachs}. We shall perform several such diagonalizations throughout the paper, as they provide the most convenient working variables. The detailed spectral analysis of $\bd L$ is carried out in Lemma~\ref{lem2p2}.

 Using \eqref{eq:TDGF}, the system \eqref{eq:eq_lin} can be recast in the compact form
\begin{align}\label{eq:u_TD}
\partial_t \bd{v}=- \partial_y \JJ \bd{L} \bd{v} +(\dot\rho-c) ({\bf T}_c +\partial_y \bd{v})-\dot c \, {\bf D}_c +\NN (\bd{v}).
\end{align}
The modulation parameters $c(t)$ and $\rho(t)$ will be selected, at a later stage, so as to enforce the natural orthogonality conditions
\begin{equation}\label{eq:orto}
\Jap{\bd{T}_c}{\bd{v}}=\Jap{\bd{J}\QQc}{\bd{v}}=0.
\end{equation} 
These conditions yield a sharply prescribed evolution law for the scaling parameter $c(t)$, which provides a fine description of the convergence dynamics. Note that they are genuinely two-dimensional orthogonality conditions: both components of $\bd v=(v_1,v_2)$ are coupled through the test directions $\bd T_c$ and $\bd J\bd Q_c$.

\subsection{Spectral analysis} 

A central new difficulty in the analysis of \eqref{eq:u_TD}, absent from our earlier works \cite{Mau,MaMu,MaMu2}, is that the scalar operator $L$ generates, via the performed virial identities, a twisted matrix operator
\begin{equation}\label{eq:yLL}
\bd{\widetilde{L}}:=\begin{pmatrix} 1&~{}& 0  \\ 0 &~{}& \widetilde{\mathcal L} \end{pmatrix}. 
\end{equation}
Here,
\begin{equation}\label{eq:yL}
\widetilde{\mathcal L}=\widetilde{\mathcal L}_c := -3\partial_y^2 + (1-c^2) +3(yR_c)' - (y Q_c')^2.
\end{equation}
This operator $\bd{\widetilde L}$ governs the dynamics of a transformed problem derived from \eqref{eq:u_TD} via the change of variable \cite{Martel_linearKDV}
\begin{equation}\label{eq:z_cv}
\bd{z} = \Opg \bd{J}\bd{ L}\bd{v}, 
\end{equation}
 with $\bd J,\bd L$ as in \eqref{eq:LL} and $\varepsilon>0$ a small smoothing parameter. The transformed perturbation $\bd z$ then satisfies
\[
\begin{aligned}
 \partial_t \bd{z}  =  -\bd{J}\bd{ L}  \partial_y\bd{z} + \hbox{lower order terms},
\end{aligned}
\]
 which is markedly better behaved than \eqref{eq:u_TD}. A virial identity adapted to $\bd z$ leads precisely to the spectral problem associated with \eqref{eq:yLL}. Analyzing \eqref{eq:yL}, and therefore \eqref{eq:yLL}, is nontrivial and is the source of the speed restriction $c<c^{\ast\ast}$ in Theorem~\ref{MT}. Indeed, we can see that the well $W_c$ associated with \eqref{eq:yL} deepens with $c$ increasing to one, particularly at $y$ equals zero: $W_c(0)=-2/(1-c)$.

 The operator $\widetilde{\mathcal L}$ appears to be new in the literature, and a substantial portion of the present work is devoted to its analysis and to the resulting impact on the asymptotic stability property. We identify the values of the speed $c\in(-1,1)$ at which the desired coercivity holds, thereby obtaining asymptotic stability in the range stated in Theorem~\ref{MT}. The proof extends to the vector-valued {\tt abcd} setting the scalar spectral techniques developed by Martel and Merle \cite{MM,MM1,MM2} (see also \cite{KMM2017} for a closely related scalar treatment). Our analysis treats the entire admissible range $c\in(-1, c^{\ast\ast})$ in a single unified step: both orthogonality conditions \eqref{eq:orto} (encoding translation and scaling) are simultaneously active, and after a virial change of variables and an exact Cauchy--Schwarz minimization over the auxiliary component $\widetilde\eta_1$ the coercivity of $\bd{\widetilde L}$ is reduced to the non-negativity of an explicit rank-$2$ perturbation $\mathcal M(c)$ of $\widetilde{\mathcal L}_0$. The smallest eigenvalue of $\mathcal M(c)$ is then characterized by a Weinstein--Aronszajn formula and tracked numerically as a function of $c$; its zero crossing yields the sharp value $c^{\ast\ast}\approx 0.41327$ for the present strategy. We do not invoke the analytical splitting $\widetilde{\mathcal L}\geq \widetilde{\mathcal L}_{+,1}+\widetilde{\mathcal L}_{+,2}$ of Lemma~\ref{lem:yL}\,(iii) in the coercivity bound itself: it is retained only to count the negative eigenvalues of $\widetilde{\mathcal L}_0$ throughout the relevant range. A complete numerical spectral picture of the natural matricial operator $\bd L_c$ and of its dynamical companion $\mathcal A_c$ is presented in Appendix~\ref{Sec:InternalModes}.

\subsection{Organization of the paper}\label{sec:strategy}  The remainder of the paper is organized as follows. Section~\ref{Sec:2} collects elementary facts about the model and proves the key modulation estimates. Section~\ref{Sec:3} carries out a first set of virial estimates for the KBK system; within it, Subsection~\ref{Sec:4} is devoted to a second virial estimate, performed on a dual transformed problem with better dispersive properties than the original KBK system, and Subsection~\ref{Sec:5} establishes a third virial identity needed to recover the regularity gap left by the previous two. Section~\ref{Sec:6} contains the main coercivity estimates underlying the proof. Finally, Section~\ref{Sec:7} assembles these ingredients into a proof of Theorem~\ref{MT}.

\subsection{Notation for virial argument}
Now recall the weights needed for virial arguments \cite{KMM}. Consider a smooth even function $\chi:\R\to \R$ satisfying
\[
\chi=1 \mbox{ on } [-1,1], \quad \chi=0 \mbox{ on } (-\infty,-2]\cup [2,\infty), \quad \chi'\leq 0 \mbox{ on } [0,\infty).
\]

For $A,B>0$, define the functions
\begin{equation}\label{eq:vA}
\begin{aligned}
& \zeta_A(x)=\exp\left( -\dfrac{1}{A}(1-\chi(x))|x|\right),
\quad  \vA (x)=\int_{0}^{x} \zeta_A^2(y)dy,\\
& \zB(x)=\exp\left( -\dfrac{1}{B}(1-\chi(x))|x|\right),
\quad \varphi_B(x)=\int_{0}^{x} \zB^2(y)dy.
\end{aligned}
\end{equation}
Consider the function $ \pB $ defined as
\begin{equation}\label{eq:psi_eta}
 \pB (x)=\chi^2_A(x)\varphi_B(x)\quad  \mbox{ where }\quad \chi_A(x)=\chi\left(\dfrac{x}{A}\right), \ \  x \in \R.
\end{equation}
These functions will be used in two distinct virial arguments with different scales
\begin{equation}\label{eq:scales}
	1\ll B\ll B^{5} \ll A .
\end{equation}

The following technical estimates on functions $\vA$, $\zeta_K$ and $\chi_{A}$ will be useful  (for the proofs, see \cite{Mau}). Notice that for the function $\vA$, it holds for $\gamma=\sqrt{1-c^2}$, 
	\begin{equation}\label{eq:vA_prop}
	\begin{aligned}
	& 0<\vA'(x) \leq 1, \quad |\vA(x)|\leq |x|, \quad |\vA(x)|\leq CA,\\
	& |\vA(x)\Qc(x) |+|\vA (x) \Lambda \Qc(x)|\leq  C\sech\left(\frac{3\gamma}{4}x\right).
	\end{aligned}
	\end{equation}
	Similarly, one can see that $\vB$ and $ \pB $ satisfies the following estimates
	\begin{equation}\label{eq:vB_psi_prop}
	\begin{aligned}
	|\vB(x)|\leq CB,\quad | \pB |\leq CB \chi_A^2(x).
	\end{aligned}
	\end{equation}
	Finally, one simple but fundamental inequality is: 
	for each function $v$ such that $\zeta_A^2 v\in L^2$,
	\begin{equation}\label{eq:chiA_zA}
		\int \chi_A^2 v^2\leq\int_{|x|\leq 2A} v^2 \leq C\int_{|x|\leq 2A} e^{-4|x|/A}v^2 \lesssim 	\int v^2 \zeta_A^4 = \| \zeta_A^2 v\|^2_{L^2} .
	\end{equation}
We also observe that for any $K>0$ sufficiently large,
		\begin{equation}\label{eq:z11}
		\begin{aligned}
		& \left|\dfrac{ \zeta_K''}{\zeta_K} -2\left(\dfrac{\zeta_K'}{\zeta_K} \right)^{2}\right|\lesssim \frac{1}{K},
		\\ 
		& \left| \frac{\zeta_K'}{\zeta_K}\right|\lesssim K^{-1} \textbf{1}_{\{|x|>1\}}(x),
		\quad 
		\left| \frac{\zeta_K''}{\zeta_K}\right| \lesssim   K^{-2}+K^{-1} \sech(x),
		\end{aligned}
		\end{equation}
		and
		\begin{equation}\label{eq:z'/z}
		\begin{aligned}
			& \left| \frac{\zeta_K'''}{\zeta_K}\right|
			\lesssim   K^{-3}+K^{-1} \sech(x),\\
			& \left| \frac{\zeta_K^{(4)}}{\zeta_K}\right|
			\lesssim   K^{-4}+K^{-1} \sech(x), \quad \left| \frac{\zeta_K''}{\zeta_K}\right| +
	\left| \frac{\zeta_K'''}{\zeta_K}\right|+
	\left|  \frac{\zeta_K^{(4)}}{\zeta_K}\right|\lesssim   K^{-1}.
		\end{aligned}
	\end{equation}
	In particular, for $A\geq K$ large enough, the following estimate holds:	 
	\begin{equation}\label{eq:C*z'/z}
	\begin{aligned}
			\left| \textbf{1}_{\{A<|x|<2A\}} \frac{\zeta_K^{(n)}}{\zeta_K}\right|\lesssim   \frac1{K^{n}}, \quad \mbox{ for } n\in\mathbb{N}\setminus\{0\}.
	\end{aligned}
	\end{equation}

\section{Orbital stability}\label{Sec:2}

In this section we recall some standard facts of the Boussinesq model, including its solitary waves. Several facts are taken from previous works \cite{Mau,MaMu,MaMu2}, see these references for full details and proofs.

\subsection{Preliminary spectral analysis} We start with simple computations. 
\begin{lem}[Identities]
Let $Q_c$ and $R_c$ be as defined in \eqref{eq:scaling_Q}, and let $\bd{ L}$ be the linear operator from \eqref{eq:LL}. Then we have the properties:
\begin{equation}\label{calculo_basico0}
\begin{aligned}
& \Lambda \Rc = \Qc+ (c - \Qc) \Lambda \Qc; \quad  \mathcal L \Lambda \Qc  = 2c \Qc -\tfrac{3}{2} Q_c^2.
\\
& \Lambda \Qc(y) = \frac{2(1+c^2-2c\cosh(\sqrt{1-c^{2}}y)+ c(1-c^2)^{1/2} y \sinh(\sqrt{1-c^{2}}y)) }{(\cosh(\sqrt{1-c^{2}}y)-c)^2},
\end{aligned}
\end{equation}
and 
\begin{equation}\label{calculo_basico}
\begin{aligned}
\bd{J}\bd{ L} {\bf T}_c ={\bf 0}, \quad \bd{J}\bd{ L} {\bf D}_c ={\bf Q}_c.
\end{aligned}
\end{equation}
Finally,
\begin{equation}\label{stab}
\Jap{  \bd{D}_{c}}{\JJ \bd{Q}_c} = -8 \sqrt{1-c^2} \neq 0.
\end{equation}
\end{lem}

\begin{proof}
Proof of \eqref{calculo_basico0}: We have
\[
\Lambda \Rc= \partial_c \left( c \Qc -\frac12 \Qc^2 \right) = \Qc+ c\Lambda \Qc - \Qc\Lambda \Qc = \Qc+ (c - \Qc) \Lambda \Qc.
\]
For the second identity in \eqref{calculo_basico0}, differentiating the scalar soliton equation $-Q_c''+(1-c^2)Q_c+\tfrac{3c}{2}Q_c^2-\tfrac12 Q_c^3=0$ with respect to $c$ yields
\[
-(\Lambda Q_c)''+(1-c^2)\Lambda Q_c+3R_c\,\Lambda Q_c=2cQ_c-\tfrac{3}{2}Q_c^2,
\]
that is, $\mathcal L\,\Lambda Q_c=2cQ_c-\tfrac{3}{2}Q_c^2$.

Now we prove \eqref{calculo_basico}. From \eqref{eq:soliton_eq} and \eqref{eq:TDGF},
\[
\begin{aligned}
& \bd{J}\bd{ L} {\bf T}_c = \begin{pmatrix} LQ_c' +(Q_c-c)R_c' \\  R_c' +(Q_c-c)Q_c' \end{pmatrix} = {\bf 0}, 
\\
& \bd{J}\bd{ L} {\bf D}_c = \begin{pmatrix} L \Lambda Q_c +(Q_c-c) \Lambda R_c \\  \Lambda R_c +(Q_c-c)\Lambda Q_c \end{pmatrix} = \begin{pmatrix} R_c \\ Q_c \end{pmatrix} ={\bf Q}_c.
\end{aligned}
\]
Now, \eqref{stab} is proved as follows. Recall \eqref{eq:TDGF}. One has $\Jap{ \bd{D}_c }{\bd{G}_c} = -8 \sqrt{1-c^2} $.
Indeed, we get that 
	\[\begin{aligned}
	\Jap{\bd{D}_c}{\JJ\bd{Q}_c}
	=&
	 \int \big( {Q}_c \Lambda R_{c} + R_{c}  \Lambda {Q}_c  \big)
	 = \partial_c \int R_{c} Q_{c} =\partial_c \int \left( cQ_c^2-\frac12Q_c^3 \right).
	 \end{aligned}
	\]
	Bearing in mind \eqref{eq:scaling_Q} and \eqref{EPQ_c}, one obtains	
	\begin{equation}\label{calculo_base}
	\begin{aligned}
	\Jap{\bd{D}_c}{\JJ\bd{Q}_c}
	=& -4 \partial_c \left(2 \arctan\left( \sqrt{\frac{1+c}{1-c}}\right) + c\sqrt{1-c^2}  \right) = -8 \sqrt{1-c^2} \neq 0.
	\end{aligned}
	\end{equation}
This ends the proof of \eqref{stab}.
\end{proof}

For the operator $\mathcal L$ defined in \eqref{eq:Lc}, we write the following properties proved in Angulo \cite{Angulo}: 
\begin{lem}\label{lem: mL}
Let $\mathcal L$ be the unbounded operator given by \eqref{eq:Lc}. Then
\begin{enumerate}
\item[\emph{(i)}] For each $c\in(-1,1)$, $\mathcal L$ is a selfadjoint operator in $L^2$ with dense domain $H^2$. 
\item[\emph{(ii)}] 0 is a simple eigenvalue with associated eigenfunction $Q_c'$. 
\item[\emph{(iii)}] $\mathcal L$ has a unique, negative, simple eigenvalue $-\beta_0^2$ associated to a eigenfunction $\chi_{0}$.
\item[\emph{(iv)}] There exists $\mu_0=\mu_0(c)>0$ such that, if $u_1\in H^1$ satisfies $\Jap{u_1}{Q_c'}=\Jap{u_1}{\chi_0}=0$, then
\[
\Jap{\LL u_1}{u_1}\geq \mu_0 \|u_1\|_{H^1}^2.
\]
\end{enumerate}
\end{lem}

Now we consider the matrix operator $\bd{L}$ be as in \eqref{eq:LL}.

\begin{lem}\label{lem2p2}
It holds
\begin{enumerate}
\item[$(i)$]  $\bd{L}$ is a self-adjoint operator in $(L^2)^2$ with dense domain $L^2\times H^2.$
\item[$(ii)$] $\bd{L} \bd{D}_c =\JJ {\bf\Qc}$. 
\item[$(iii)$] $\bd{L}$ has a unique negative eigenvalue $-\nu_0<0$, associated to an eigenfunction $\bd{\Psi}_{-}$ of unit norm. 
\item[$(iv)$] $ \emph{ker}(\bd{L})=\emph{span}\{\bd{Q}_c'\}=\emph{span}\{\bd{T}_c\}$.
\item[$(v)$] Under \eqref{eq:orto},  there exists $c_0>0$ such that, for all $\bd{v}\in L^2\times H^1$,
\begin{equation}\label{coer0}
\langle \bd{L} \bd{v} ,\bd{v} \rangle \geq c_0  \| \bd{v}\|_{L^2\times H^1}^2.
\end{equation}
\end{enumerate}
\end{lem}

\begin{proof}
The proof of $(i)$ is direct. From \eqref{calculo_basico} one has $(ii)$. If $\Psi=(\Psi_{1},\Psi_{2})^T \neq 0$, the equation $\bd{L} \Psi = \lambda \Psi$ writes $\Psi_{1} +(Q_c-c)\Psi_{2} = \lambda \Psi_1$ and  $(Q_c-c)\Psi_{1} +L\Psi_2 =\lambda \Psi_2$. If $\lambda=1$ then $\Psi_2=0$ and then $\Psi_1=0$, not allowed. Therefore $\lambda \neq 1$. Then $\Psi_1 = \frac{(Q_c-c)}{\lambda -1} \Psi_{2}$. Replacing in the second equation, one gets $ \frac{(Q_c-c)^2}{\lambda -1} \Psi_{2}+L\Psi_2 =\lambda \Psi_2$. In the case $\lambda=0$ one gets $0= L\Psi_2-(Q_c-c)^2 \Psi_2 = \mathcal L \Psi_2 $. From Lemma \ref{lem: mL} we have $\Psi_2 = m Q_c'$, $m$ constant. Finally, $\Psi_1 = -(Q_c-c) \Psi_{2} = m (cQ_c' - Q_cQ_c') =mR_c'$, leading to $\Psi=m \bd{Q}_c'.$ This proves $(iv)$. 

In the case $\lambda<0$, the situation is more complicated.  First of all, from \eqref{calculo_basico} and \eqref{stab} we have $\langle \bd{L} \bd{D}_c ,\bd{D}_c \rangle  = \langle \bd D_c, \JJ \bd Q_c\rangle = -8\sqrt{1-c^2} <0,$ meaning that there is at least one negative eigenvalue for $\bd{L}$. Also, notice that for $\lambda<0$,
\[
L_\lambda:= L +\frac{(Q_c-c)^2}{\lambda -1} \geq L - (Q_c-c)^2 =\mathcal L.
\]
Since $\mathcal L$ has a unique negative eigenvalue, it is clear that, for fixed $\lambda<0$, $L_\lambda$ has at most one negative eigenvalue. Indeed, by \eqref{caliL}, $\ip{\bL\bv}{\bv}=\int(v_1+(Q_c-c)v_2)^2+\ip{\mathcal Lv_2}{v_2}\ge\ip{\mathcal Lv_2}{v_2}$. If $\bL$ were negative on a two-dimensional subspace, the projection $\bv\mapsto v_2$ would be injective on it (if $v_2=0$, $\ip{\bL\bv}{\bv}=\|v_1\|^2_{L^2}\ge0$) and $\mathcal L$ would be negative on a two-dimensional subspace, contradicting Lemma~\ref{lem: mL}(iii). This proves the existence and uniqueness of the eigenfunction $\bd{\Psi}_{-}$ and the associated eigenvalue $-\nu_0<0$, depending on the value of $c\in(-1,1)$. This proves $(iii)$. Moreover, one has
\begin{equation}\label{coer00}
\langle \bd{L} \bd{v} ,\bd{v} \rangle \geq 0, \quad \hbox{ if } \quad \langle  \bd{\Psi}_{-} ,\bd{v} \rangle =0.
\end{equation}
Now we prove $(v)$. Based on \eqref{coer00} and the classical Weinstein criterion \cite{We1}, from $(ii)$ it suffices to check that one has $\langle \bd{L} \bd{D}_c ,\bd{D}_c \rangle<0$ and $\langle \bd{\Psi}_{-}, \bd{JQ}_c\rangle \neq 0$.
First, from \eqref{stab}, one has $\langle \bd{L} \bd{D}_c ,\bd{D}_c \rangle =-8\sqrt{1-c^2} <0$. Finally, we argue that $\langle \bd{\Psi}_{-}, \bd{JQ}_c\rangle\neq 0$ for all $c$. Indeed, decomposing $\bd D_c = \alpha_- \bd \Psi_- + \bd D_c^+$ with $\bd D_c^+\perp \bd \Psi_-$ and using the spectral decomposition of $\bd L$, we have $\langle \bd L \bd D_c, \bd D_c\rangle = -\nu_0 \alpha_-^2 + \langle \bd L\bd D_c^+, \bd D_c^+\rangle$ where the second term is non-negative since $\bd L$ is positive on $(\mathrm{span}\{\bd \Psi_-\}\oplus \ker \bd L)^\perp$ and $\bd D_c^+$ is orthogonal to $\bd \Psi_-$. Hence $\langle \bd L\bd D_c, \bd D_c\rangle <0$ forces $\alpha_-\neq 0$. Now, using $\bd L\bd D_c=\bd J\bd Q_c$ from \eqref{calculo_basico} and the self-adjointness of $\bd L$,
\[
\langle \bd \Psi_-, \bd J\bd Q_c\rangle = \langle \bd \Psi_-, \bd L\bd D_c\rangle = \langle \bd L\bd \Psi_-, \bd D_c\rangle = -\nu_0\langle \bd \Psi_-, \bd D_c\rangle = -\nu_0 \alpha_-\neq 0.
\]
The lower bound \eqref{coer0} is obtained by standard arguments. This ends the proof of \eqref{coer0} and Lemma \ref{lem2p2}.
\end{proof}

\subsection{Modulation}
During this subsection we will come back to the static variable $\bd{v}_0(t,x)=\bd{v}(t,x-\rho(t))$ (see \eqref{v_u}), which from \eqref{eq:u_TD} is the solution to 
\begin{align}\label{eq:v_TD}
\partial_t \bd{v}_0 = -\partial_x \JJ( \bd{L} + c\bd{J}) \bd{v}_0 +(\dot \rho-c) \T- \dot c \, \D +\NN (\bd{v}_0),
\end{align}
where $(\T,\D,{\bf Q}_{c,\rho})(x)=({\bf T}_c,{\bf D}_c,{\bf Q}_c)(x-\rho(t))$. Also, recall \eqref{eq:small}:
\[
\| (\eta_0,u_0)-\Q_{c_0,\rho_0}\|\leq \delta.
\]
This is done to prove the following modulation result:
\begin{lem}\label{lem27}
There exists $C,\delta_{1}>0$ such that for any $c_0\in (-1,1)$, $\rho_0\in \R$ , $\delta\in (0,\delta_1)$, the following is satisfied. Assume that $(\eta, u) (t)$ satisfy
\begin{equation}\label{expectation}
\sup_{t\in [T_1,T_2]} \| (\eta,u)(t)-\Q_{c_0,\rho_0}\|_{L^2\times H^1}\leq \delta.
\end{equation}
Then there exist unique functions $c:[T_1,T_2]\to  (-1,1)$ and $\rho:[T_1,T_2]\to  \R$ of class $C^1$, such that one has the decomposition
\begin{equation}\label{revelation}
(\eta,u)(t)=\QQrt+ \bd{v}_0,\quad \bd{v}_0(t): =(\eta_0, u_0)(t),
\end{equation}
and the following hold:
\begin{enumerate}
\item Smallness. $\|\vv_0\|_{L^2\times H^1}\leq C\delta$.
\item Orthogonality. One has $\Jap{\bd{T}_{c,\rho}}{\bd{v}_0}=\Jap{\JJ \QQr}{\vv_0}= 0.$
\item Estimates on the modulation terms: 
\begin{equation} \label{eq:c'} 
\begin{aligned}
 |\dot\rho-c|^2
	+ |\dot c|  \lesssim&~{}    \left\| \Qr^{1/2} u_0 \right\|_{L^2}^2+ \left\| \Qr^{1/2}(\eta_0 + (\Qr -c) u_0 ) \right\|_{L^2}^2.
\end{aligned}
\end{equation}
\end{enumerate}
\end{lem}

\begin{proof}
The existence of modulated parameters is a standard fact and we only sketch the main ideas. First of all we prove that there exists $C,\delta_{0}>0$ such that for any $c_0 \in (-1,1)$, $\rho_0\in \R$, $\delta\in (0,\delta_1)$, and (recall \eqref{eq:small}) for any
\[
\| (\eta,u) -\Q_{c_0,\rho_0}\|\leq \delta,
\]
there exists $c=c((\eta,u)) \in (-1,1)$ and $\rho$ such that $\bd{v}_0 = (\eta,u) -\QQr$ satisfies $\|\bd{v}_0\|_{L^2\times H^1}\leq C\delta$ and $\Jap{\bd{T}_{c,\rho}}{\bd{v}_0}=\Jap{\JJ \QQr}{\bd{v}_0}= 0$. Later, we
 use \eqref{expectation} and the ideas in \cite{KMMV20} to conclude \eqref{revelation}, $\|\bd{v}_0\|_{L^2\times H^1}\leq C\delta$ and $\Jap{\bd{T}_{c,\rho}}{\bd{v}_0}=\Jap{\JJ \QQr}{\bd{v}_0}= 0.$ In the case of fixed time perturbations \eqref{eq:small}, the orthogonality conditions $\Jap{\bd{T}_{c,\rho}}{\bd{v}_0}=\Jap{\JJ \QQr}{\bd{v}_0}= 0$ are ensured since
\[
\ba
& \det \begin{pmatrix} \Jap{\bd{T}_{c,\rho}}{ \partial_c \bd{Q}_{c,\rho}} & &  \Jap{\bd{T}_{c,\rho}}{ \partial_\rho \bd{Q}_{c,\rho}}  \\   \Jap{\JJ \QQr}{ \partial_c \bd{Q}_{c,\rho}} & &  \Jap{\JJ \QQr}{ \partial_\rho \bd{Q}_{c,\rho}}\end{pmatrix} \\
&\qquad =\det \begin{pmatrix} 0 & &  - \Jap{\bd{T}_{c,\rho}}{ \bd{T}_{c,\rho} }  \\   \Jap{\JJ \QQr}{ \Lambda \bd{Q}_{c,\rho}} & &  0 \end{pmatrix} \neq 0.
\ea
\]
The fact that 
\[
\Jap{\JJ \QQr}{ \Lambda \bd{Q}_{c,\rho}}\neq 0
\]
is proved in \eqref{stab} without using shifts $\rho$ but the extension is direct. This last fact concludes the proof of existence of modulated parameters.

\medskip

Let ${\bf H}_{c,\rho}$ be any modulated vector valued in $L^2\times H^1$. It holds from \eqref{eq:v_TD} that
\begin{equation}\label{aux00}
	\begin{aligned}
	\frac{d}{dt} \Jap{\bd{v}_0}{\bd{H}_{c,\rho}}  
	   =&~{}  \Jap{ \bd{v}_0 }{ \bd{L} \JJ \partial_x \bd{H}_{c,\rho}}
  	+ (\dot \rho-c)\left( \Jap{ \T }{\bd{H}_{c,\rho}}  - \Jap{\bd{v}_0}{\bd{H}'_{c,\rho}}\right)
	\\&
	 + \dot c \left( \Jap{\bd{v}_0}{ \bd{\Lambda H}_{c,\rho}} - \Jap{ \D }{\bd{H}_{c,\rho}}\right)
	   + \Jap{\NN }{\bd{H}_{c,\rho}}  .
\end{aligned}
\end{equation}
Indeed,
\[
\begin{aligned}
\frac{d}{dt} \Jap{\bd{v}_0}{\bd{H}_{c,\rho}}
 =&~{}  \Jap{\partial_t \bd{v}_0}{\bd{H}_{c,\rho}}-\dot \rho \, \Jap{\bd{v}_0}{\bd{H}'_{c,\rho}}+\dot c \,  \Jap{\bd{v}_0}{\bd{ \Lambda H}_{c,\rho}}.
\end{aligned}
\]
Now, replacing \eqref{eq:v_TD}, one gets
\[
\begin{aligned}
\frac{d}{dt} \Jap{\bd{v}_0}{\bd{H}_{c,\rho}}
 =& ~{} \Jap{ -\partial_x \JJ (\bd{L}-c\JJ )\bd{v}_0 +(\dot \rho-c) \T- \dot c \, \D +\NN (u_1)}{\bd{H}_{c,\rho}}
\\
&~{}  -\dot \rho \, \Jap{\bd{v}_0}{\bd{H}'_{c,\rho}}+\dot c \,  \Jap{\bd{v}_0}{\bd{\Lambda H}_{c,\rho}}
 \\
  =&~{}-  \Jap{ \partial_x \JJ (\bd{L}-c\JJ )\bd{v}_0 }{\bd{H}_{c,\rho}}
  	+ (\dot \rho-c) \Jap{ \T }{\bd{H}_{c,\rho}}
	  - \dot c \, \Jap{ \D }{\bd{H}_{c,\rho}}\\
&~{} -\dot \rho\,  \Jap{\bd{v}_0}{\bd{H}'_{c,\rho}}+\dot c\,  \Jap{\bd{v}_0}{\bd{ \Lambda H}_{c,\rho}}
 + \Jap{\NN }{\bd{H}_{c,\rho}}.
\end{aligned}
\]
Rearranging the terms and integrating by parts, we obtain \eqref{aux00}. Now we shall use this identity with $\bd{H}_{c,\rho} = \bd{T}_{c,\rho}$. We have
\[
\begin{aligned}
& \Jap{  \bd{T}_{c,\rho} }{ \bd{T}_{c,\rho} }=\int (R_c'^2+ Q_c'^2),\qquad
\Jap{ \D }{ \bd{T}_{c,\rho} }=0;
\\
& |\Jap{\bd{v}_0}{\bd{\Lambda}  \bd{T}_{c,\rho}}|+|\Jap{ \bd{v}_0 }{ \bd{L} \JJ \partial_x  \bd{T}_{c,\rho} }|
+|\Jap{\bd{v}_0}{ \bd{T}'_{c,\rho} }|\lesssim  \| \bd{v}_0\|_{L^2\times H^1}\\
&|\Jap{\NN }{\T} |\lesssim \int   \Qr
	(\eta_0^2+ u_0^2) \lesssim \int \Qr  u_0^2+ \int \Qr  (\eta_0+(\Qr -c)u_0)^2.
\end{aligned}
\]
Then, using that $\|\bd{v}_0\|_{L^2\times H^1}\leq \delta$ and $\bd{H}_{c,\rho} = \bd{T}_{c,\rho}$, and $\Jap{\bd{T}_{c,\rho}}{\bd{T}_{c,\rho}}  - \Jap{\bd{v}_0}{\bd{T}'_{c,\rho}} = \|\bd{T}_{c,\rho}\|_{L^2}^2-C\delta>0 $,  we obtain
\begin{equation}\label{rhorho}
	\begin{aligned}
  	|\dot \rho-c|\lesssim& ~{}  |\dot \rho-c|\left| \Jap{\bd{T}_{c,\rho}}{\bd{T}_{c,\rho}}  - \Jap{\bd{v}_0}{\bd{T}'_{c,\rho}}\right|
	\\
	\lesssim&~{} | \Jap{ \bd{v}_0 }{ \bd{L} \JJ \partial_x \bd{T}_{c,\rho}}|
	 +|\dot c| \left|  \Jap{ \D }{\bd{T}_{c,\rho}}-\Jap{\bd{v}_0}{\bd{\Lambda T}_{c,\rho}} \right|  \\
	 &~{} +\|\Qr^{1/2} u_0 \|_{L^2}^2+\|\Qr^{1/2} (\eta_0 +(Q_c-c) u_0) \|_{L^2}^2 
	   \\	
	   \lesssim& ~{} (1+|\dot c|) \left(\left\| \Qr^{1/2} u_0  \right\|_{L^2}+\left\|\Qr^{1/2}(\eta_0  + (\Qr -c)u_0)\right\|_{L^2} \right).
\end{aligned}
\end{equation}
Now we use again \eqref{aux00} with $\bd{H}_{c,\rho} = \bd{G}_{c,\rho}=\bd{J Q}_{c,\rho}$. First, we observe now that
from \eqref{calculo_basico},
\begin{equation}\label{eq:u_G}
\begin{aligned}
& \Jap{ \bd{v}_0 }{ \bd{L} \JJ \partial_x \G }=0, 
 \quad 
\Jap{ \T }{\G} =0, \\
&
|\Jap{\NN }{\G} |\lesssim \int   \Qr
	(\eta_0^2+ u_0^2) \lesssim \int \Qr  u_0^2+ \int \Qr  (\eta_0+(\Qr -c)u_0)^2. 
\end{aligned}
\end{equation}
The previous identities are direct. Recalling that $\Jap{\bd{v}_0}{\G}=0$, applying \eqref{aux00} and \eqref{eq:u_G}, one has 
\[
\begin{aligned}
\dot c \left( \Jap{\bd{v}_0}{\bd{\Lambda}\G}  - \Jap{ \D }{\G}\right)
  	+ (\dot \rho  -c)  \left( \Jap{ \T }{\G}  -\Jap{\bd{v}_0}{\G'}\right)	   = - \Jap{\NN }{\G},
\end{aligned}
\]
 using that $\|\bd{v}_0\|_{L^2\times H^1}\leq \delta$, we conclude
\[
\begin{aligned}
	|\dot c | \lesssim&~{} |\dot c | ~{}\big| \Jap{\bd{v}_0}{\bd{\Lambda}\G} - \Jap{ \D }{\G}\big|
	   \lesssim  |\Jap{\NN }{\G} |+ |\dot \rho-c| |\Jap{\bd{v}_0}{\G'}|
	   \\
	    \lesssim&~{}   \int \Qr u_0^2 + \int \Qr  (\eta_0+(\Qr -c)u_0)^2 \\
	    &~{} + |\dot \rho-c| \left( \left\| \Qr^{1/2} u_0  \right\|_{L^2}+ \left\| \Qr^{1/2}(\eta_0 +(Q_c-c)u_0)  \right\|_{L^2}\right).
\end{aligned}
\]
Gathering \eqref{rhorho} and the previous estimate, we obtain \eqref{eq:c'}.
\end{proof}

\subsection{Orbital stability}
 In this subsection, and for the sake of completeness, we provide an orbital stability property in terms of quantitative estimates in the case where the orthogonality conditions \eqref{eq:orto} are present. For a similar proof with other conditions, see \cite{Bona-Sachs}. We follow Angulo's argument \cite{Angulo}. From \eqref{eq:energy}, after modulation, one has
\[
\begin{aligned}
& H[\bd{Q}_c + \bd{v}] -  cP[\bd{Q}_c + \bd{v}]  \\
& \quad  = H[\bd{Q}_c] -   c P[\bd{Q}_c ] +  \frac12 \int u_1 \mathcal L u_1 +\frac12 \int (\eta_1  +(Q_c-c)u_1)^2  +\frac12\int \eta_1 u_1^2 .
\end{aligned}
\]	 
Note that 
\[
 \int u_1 \mathcal L u_1 +  \int (\eta_1  +(Q_c-c)u_1)^2 = \int (u_1Lu_1 +2(Q_c-c) u_1\eta_1 +\eta_1^2) = \langle \bd{L} \bd{v} ,\bd{v} \rangle. 
\]
Thanks to Lemma \ref{lem2p2}, and \eqref{coer0}, we have  that there exists $c_0>0$ such that $\langle \bd{L} \bd{v} ,\bd{v} \rangle \geq c_0 \| \bd{v} \|_{L^2\times H^1}^2$. The term $\frac12\int \eta_1 u_1^2 $ naturally obeys the bound 
\[
\left| \int \eta_1 u_1^2 \right| \lesssim  \left( \int \eta_1^2\right)^{1/2}  \left( \int u_1^4\right)^{1/2} \lesssim  \| u_1 \|_{L^\infty} \left( \int \eta_1^2\right)^{1/2}  \left( \int u_1^2\right)^{1/2} \lesssim  \|\bd{v}\|_{L^2\times H^1}^3. 
\] 
Consequently, since the energy and the momentum are conserved,
\[
\begin{aligned}
 c_0 \| \bd{v}\|_{L^2\times H^1}^2 
& \le - (H[\bd{Q}_c] -H[\bd{Q}_{c(0)}]) +  (c P[\bd{Q}_c ]  -c(0) P[\bd{Q}_{c(0)} ] ) \\
& \quad - (c(t)-c(0)) P[\bd{Q}_c + \bd{v}]  + C \| \bd{v}(0)\|_{L^2\times H^1}^2 +C\| \bd{v}\|_{L^2\times H^1}^3 \\
& \le - (H[\bd{Q}_c] -H[\bd{Q}_{c(0)}])  +  c(0) ( P[\bd{Q}_c ]  -  P[\bd{Q}_{c(0)} ] ) \\
&\qquad + C|c(t)-c(0)| \|\bd{v}\|_{L^2\times H^1} +C\delta^2 + CC_0^3 \delta^3.
\end{aligned}
\]
Now we look for a good bound for $|c(t)-c(0)|$. From \eqref{ExpP} one obtains  $P[\bd{Q}_c + \bd{v}]  =P[\Q_c] +P[\bd{v}]$. Therefore, from \eqref{calculo_base},
\[
\begin{aligned}
& -8\sqrt{1-c^2(0)} (c(t)-c(0)) +O(|c(t)-c(0)|^2) \\
& \quad = P[\Q_c](t)-P[\Q_c](0) = -\int u_1\eta_1(t) +\int u_1\eta_1(0).
\end{aligned}
\]
Therefore, $|c(t)-c(0)| \lesssim \| \bd{v}\|_{L^2\times H^1}^2$.  We conclude 
\[
\begin{aligned}
& c_0 \| \bd{v}\|_{L^2\times H^1}^2  \le - (H[\bd{Q}_c] -H[\bd{Q}_{c(0)}])  +  c(0) ( P[\bd{Q}_c ]  -  P[\bd{Q}_{c(0)} ] )  +C\delta^2 + CC_0^3 \delta^3.
\end{aligned}
\]
Recall that from \eqref{zerozero} one has $\partial_c H[\bd{Q}_c] -  c \partial_c P[\bd{Q}_c] =0$. Therefore, 
\[
\begin{aligned}
& -(H[\bd{Q}_c] -H[\bd{Q}_{c(0)}])  +  c(0) ( P[\bd{Q}_c ]  -  P[\bd{Q}_{c(0)} ] ) \\
& \quad = - \left( \partial_c H[\bd{Q}_c] -   c\partial_c P [\bd{Q}_c]  \right) |_{c=c(0)} (c(t)-c(0)) + O(|c(t)-c(0)|^2) \\
& \quad = O(|c(t)-c(0)|^2) .
\end{aligned}
\]
We conclude that 
\[
\begin{aligned}
  \| \bd{v}\|_{L^2\times H^1}^2  \le C\delta^2 + CC_0^3 \delta^3 \le C \delta^2.
\end{aligned}
\]
We have proved 
\begin{thm}\label{MT1}
Let $ c\in (-1 ,1)$ and $x_0\in\mathbb R$ be fixed parameters and $\Q_c(t,x)$ as in \eqref{eq:QQ}. 
There exists $\delta_0,C_0>0$ such that for all $0<\delta<\delta_0$, the following holds.  Assume that $(\eta_{0},u_{0})\in H^1\times H^2$ are such that $\| (\eta_{0},u_{0}) - \Q_c(0,\cdot)\|_{ L^2 \times H^1}<\delta$. Then the corresponding solution $(\eta,u)(t)$ to \eqref{eq:KBK} with initial data $(\eta_{0},u_{0})$ at time $t=0$ is globally defined in $L^2\times H^1$ for all $t\geq 0$ and there is a shift $\rho(t)$ such that 
\begin{equation}\label{OS}
\sup_{t\geq 0} \| (\eta,u)(t,\cdot + \rho(t))- \Q_{c}\|_{L^2\times H^1} \leq C_0\delta.
\end{equation}
Moreover, one has $|c(t)-c(0)| \lesssim C_0^2\delta^2.$ 
\end{thm}
The requirement of data in $H^1\times H^2$ is needed for a reasonable well-posedness theory. Estimate \eqref{OS} in  Theorem \ref{MT1}  ends the proof of orbital stability. This different proof of orbital stability fits better into the proof of asymptotic stability.

\section{Asymptotic stability}\label{Sec:3}

\subsection{First Virial estimates}

We start by proving first virial estimates related to a large spatial variable determined by the coefficient $A$. Let $\I$ be a modified version of the momentum given by 
\begin{equation}\label{eq:I}
\mathcal{I}(t):=\int { \vA (y)}  \eta_1(t,y)u_1(t,y) dy. 
\end{equation}
and 
\begin{equation}\label{eq:w}
 \wu=\zA u_1, \mbox{  and } \we=\zA\eta_1 .
\end{equation}
From \eqref{eq:I} and  \eqref{eq:eq_lin}, we get
\begin{equation}\label{eq:I_decomposition}
\begin{aligned}
\dt \mathcal{I} &~{} = \int  \vA (u_{1,t}\eta_1+\eta_{1,t} u_1)\\
&~{} = \int \vA \eta_1 \left( - \partial_y \left(\eta_1+\frac12 u_1^2+(Q_c  -c) u_1 \right)-\dot c \Lambda Q_c  +(\dot\rho-c)\partial_y \left( Q_c  + {u_1} \right) \right)
\\& \quad + \int  \vA  u_1 \left(  - \partial_y \left( L u_1+\eta_1 u_1+ ( Q_c  -c) \eta_1\right)-\dot c \Lambda  R_c  +(\dot\rho-c)\partial_y \left(R_c  + {\eta_1} \right) \right)\\
&~{} =
- \frac12 \int  \vA  \partial_y (\eta_1^2)
- \int  \vA  u_1 \partial_y L u_1\\
&\quad -  \int  \vA \left[  \eta_1 \partial_y \left( \frac12 u_1^2+(Q_c  -c) u_1\right) +u_1 \partial_y\left( \eta_1 u_1+  (Q_c -c) \eta_1 \right)\right]
\\
&\quad -\dot c \int  \vA \left( \eta_1 \Lambda Q_c +u_1 \Lambda  R_c \right)
 -  (c-\dot\rho)\int  \vA  \left( \eta_1 \partial_y \left( Q_c  +{u_1}\right) +u_1 \partial_y \left( R_c  +{\eta_1} \right) \right)
\\
&~{}=: I_1+I_2+I_3+I_4+I_5.
\end{aligned}
\end{equation}
We easily have $I_1= \frac12\int  \vA' \eta_1^2$. Applying \eqref{eq:PL} on $I_2$ with $V_0=1+R_c$, one gets
\begin{equation}\label{eq:I2}
\begin{aligned}
I_2
=&~{} \frac12  \int \vA' ~{}( 3 (\partial_y u_1)^2 +(1+R_c) u_1^2 )-\frac12 \int  \vA R_c'  u_1^2-\frac12 \int  \vA''' u_1^2.
\end{aligned}
\end{equation}
Now, we focus on $I_3$. Expanding the derivatives, we obtain
\[\begin{aligned}
I_3=& -  \int  \vA \left(
				\eta_1 \partial_y \left( \frac12 u_1^2+(Q_c  -c)u_1\right)
				+u_1 \partial_y(\eta_1 u_1+  (Q_c  -c)\eta_1)
			\right)\\
	=& -  \frac12  \int  \vA \eta_1 \partial_y ( u_1^2)
	-  \int  \vA u_1 \partial_y(\eta_1 u_1) 
	\\
	& -  \int  \vA \eta_1 \partial_y (Q_c  u_1)
	-  \int  \vA u_1   \partial_y( Q_c  \eta_1) - c\int \vA' u_1\eta_1
	\\
	=& -    \int  \vA \eta_1 \partial_y ( u_1^2)
	-  \int  \vA   \partial_y \eta_1 u_1^2
	- 2  \int  \vA  Q_c ' \eta_1 u_1
	\\
	&-  \int  \vA   Q_c  \partial_y (\eta_1 u_1)- c\int \vA' u_1\eta_1.	
\end{aligned}
\]
Integrating by parts on the above equality,  we obtain
\begin{equation}\label{eq:I3}
\begin{aligned}
I_3
=&     \int  \vA' \eta_1 u_1^2 + \int  \vA'   (Q_c  -c) \eta_1 u_1
	-   \int  \vA  Q_c ' \eta_1 u_1. 
\end{aligned}
\end{equation}
Collecting \eqref{eq:I2} and \eqref{eq:I3}, \eqref{eq:I_decomposition} becomes
\[\begin{aligned}
\dt \mathcal{I}
=&~{}
\frac12  \int \vA' ~{} \big( \eta_1^2+3 (\partial_y u_1)^2 +(1+R_c) u_1^2 \big) \\
& -\frac12 \int  \vA''' u_1^2
 + \int  \vA'  \big(\eta_1 u_1^2 +   (Q_c  -c)\eta_1 u_1\big)
 \\&
-\frac12 \int  \vA R_c' u_1^2
-   \int  \vA  Q_c ' \eta_1 u_1
\\&
 -\int \vA \eta_1 \left(\dot c \Lambda Q_c +(c-\dot\rho)\partial_y\left( Q_c  +{u_1}\right) \right)
\\ & -  \int  \vA  u_1 \left(\dot c \Lambda  R_c +(c-\dot\rho)\partial_y \left( R_c  +{\eta_1}\right) \right).
\end{aligned}
\]
Now we complete the square to obtain
\begin{lem}
Let $(\eta_1, u_1)$ be satisfying \eqref{eq:eq_lin}, then  
\begin{equation}\label{dI}
\begin{aligned}
\dt \mathcal{I}
=&~{} \frac12  \int \vA' ~{}( 3 (\partial_y u_1)^2 +(1-c^2) u_1^2 + 3R_c u_1^2 )
  +\frac12 \int  \vA' (\eta_1+ \left(  \Qc - c \right) u_1 )^2
  \\&
 -\frac12 \int  \vA''' u_1^2
 -\frac12 \int  \vA R_c'  u_1^2-   \int  \vA  Q_c ' \eta_1 u_1  
 + \int  \vA' \eta_1 u_1^2
\\& - \dot c \int  \vA \left( \eta_1 \Lambda Q_c +u_1 \Lambda  R_c \right)
\\
& -  (c-\dot\rho)\int  \vA  \left( \eta_1 \partial_y \left( Q_c  +{u_1}\right) +u_1 \partial_y \left( R_c  +{\eta_1} \right) \right).
\end{aligned}
\end{equation}
\end{lem}
We want to find positivity in the previous identity. Firstly, we focus on the main term in \eqref{dI}. Using the definition of $\vA$ and $(\we,\wu)$ in \eqref{eq:vA} and \eqref{eq:w};  together with $\zA \partial_y u_1=\partial_y \wu- \frac{\zA'}{\zA}\wu$, we get
\[
\begin{aligned}
3 \int  \vA ' (\partial_y u_1)^2  -\int  \vA ''' u_1^2
=&~{}\int \left( 3(\partial_y \wu)^2+ \wu^2\left({\frac{\zA''}{\zA}}  - 2 \left(\frac{\zA'}{\zA}\right)^2\right) \right),
\end{aligned}
\]
and by the definition of $\we$ and $\wu$,  we conclude that 
\begin{equation}\label{eq:Main_dtI}
\begin{aligned}
 & \int \vA' [ 3 (\partial_y u_1)^2 +(1-c^2) u_1^2 + 3R_c u_1^2 ]
 \\
 & +\int  \vA' (\eta_1+ \left(  \Qc - c \right) u_1 )^2 - \int  \vA''' u_1^2
  \\
  &~{} =  
  \int \left( 3(\partial_y \wu)^2+ \wu^2\left(1-c^2+3\Rc+\frac{\zA''}{\zA}  - 2 \left(\frac{\zA'}{\zA}\right)^2\right) \right)
\\
&~{}  \quad + \int  (\we + \left(  \Qc - c \right) \wu )^2.
\end{aligned}
\end{equation}

Let us deal now with the modulation terms. Let us recall $I_4$ and $I_5$ in \eqref{eq:I_decomposition}, given by
\[
\begin{aligned}
I_4:= &~{} -\dot c \int \vA\left( \eta_1 \Lambda Q_c +u_1 \Lambda  R_c \right), \quad \hbox{and}
\\
I_5:= &~{} -  (c-\dot\rho)\int  \vA  \left( \eta_1 \partial_y \left( Q_c  +{u_1}\right) +u_1 \partial_y \left( R_c  +{\eta_1} \right) \right).
\end{aligned}
\]
First, we focus on $I_4$. Taking into account \eqref{eq:scales}, \eqref{eq:vA_prop}, \eqref{eq:w}, and using H\"older's inequality, we obtain
\begin{equation}\label{eq:I4} 
\begin{aligned}
|I_4|\lesssim&~{} |\dot c| (\|\we\|_{L^2}+\|\wu\|_{L^2})
\\
 \lesssim&~{} |\dot c| (\| \we+(\Qc-c)\wu\|_{L^2}+\|\wu\|_{L^2})
. 
\end{aligned}
\end{equation}
Similarly, 
\begin{equation}\label{eq:I5} 
\begin{aligned}
|I_5| \lesssim&~{} |\dot \rho-c| (\| \we\|_{L^2}^2+\|\wu\|_{L^2}^2+\| \we\|_{L^2}+\|\wu\|_{L^2})\\
 \lesssim&~{} |\dot \rho-c| (\| \we+(\Qc-c)\wu\|_{L^2}^2+\|\wu\|_{L^2}^2+\| \we+(\Qc-c)\wu\|_{L^2}+\|\wu\|_{L^2}).
\end{aligned}
\end{equation}
Finally, collecting \eqref{eq:Main_dtI}, \eqref{eq:I4} and \eqref{eq:I5}, in \eqref{dI}, one gets

\begin{prop}\label{prop:dtI}
There exists $C_1>0$, and $\delta_1$ such that for all $0<\delta <\delta_1$, the following holds. Assume that for all $t\geq0$, \eqref{eq:small}  holds. Assume that $A$ in \eqref{eq:scales} is sufficiently large. Then
\begin{equation}\label{cota_I}\begin{aligned}
\dt \mathcal{I}
\geq&~{}
\frac12 \int \left( 3(\partial_y \wu)^2+ \wu^2\left(1-c^2+3\Rc+\frac{\zA''}{{\zA}}  - 2 \left(\frac{\zA'}{\zA}\right)^2\right) \right)
\\
& + \frac12 \int  (\we + \left(  \Qc - c \right) \wu )^2
\\&
-C_1(\|u_1\|_{\infty}+ |\dot \rho-c|)  (\|\we+(\Qc-c)\wu\|_{L^2}^2+\|\wu\|_{L^2}^2)
 \\&
 -C_1  |\dot \rho-c| (\| \we+(\Qc-c)\wu\|_{L^2}+\|\wu\|_{L^2})
 \\&
   -C_1  |\dot c| ( \| \we+(\Qc-c)\wu\|_{L^2}+\|\wu\|_{L^2}) 
  \\& 
-\frac12 \int  \vA R_c' u_1^2
-   \int  \vA  Q_c ' \eta_1 u_1.
\end{aligned}
\end{equation}
\end{prop}

\subsection{Transformed problem}\label{Sec:4}

From now on we shall fix the value of $A$. Let
\begin{equation}\label{eq:A}
A=\delta^{-1}.
\end{equation}
Estimate \eqref{cota_I} in Proposition \ref{prop:dtI} is not enough to conclude local decay of solitary wave perturbations since it contains several big negative terms. Let us fix $\varepsilon>0$. Let us consider the change of variable from \eqref{eq:z_cv},
\[
\bd{z} = \Opg \bd{J}\bd{ L}\bd{v}, 
\]
where $\bd{J}$ and $\bd{L}$ are given in \eqref{eq:LL}. The above change of variable is equivalent to
	\begin{equation}\label{def_z}
	\begin{aligned}
	& \zb  =\Opg ( L u_1 +( Q_c-c) \eta_1 ), \\
	& \zc  = \Opg \left( \eta_1 + (Q_c-c)  u_1 \right).
	\end{aligned}
	\end{equation}
We have $ \partial_t \bd{z} =\Opg \bd{J}\bd{ L}  \partial_t \bd{v} +\Opg \bd{J} (\partial_t \bd{ L})\bd{v}$. Then, we obtain from \eqref{eq:u_TD} and \eqref{eq:eq_lin},
\[
\begin{aligned}
 \partial_t \bd{z}  = &~{}- \Opg \bd{J}\bd{ L}  (1-\varepsilon \partial_y^2) \partial_y \bd{z} +(\dot \rho-c) \Opg \bd{J}\bd{ L}({\bf T}_c + \partial_y \bd{v}) \\
 &~{} -\dot c \Opg \bd{J}\bd{ L} {\bf D}_c + \Opg \bd{J}\bd{ L}\NN ({\bf v})+\Opg \bd{J} (\partial_t \bd{ L})\bd{v}\\
 = &~{} -\bd{J}\bd{ L}  \partial_y\bd{z}  - [ \Opg \bd{J}\bd{ L} , (1-\varepsilon \partial_y^2) ]  \partial_y \bd{z} + (\dot \rho-c) \Opg \bd{J}\bd{ L}({\bf T}_c + \partial_y \bd{v})\\
 &~{} -\dot c \Opg \bd{J}\bd{ L} {\bf D}_c + \Opg \bd{J}\bd{ L}\NN ({\bf v})+\Opg \bd{J} (\partial_t \bd{ L})\bd{v}.
\end{aligned}
\]
Notice that $\bd{J}\bd{ L} {\bf T}_c ={\bf 0}$ and $\bd{J}\bd{ L} {\bf D}_c = {\bf Q}_c$ from \eqref{calculo_basico}. We compute
\[
\begin{aligned}
 &- [ \Opg \bd{J}\bd{ L} , (1-\varepsilon \partial_y^2) ]  \partial_y \bd{z} \\
  &~{} \quad = -\gar   \Opg  \begin{pmatrix} R_c'' \partial_y \zc  + 2R_c' \partial_y^2 \zc   +Q_c'' \partial_y \zb  + 2Q_c' \partial_y^2 \zb   \\ Q_c'' \partial_y \zc  + 2Q_c' \partial_y^2 \zc    \end{pmatrix}.
\end{aligned}
\]
Finally,
\[
\begin{aligned}
\bd{J} (\partial_t \bd{ L})\bd{v} = \dot c \begin{pmatrix} \Lambda R_c u_1 +(\Lambda Q_c-1) \eta_1 \\  (\Lambda Q_c-1)u_1 \end{pmatrix}.
\end{aligned}
\]
Therefore, we get 
\[
\begin{aligned}
 \partial_t \bd{z}  
 = &~{} -\bd{J}\bd{ L}  \partial_y\bd{z}  - [ \Opg \bd{J}\bd{ L} , (1-\varepsilon \partial_y^2) ]  \partial_y \bd{z} + (\dot \rho-c) \Opg \bd{J}\bd{ L}(\partial_y \bd{v})\\
 &~{} -\dot c \Opg {\bf Q}_c + \Opg \bd{J}\bd{ L}\NN ({\bf v})+\Opg \bd{J} (\partial_t \bd{ L})\bd{v},
\end{aligned}
\]
and in terms of each coordinate, we get the transformed system (compare with \eqref{eq:eq_lin})
	\begin{equation}\label{eq:z}
	\begin{aligned}
	\partial_t \zb  =& ~{} - L \partial_y \zc  - (Q_c-c) \partial_y \zb   +M_1+M_{1,\gar}+M_{1,c},
	\\
	\partial_t \zc  =& ~{} -   \partial_y \zb  - (Q_c-c) \partial_y \zc  + M_2+M_{2,\gar}+M_{2,c},
	\end{aligned}
	\end{equation}
and the nonlinear terms $M_1$ and $M_2$ are given by
	\begin{equation}\label{eq:M}
	\begin{aligned}
	M_1:=&~{} 
	\Opg  ( L   N_2 +(Q_c-c) N_1)
	,
	\\
	M_2 :=&~{}\Opg  (N_1 + (Q_c-c) N_2),
	\end{aligned}
	\end{equation}
	where $N_1$ and $N_2$ are given in \eqref{eq:L_N};
	 the error terms related to the regularization
		\begin{equation}\label{eq:Mgar}
	\begin{aligned}
	M_{1,\gar}:=&~{} 
	- \gar \Opg \left(  R_c'' \partial_y \zc  + 2R_c' \partial_y^2 \zc   +Q_c''  \partial_y \zb  + 2Q_c' \partial_y^2 \zb  \right)
	,
	\\
	M_{2,\gar} :=&~{} -\gar \Opg (Q_c''  \partial_y \zc  + 2Q_c' \partial_y^2 \zc ), 
	\end{aligned}
	\end{equation}
	as well as, the modulation terms $M_{1,c}$ and $M_{2,c}$ are given by
		\begin{equation}\label{eq:Mc}
	\begin{aligned}
	M_{1,c}:=&~{}
	 -\dot c \Opg ~{} (R_c - \Lambda R_c u_1 - (\Lambda Q_c-1) \eta_1 )
	 \\&+(\dot\rho-c)\left[ \partial_y \zb -\Opg\left( \Qc' \eta_1 +\Rc' u_1\right)\right]
	,\\
	M_{2,c}:=&- \dot c \Opg (Q_c -(\Lambda Q_c-1)u_1 ) 
	\\&+(\dot\rho-c) \left[ \partial_y \zc -\Opg (\Qc' u_1) \right].
	\end{aligned}
	\end{equation}
System \eqref{eq:z} will have better properties than the original one. Indeed, recall that $ \pB =\chi_A^2\varphi_B$. Set now
\begin{equation}\label{eq:def_J}
\J=\int    \pB (y) \zb (t,y) \zc (t,y)dy ,\quad \hbox{and}\quad  \et_i =\chi_A \zB \z_i, \quad i=1,2.
\end{equation}
Finally, set
\begin{equation}\label{eq:B_gar}
B=\delta^{-1/6},\quad \gar= B^{-2} .
\end{equation}
Notice that $\varepsilon=\delta^{1/3}$ and $e^{-\gamma A}\ll\delta^N$ for all $N$. Recall \eqref{eq:def_J} and \eqref{eq:z}. We get
\[
\begin{aligned}
\dt\mathcal{J}=&
			-\int \pB \zc ( L \partial_y \zc   + (Q_c -c) \partial_y \zb  ) +\int \pB \zc (M_1+M_{1,\gar}+M_{1,c})
			\\&
			- \int \pB \zb  ( \partial_y \zb  +(Q_c-c)\partial_y \zc )+ \int \pB \zb (M_2+M_{2,\gar}+M_{2,c})\\
			=&
			-\int \pB ( \zc  L \partial_y \zc  + \zb  \partial_y \zb ) - \int \pB Q_c  (\zc  \partial_y \zb +\zb  \partial_y \zc )
			- c \int   \pB' \zb \zc  \\&
			+\int \pB (\zc  M_1+\zb  M_2)+\int \pB (\zc  M_{1,\gar}+\zb  M_{2,\gar})
			+ \int \pB (\zc  M_{1,c} +\zb  M_{2,c})
			\\
			=:&~{}J_1+J_2+J_3+J_4+J_5+J_6.
\end{aligned}
\]
First, we focus on $J_1$. Applying the identity \eqref{eq:LP} with $V_0=1+R_c$ and integrating by parts, one gets
\[
\begin{aligned}
J_1=&~{} - \int \pB \left( \zc  L \partial_y \zc  +\frac12\partial_y (\zb ^2) \right) \\
=&~{}  \frac12\int \pB' ( 3(\partial_y\zc )^2+(1+R_c) \zc ^2+\zb ^2) + \frac12\int \pB R_c' \zc ^2 - \frac12\int \pB''' \zc ^2.
\end{aligned}
\]
For $J_2$, we obtain
\[
\begin{aligned}
J_2
=& - \int \pB Q_c  \partial_y  (\zb \zc ) = \int ( \pB' Q_c +\psi Q_c ' ) \zb \zc .
\end{aligned}
\]
Hence
\[
\begin{aligned}
\dt\mathcal{J}=& ~{} \frac12\int \pB' ( 3(\partial_y\zc )^2+(1+R_c) \zc ^2+\zb ^2) \\
&~{} - \frac12\int \pB''' \zc ^2 +\int ( \pB' (Q_c-c) +\psi Q_c ' ) \zb \zc  + \frac12\int \pB R_c' \zc ^2 
\\
&~{} +\int \pB (\zc  M_1+\zb  M_2)+\int \pB (\zc  M_{1,\gar}+\zb  M_{2,\gar})
+ \int \pB (\zc  M_{1,c} +\zb  M_{2,c}).
\end{aligned}
\]
Gathering the previous estimates, and completing the square as in $\mathcal I'$, we get 
\begin{lem}
One has
\begin{equation}\label{dJ}
\begin{aligned}
\dt \mathcal{J}(t)= &~{}  \frac12\int \pB' ( 3(\partial_y\zc )^2+ (1-c^2) \zc ^2 + 3R_c \zc ^2) \\
&~{}  +\frac12\int \pB' ( \zb +(Q_c-c)\zc )^2 
- \frac12\int \pB''' \zc ^2
\\&~{}+ \frac12\int \pB  ( R_c' \zc ^2 +2Q_c '  \zb \zc ) 
 +\int \pB (\zc  M_1+\zb  M_2)
 \\&~{}+\int \pB (\zc  M_{1,\gar}+\zb  M_{2,\gar})
+ \int \pB (\zc  M_{1,c} +\zb  M_{2,c}).
\end{aligned}
\end{equation}
\end{lem}
The identity \eqref{dJ} has similarities with the identity \eqref{dI}, however this time potential terms are better behaved. Let us check this point. First, we will introduce the following identities, that were proved in \cite{Mau,MaMu}. 
By definition of $ \pB $ in \eqref{eq:psi_eta} it follows that
\begin{equation}\label{eq:psi_deriv}
\begin{aligned}
\pB' =&~{}\chi_A^2 \zB^2+(\chi_A^2)'\varphi_B,\quad \pB'' = \chi_A^2 (\zB^2)'+2(\chi_A^2)' \zB^2+(\chi_A^2)''\varphi_B,\\
\pB''' =& ~{}\chi_A^2 (\zB^2)''+3(\chi_A^2)' (\zB^2)'+3(\chi_A^2)'' \zB^2+(\chi_A^2)'''\varphi_B.
\end{aligned}
\end{equation}
Additionally, let $P\in W^{1,\infty}(\R)$, $P=P(y)$ and $\et_i$ be as in \eqref{eq:def_J}. Then 
		\begin{equation}\label{eq:P_CzB_zix}
	\begin{aligned}
	\int P\chi_A^2\zB^2(\partial_y \z_i)^2 
	=&	\int P (\partial_y \et_i)^2 + \int   \left( P' \frac{\zB'}{\zB}+P\frac{\zB''}{\zB}\right) \et_i^2 +\int  \mathcal{E}_1(P)\zB^2 \z_i^2,
	\end{aligned}
	\end{equation}
	\begin{equation}\label{eq:claimE1}
	\begin{aligned}
	\mathcal{E}_1(P)
	:= P  \left( \chi_A''\chi_A+(\chi_A^2)' \frac{\zB'}{\zB}\right)
+ \frac12 P'(\chi_A^2)' .
	\end{aligned}
	\end{equation}
	Note that
	\begin{equation}\label{cota_final_E1}
	|\mathcal{E}_1 (P) |\lesssim 
	A^{-1}\|P' \|_{L^\infty(A\leq|y|\leq2A)} 
	+ (AB)^{-1} \|P\|_{L^\infty (A\leq|y|\leq2A)}.
	\end{equation}
For further purposes, we need the following easy consequences: 
	for $P\equiv 1$, we get
	\begin{equation}\label{eq:CzB_zix}
	\begin{aligned}
	\int  \chi_A^2\zB^2(\partial_y \z_i)^2 
	=&~{} 	\int  (\partial_y \et_i)^2 +
	\int     
	\frac{\zB''}{\zB} \et_i^2
	+\int  \mathcal{E}_1 \zB^2 \z_i^2,
\\	
\mathcal{E}_1 = &~{} \mathcal{E}_1(1) = \chi_A \bigg(\chi_A'' +2 \chi_A' \frac{\zB'}{\zB}\bigg).
	\end{aligned}
	 \end{equation}
	Additionally, from  \eqref{eq:CzB_zix}, \eqref{eq:z11} and \eqref{cota_final_E1}, one has the following estimate:
	\begin{equation}\label{eq:CZzx}
	\begin{aligned}
	\| \chi_A\zB \partial_y \z_i\| ^2
	\lesssim & ~{}  \| \partial_y \et_i\|_{L^2}^2+B^{-1}\| \et_i\|_{L^2}^2
	+ (AB)^{-1}\| \zB \z_i\|_{L^2}^2.
	\end{aligned}
	\end{equation}

Now, let us focus on the main term of the identity virial on  \eqref{dJ}, given by
\[
\begin{aligned}
\widetilde{J_{1}}=&~{} \frac12\int \pB' ( 3(\partial_y\zc )^2+ (1-c^2) \zc ^2 + 3R_c \zc ^2)\\
&~{} +\frac12\int \pB' ( \zb +(Q_c-c)\zc )^2 
 - \frac12\int \pB''' \zc ^2.
\end{aligned}
\]
 Recalling the definition of $\et_i=\chi_A \zB \z_i$, \eqref{eq:psi_deriv} and 
applying  \eqref{eq:CzB_zix}, we obtain
\[
\begin{aligned}
\int (\chi_A^2\vB)' (\partial_y \zc )^2
=&~{} \int  (\partial_{y} \etc)^2
	+ \int    \frac{\zB''}{\zB} \etc^2
	+\int  \mathcal{E}_1 \zB^2 \zc ^2
	+\int (\chi_A^2)'\vB (\partial_y \zc )^2,
\end{aligned}\]
that leads to
 \[
 \begin{aligned}
\widetilde{J_1}=&\frac12 \int ( {3}(\partial_{y} \etc)^2 + (1-c^2) \etc^2 + 3R_c \etc^2) +\frac12\int ( \etb+(Q_c-c)\etc)^2
+E_{A,B},
 \end{aligned}
 \]
 where the error term $E_{A,B}$ is given by
\begin{equation}\label{eq:EAB}
\begin{aligned}
E_{A,B}
 =&~{}
	\frac12 \int   \bigg( {3}\frac{\zB''}{\zB} - \frac{(\zB^2)''}{\zB^2}\bigg) \etc^2
	+\frac3{2}\int  \big(\mathcal{E}_1 ~{}  \zB^2 \zc ^2+ (\chi_A^2)'\vB (\partial_y \zc )^2\big)
\\&
+ \frac12 \int (\chi_A^2)'\vB \big[  (1-c^2) \zc ^2 + 3R_c \zc ^2+ ( \zb +(Q_c-c)\zc )^2 \big]
\\&
 -\frac12 \int (3(\chi_A^2)' (\zB^2)'+3(\chi_A^2)'' \zB^2+(\chi_A^2)'''\varphi_B) \zc ^2 
 :=E_1+E_2+E_3+E_4.
\end{aligned}
\end{equation}

For the purposes of this work, we include the following result. 

\begin{lem}[\cite{MaMu}] 
We have
\begin{equation}\label{v1_mejorada}
\begin{aligned}
\|(1-\gar\partial_{y}^{2})^{-1} L g \|_{L^2}\lesssim &~{}\|g\|_{L^{2}} +\gar^{-1/2}\left\| \partial_{y} g\right\|_{L^{2}}.
\end{aligned}
\end{equation}
\end{lem}
Recall $\zb ,\zc $ defined in \eqref{def_z}. The following lemma follows the spirit of the results presented on \cite{Mau,KMMV20,MaMu}, slightly different due to the new change of variable used in order to get the transformed system in the present work (see \eqref{eq:z_cv}).

\begin{lem}\label{lem:z_w}
Recall \eqref{eq:w}. Let  $1\leq K\leq A$ be fixed. Then one has
	\begin{enumerate}[(a)]
		\item\label{it:z1_w1}  Estimates on $\zb $ and $\wu$:
		\begin{equation}\label{eq:z1_w1}
		\begin{aligned}
		\|\zeta_K \zb \|\lesssim &~{} \|\wu \|_{L^2}+\gar^{-1/2}\|\partial_y \wu \|_{L^2}+\|\we+(\Qc-c)\wu\|_{L^2},
		\\
		 \|\zeta_K \partial_y \zb \|\lesssim &~{}
		\gar^{-1} \left(  \| \wu  \|_{L^2} + \|\partial_y \wu  \|_{L^2} \right)+ \gar^{-1/2} \|\we+(\Qc-c)\wu \|_{L^2}. 
		\end{aligned}
		\end{equation} 
		\item\label{ite:z2_w2}
		Estimates on $\zc $ and $\we$:
		\begin{equation}\label{eq:z2_w2}
		\begin{aligned}
		\| \zeta_K \zc \|_{L^2}\lesssim  \| \we+(\Qc-c)\wu\|_{L^2}, &\quad 
		\|\zeta_K \partial_y \zc \|_{L^2} \lesssim \gar^{-1/2}\|\we+(\Qc-c)\wu\|_{L^2},\\
		\|\zeta_K \partial_y^2 \zc \|_{L^2}\lesssim~{} \gar^{-1}& \| \we+(\Qc-c)\wu\|_{L^2}.
		\end{aligned}
		\end{equation}
		\item 
		Estimates on $u_1$ and $\wu$:
		\begin{equation}\label{eq:sech_v1_w1}
		\begin{aligned}
		\left\|\sech \left( \frac{y}{K}\right) u_1\right\|_{L^2} \lesssim &~{} \|\wu \|_{L^2},\quad \left\|\sech \left( \frac{y}{K}\right) \partial_{y} u_1\right\|_{L^2}	\lesssim  \|\partial_y \wu \|_{L^2}+ \| \wu \|_{L^2}.
		\end{aligned}
		\end{equation} 
		\item 
		Estimates on $\eta_1+(\Qc-c) u_1$ and $\we+(\Qc-c)\wu$: 
		\begin{equation}\label{eq:sech_v2_w2}
		\begin{gathered}
		\left\| \sech \left( \frac{y}{K}\right) (\eta_1+(\Qc-c)u_1)\right\|_{L^2}\lesssim~{}  \| \we+(\Qc-c)\wu\|_{L^2}.
		\end{gathered}
		\end{equation}
	\end{enumerate}
\end{lem}

\begin{proof}[Proof of Lemma \ref{lem:z_w}]
Let us focus on \eqref{it:z1_w1}.
Recalling $L$ in \eqref{eq:L_N} and 	using that $\zeta_{K}L(u_1)=L(\zeta_{K} u_1)+2\zeta_{K}' \partial_y  u_1+\zeta_{K}'' u_1$, jointly  to \eqref{eq:sech_Opg} and Lemma \ref{lem:est_IOp}, we obtain
		\[	
		\begin{aligned}
		\|\zeta_{K} \zb\|_{L^{2}}\lesssim&~{} \| (1-\gar \partial_{y}^{2})^{-1} (\zeta_{K} L u_1+(\Qc-c)\zeta_{K} \eta_1 )\|_{L^2}
		\\
		\lesssim&~{} \| (1-\gar \partial_{y}^{2})^{-1} [L(\zeta_{K}  u_1)+2\zeta_{K}' \partial_y  u_1+\zeta_{K}'' u_1]\|_{L^2}+\|(\Qc-c)\zeta_{K} \eta_1\|_{L^2}
		\\
		\lesssim&~{} \| (1-\gar \partial_{y}^{2})^{-1} L(\zeta_{K}  u_1)\|_{L^2}
					+\|2\zeta_{K}' \partial_y  u_1+\zeta_{K}'' u_1\|_{L^2}
					+\|(\Qc-c)\zeta_{K} \eta_1\|_{L^2}.
		\end{aligned}
		\]		
Therefore, recalling that $|c|<1$; and from \eqref{v1_mejorada}, \eqref{eq:z11} and \eqref{eq:z'/z}; , one obtains
		\[	
		\begin{aligned}
		\|\zeta_{K} \zb\|_{L^{2}}
		\lesssim&~{}  \|\zeta_{K} u_1 \|_{L^2}+\gar^{-1/2}\|\partial_y(\zeta_{K} u_1) \|_{L^2}
				\\&
					+\|2\zeta_{K}' \partial_y  u_1+\zeta_{K}'' u_1\|_{L^2}
					+\|\zeta_{K} \eta_1\|_{L^2}
		\\
		\lesssim&~{}  \|\wu \|_{L^2}+\gar^{-1/2}\|\partial_y \wu \|_{L^2}
					+\|\we+(\Qc-c)\wu\|_{L^2}.
		\end{aligned} 
		\]
Similarly, for the second inequality, using Lemma \ref{lem:est_IOp}, \eqref{eq:sech_Opg_p}, and  \eqref{eq:sech_Opg_1pp}, we have
\		\[	
		\begin{aligned}
		\|\zeta_{K} \partial_y \zb\|_{L^{2}}\lesssim&~{} \| \zeta_{K} (1-\gar \partial_{y}^{2})^{-1} \partial_y ( L u_1+(\Qc-c)\zeta_{K} \eta_1 )\|_{L^2}
		\\
		\lesssim&~{} (\gar^{-1}+1)\| \zeta_{K} \partial_y u_1\|_{L^2}+\gar^{-1/2}\|(\Qc-c)\zeta_{K} \eta_1\|_{L^2}
		\\
		\lesssim&~{}\gar^{-1} \left(  \| \wu  \|_{L^2} + \|\partial_y \wu  \|_{L^2} \right)+ \gar^{-1/2} \|\we+(\Qc-c)\wu \|_{L^2}.
		\end{aligned}
		\]
This ends the proof of the first statement. The proof of \eqref{ite:z2_w2} follows directly from the definition of $\zc $, together with \eqref{eq:sech_Opg}, \eqref{eq:sech_Opg_p}, or \eqref{eq:sech_Opg_1pp} and Lemma \ref{lem:est_IOp}, respectively.  The rest of the estimates are standard. See \cite{MaMu} for similar statements.
\end{proof}

Now we introduce an auxiliary lemma which will help us to handle with the terms in forthcoming sections. 

\begin{lem}\label{lem:sech_pz}
Let $\gamma=(1-c^2)^{1/2}$. It holds
\begin{equation}\label{eq:Q_z2x}
\begin{aligned}
 \left\| \zA \sech(\gamma y) \partial_y \z_i \right\|_{L^2}
 \lesssim &~{}   \| \et_i\|_{L^2}+\| \partial_y \et_i\|_{L^2}+\sech^{1/2} \left(\gamma A\right)  \left\| \sech^{1/2} \left(\gamma y\right) \partial_y \z_i\right\|_{L^2}.
\end{aligned}
\end{equation}
\end{lem}

\begin{proof}
Noticing that
\[
\chi_A \zB \partial_y \z_i=  \partial_y \et_i- \chi_A'\zB \zc  - \frac{\zB'}{\zB} \et_i,
\] 
 it follows that 
\begin{equation}\label{eq:sech_z2x}
\begin{aligned}
 \sech^2 \left(\gamma  y\right)  (\partial_y \z_i)^2
 =&~{} \sech^2 \left(\gamma  y\right) \chi_A^2 (\partial_y \z_i)^2+(1-\chi_A^2)\sech^2 \left(\gamma y\right)  (\partial_y \z_i)^2
 \\
 \lesssim&~{} 
 \sech^2 \left(\gamma  y\right)\zB^{-2}\bigg(  (\partial_y \et_i)^2+ (\chi_A'\zB)^2 \z_i^2 + \left(\frac{\zB'}{\zB}\right)^2 \et_i^2 \bigg)
 \\&+\sech \left(\gamma  A\right) \sech \left(\gamma  y\right) (\partial_y \z_i)^2
 .
\end{aligned}
\end{equation}
Then,  from \eqref{eq:sech_z2x} we obtain the following inequality
\[
\|\zA\sech(\gamma y) \partial_y \z_i\|_{L^2}\lesssim  \| \et_i\|_{L^2}+\| \partial_y \et_i\|_{L^2}+\sech^{1/2} \left(\gamma A\right) \left\| \sech^{1/2}(\gamma y) \partial_y \z_i\right\|_{L^2}.
\]
This last estimate proves \eqref{eq:Q_z2x}.
\end{proof}

Let us come back to \eqref{eq:EAB}. Using \eqref{eq:z'/z}, we obtain
\[
\begin{aligned}
 |E_1| \lesssim  B^{-1}\|\etc\|^2_{L^2}.
\end{aligned}
\]
As for $E_2$, recalling \eqref{eq:CzB_zix}, using \eqref{eq:vB_psi_prop} and  \eqref{eq:chiA_zA}
\[
\begin{aligned}
| E_2|
	\lesssim&{}~ A^{-1}B (\|\zB \zc \|^2_{L^2}+ \| \chi_A  \partial_y \zc \|_{L^2}^2)
	\\
	\lesssim&{}~ A^{-1}B (\|\zB \zc \|^2_{L^2}+ \| \zA^2  \partial_y \zc \|_{L^2}^2).
\end{aligned}
\]
For the third term, we use \eqref{eq:chiA_zA}
\[
\begin{aligned}
 |E_3|
 =&~{}  \frac12 \left| \int (\chi_A^2)'\vB \big[  (1-c^2) \zc ^2 + 3R_c \zc ^2+ ( \zb +(Q_c-c)\zc )^2 \big]\right|
 \\
 \lesssim&~{} A^{-1}B \big(\| \zA \zc \|_{L^2}^2 + \| \zA R_c^{1/2} \zc \|_{L^2}^2+ \| \zA( \zb +(Q_c-c)\zc )\|_{L^2}^2.
\end{aligned}
\]
The last term is bounded as follows:
\[
\begin{aligned}
 |E_4|=&~{} \frac12 \left|\int (3(\chi_A^2)' (\zB^2)'+3(\chi_A^2)'' \zB^2+(\chi_A^2)'''\varphi_B) \zc ^2 \right|
 \\  \lesssim&~{}  (AB)^{-1} \|  \zA \zc \|_{L^2}^2,
\end{aligned}
\]
after using \eqref{eq:z'/z}. Then, collecting the previous terms and using \eqref{eq:z2_w2}, together with \eqref{eq:z1_w1}, we conclude that
\begin{equation}\label{eq:EAB_f} 
\begin{aligned}
|E_{A,B}| 	\lesssim &~{} B^{-1}\|\etc\|_{L^2}^2
			+A^{-1}B\gar^{-1}\left( \| \we+(\Qc-c)\wu\|_{L^2}^2+\|\wu\|_{L^2}^2+\|\partial_y \wu\|_{L^2}^2 \right).	
\end{aligned}				
\end{equation}
Let us consider the following decomposition of $J_4$:
\[
J_4=\int \chi_A^2\vB \zb  M_2+\int \chi_A^2\vB \zc  M_1=:J_{4,1}+J_{4,2}.
\]
Recall $ \pB $ in \eqref{eq:psi_eta}.  From $M_2$ in \eqref{eq:M}, and after using H\"older's inequality, one gets
\[
\begin{aligned}
|J_{4,1}|=&~{}\left|\int \chi_A^2\vB \zb  \Opg  (N_1 + (Q_c-c) N_2) \right|\\
\lesssim &~{}\| \chi_A\vB \zb \|_{L^2}  \|\chi_A\Opg  (N_1 + (Q_c-c) N_2) \|_{L^2}.
\end{aligned}
\]
Replacing \eqref{eq:L_N} and applying \eqref{eq:sech_Opg_p}, we obtain
\[
\begin{aligned}
|J_{4,1}|
\lesssim &~{} B \gar^{-1/2}\| \zA^2 \zb \|_{L^2}  \|\zA ( 2 \eta_1 u_1 + (Q_c-c) u_1^2) \|_{L^2}\\
\lesssim &~{} B \gar^{-1/2} \|u_1\|_{L^\infty}\| \zA^2 \zb \|_{L^2}  \|2 \we + (Q_c-c) \wu \|_{L^2}\\
\lesssim &~{} B \gar^{-1/2} \|u_1\|_{L^\infty}\| \zA^2 \zb \|_{L^2}  (\|\wu\|_{L^2}+\| \we + (Q_c-c) \wu \|_{L^2}).
\end{aligned}
\]
Recall $M_1$ in \eqref{eq:M}. After using H\"older's inequality, \eqref{eq:chiA_zA}, \eqref{eq:sech_Opg} and \eqref{eq:sech_Opg_1pp}, one gets
\[
\begin{aligned}
|J_{4,2}|=&~{}\left| \int \chi_A^2\vB  \zc  \Opg  ( L   N_2 +(Q_c-c) N_1) \right|
	\\ 
	\lesssim&~{} B \gar^{-1}\|u_1\|_{L^\infty}\|  \zA  \zc  \|_{L^2} \|\zA (\partial_y u_1 +(Q_c-c) \eta_1) \|
		\\ 
	\lesssim&~{} B \gar^{-1}\|u_1\|_{L^\infty}\|  \zA  \zc  \|_{L^2} \| \partial_y \wu-\zA'u_1+(Q_c-c) \we) \|
			\\ 
	\lesssim&~{} B \gar^{-1}\|u_1\|_{L^\infty}\|  \zA  \zc  \|_{L^2}\big( \| \partial_y \wu\|_{L^2}+\|\wu\|_{L^2}+\| \we+(\Qc-c)\wu \|_{L^2}\big).
\end{aligned}
\]
We conclude, after gathering the previous terms and using \eqref{eq:z1_w1} along with \eqref{eq:z2_w2}, that
\begin{equation}\label{eq:J4} 
\begin{aligned}
|J_4|\lesssim&~{} B \gar^{-1}\|u_1\|_{L^\infty}\big( \| \partial_y \wu\|_{L^2}^2+\|\wu\|_{L^2}^2+\| \we+(\Qc-c)\wu \|^2_{L^2}\big).
\end{aligned}\end{equation}
Let us define an auxiliary function $\phi=\sech(y/10)$ and consider the following decomposition of $J_5$
\[
J_5=\int \pB \zc  M_{1,\gar}+\int \pB \zb  M_{2,\gar}=J_{5,1}+J_{5,2}.
\]
Firstly, we recall $M_{1,\gar}$ in \eqref{eq:Mgar}, and using \eqref{eq:vB_psi_prop} together with \eqref{eq:chiA_zA}, one gets
\[\begin{aligned}
|J_{5,1}|=&~{}  \gar \left| \int \chi_A^2\vB \zc  \big(\Opg \left(  R_c''  \partial_y \zc  + 2R_c' \partial_y^2  \zc   +Q_c''  \partial_y \zb  + 2Q_c' \partial_y^2 \zb  \right) \big)\right|
\\
\lesssim&~{} \gar \| \chi_A\vB \phi \zc \|_{L^2}\\
&~{}\times  \left\| \chi_A \phi^{-1} \Opg \left(  R_c''  \partial_y \zc  + 2R_c' \partial_y^2  \zc   +Q_c''  \partial_y \zb  + 2Q_c' \partial_y^2 \zb  \right) \big) \right\|_{L^2}
\\
\lesssim&~{} \gar \| \chi_A \zB \zc \|_{L^2}
\\
&~{}\times  \left\| \zA^2\phi^{-1} \Opg \left( - R_c''  \partial_y \zc  + 2\partial_y(R_c' \partial_y  \zc  )-Q_c''  \partial_y \zb  + 2\partial_y (Q_c' \partial_y \zb ) \right) \big)\right\|_{L^2}
\\
\lesssim &~{} \gar  \| \etc\|_{L^2} \left\|\zA^2 \phi^{-1} \Opg \left(  R_c''  \partial_y \zc  - 2\partial_y(R_c' \partial_y  \zc  )\right)\right\|_{L^2}
\\&+\gar  \| \etc\|_{L^2} \left\| \zA^2 \phi^{-1} \Opg\left(Q_c''  \partial_y \zb  - 2\partial_y (Q_c' \partial_y \zb ) \right) \right\|_{L^2}.
\end{aligned}
\]
Using \eqref{eq:sech_Opg}, \eqref{eq:sech_Opg_p} and \eqref{eq:cosh_X_x}, we obtain
\[
\begin{aligned}
|J_{5,1}|\lesssim&~{} \gar  \| \etc\|_{L^2} \bigg(\|\zA^2 \phi^{-1}  R_c''  \partial_y \zc  \|_{L^2}+\gar^{-1/2}\| \zA^2 \phi^{-1}  R_c' \partial_y  \zc  \|_{L^2}
\\
&~{} \qquad \qquad +\|\zA^2 \phi^{-1}  \Qc''   \partial_y \zb \|_{L^2} + \gar^{-1/2}\|\zA^2 \phi^{-1}  Q_c' \partial_y \zb \|_{L^2}\bigg)
\\
\lesssim&~{} \gar^{1/2}  \| \etc\|_{L^2} \bigg(\|\zA^2 \phi^{-1}  R_c''  \partial_y \zc  \|_{L^2}+\| \zA^2 \phi^{-1}  R_c' \partial_y  \zc  \|_{L^2}
\\
&~{} \qquad \qquad \quad +\|\zA^2 \phi^{-1}  \Qc''  \partial_y \zb \|_{L^2} + \|\zA^2 \phi^{-1}  Q_c' \partial_y \zb \|_{L^2}\bigg).
\end{aligned}
\]
Now, applying Lemma \ref{lem:sech_pz}, \eqref{eq:z2_w2} and \eqref{eq:z1_w1},
\[
\begin{aligned}
|J_{5,1}|
\lesssim&~{} \gar^{1/2}  \| \etc\|_{L^2} \bigg(
									\| \etb\|_{L^2}+\| \etc\|_{L^2}
									+\| \partial_y \etb\|_{L^2}
									+\| \partial_y \etc\|_{L^2}
									\\&
									\qquad \qquad \quad +\sech^{1/2} \left((1-c^2)^{1/2} A\right) \\
									& \qquad\qquad\qquad \times \left(\|\sech^{1/2}((1-c^2)^{1/2}y) \partial_y \zc \|_{L^2}
									+\|\sech^{1/2}((1-c^2)^{1/2}y) \partial_y \zb \|_{L^2}\right)
							\bigg)
\\
\lesssim&~{} \gar^{1/2}  \| \etc\|_{L^2} \bigg(
									\| \etb\|_{L^2}+\| \etc\|_{L^2}
									+\| \partial_y \etb\|_{L^2}
									+\| \partial_y \etc\|_{L^2}
									\\&
									\qquad \qquad \quad +\gar^{-1}\sech^{1/2} \left((1-c^2)^{1/2} A\right) 
									\\
									& \qquad\qquad\qquad \times \left(\|  \we+(\Qc-c)\wu\|_{L^2}
									        +\| \wu\|_{L^2}+\|\partial_y \wu\|_{L^2}\right)
							\bigg)
\\
\lesssim&~{} \gar^{1/2}  \| \etc\|_{L^2} \bigg(
									\| \etb+(\Qc-c)\etc\|_{L^2}
									+\| \etc\|_{L^2}
									+ \| \partial_y \etb\|_{L^2}
									+\| \partial_y \etc\|_{L^2}
									\\&
									\qquad \qquad \qquad +\| \wu\|_{L^2}+\|\partial_y \wu\|_{L^2}
									+\|  \we+(\Qc-c)\wu\|_{L^2}
							\bigg).
\\
\lesssim&~{} 
		\gar^{1/2} \| \partial_y \etb+(\Qc-c)\partial_y \etc\|_{L^2}\|\etc\|_{L^2}
		\\
		& +\gar^{1/2}  \big(
					\| \etb+(\Qc-c)\etc\|_{L^2}^2
					+\| \etc\|_{L^2}^2
					+\| \partial_y \etc\|_{L^2}^2\big)
\\&
		+\gar^{1/2}  \big(\| \wu\|_{L^2}^2+\|\partial_y \wu\|_{L^2}^2
					+\|  \we+(\Qc-c)\wu\|_{L^2}^2
							\big).
\end{aligned}
\]

For $J_{5,2}$. Similarly, using \eqref{eq:vB_psi_prop} and \eqref{eq:chiA_zA}; and Lemma \ref{lem:sech_pz} together with \eqref{eq:z2_w2}, one gets
\[
\begin{aligned}
|J_{5,2}|=&~{} \gar \left| \int \chi_A^2\vB \zb  \Opg (Q_c'' \partial_y  \zc  + 2Q_c' \partial_y^2 \zc )\right|
\\
\lesssim&~{}  \gar^{1/2}  \|  \chi_A \zB \zb \|_{L^2} \left( \left\| \zA^2 \phi^{-1} Q_c'' \partial_y  \zc \right\|_{L^2} + \left\|\zA^2 \phi^{-1}  Q_c' \partial_y \zc \right\|_{L^2}\right)
\\
\lesssim&~{}  \gar^{1/2}  \|  \etb\|_{L^2} \\
&~{} \quad \times \left( \| \etc\|_{L^2}+\| \partial_y \etc\|_{L^2}+\sech^{1/2} \left((1-c^2)^{1/2} A\right) \left\| \sech^{1/2}((1-c^2)y) \partial_y \zc \right\|_{L^2} \right)
\\
\lesssim&~{}  \gar^{1/2}  \|  \etb\|_{L^2} \\
&~{} \quad \times  \left(\| \etc\|_{L^2}+\| \partial_y \etc\|_{L^2}+\sech^{1/2} \left((1-c^2)^{1/2} A\right)\gar^{-1/2} \| \we+(\Qc-c)\wu\|_{L^2} \right)
\\
\lesssim&~{}  \gar^{1/2} \left( \|  \etb+(\Qc-c)\etc\|_{L^2}^2+\| \etc\|_{L^2}^2+\| \partial_y \etc\|_{L^2}^2+ \| \we+(\Qc-c)\wu\|_{L^2}^2 \right)
.
\end{aligned}
\]
Then, we conclude that the modulation term holds
\begin{equation}\label{eq:J5} 
\begin{aligned}
|J_{5}|\lesssim&~{}
		\gar^{1/2} \| \partial_y \etb+(\Qc-c)\partial_y \etc\|_{L^2}\|\etc\|_{L^2} \\
		&~{} +\gar^{1/2}  \big(\| \etc\|_{L^2}^2 +\| \partial_y \etc\|_{L^2}^2 +\| \etb+(\Qc-c)\etc\|_{L^2}^2\big)
\\& +\gar^{1/2}  \big(\| \wu\|_{L^2}^2+\|\partial_y \wu\|_{L^2}^2 +\|  \we+(\Qc-c)\wu\|_{L^2}^2 \big).
\end{aligned}
\end{equation}
Similarly as in the previous computations, we consider the following decomposition for $J_6$:
\[\begin{aligned}
J_6
=& - \dot{ c } \int \pB \zc  \Opg ~{} (R_c - \Lambda R_c u_1 - (\Lambda Q_c-1) \eta_1 )
\\
&	- \dot{ c } \int \pB \zb  \Opg (Q_c -(\Lambda Q_c-1)u_1 ) 
\\&
 -  (\dot\rho-c) \int \pB \big(
 					\zc  \Opg\left( \Qc'\eta_1 +\Rc' u_1\right)  			
					+ \zb  \Opg (\Qc' u_1) 
				\big)
\\&
 +  (\dot\rho-c) \int \pB \big(
 					\zc   \partial_y \zb 		
					+ \zb \partial_y \zc 
				\big)
\\
=:&~{} J_{6,1}+J_{6,2}+J_{6,3}+J_{6,4}.
\end{aligned}
\]
Let us focus on $J_{6,1}$. Using \eqref{eq:vB_psi_prop}, \eqref{eq:chiA_zA} and \eqref{eq:sech_Opg},  
 one gets
\[
\begin{aligned}
|J_{6,1}| \leq &~{} | \dot{ c }|\left|  \int \chi_A^2\vB \zc  \Opg  (R_c )  \right|
				 \\
	 &~{} +  | \dot{ c }|\left| \int \chi_A^2\vB \zc  \Opg  ( \Lambda R_c u_1 + (\Lambda Q_c-1) \eta_1 ) \right|
	 \\
	\lesssim&~{}| \dot{ c }| \| \chi_A\vB \phi \zc \|_{L^2} 
	 \\
	&~{} + | \dot{ c }|  \| \chi_A\vB  \zc \|_{L^2}  \left\| \chi_A \Opg  ( \Lambda R_c u_1 + (\Lambda Q_c-1) \eta_1 ) \right\|_{L^2}
	\\
	\lesssim&~{}| \dot{ c }|\left(\| \chi_A\zB  \zc \|_{L^2} + B\| \zA \zc \|_{L^2}  \left\|  \chi_A \Opg  ( \Lambda R_c u_1 + (\Lambda Q_c-1) \eta_1 ) \right\|_{L^2}\right)
	\\
	\lesssim&~{}| \dot{ c }|\left(\| \etc\|_{L^2} + B\| \zA^2 \zc \|_{L^2}  \|\zA  \Lambda R_c \wu + (\Lambda Q_c-1) \we ) \|_{L^2}\right).
\end{aligned}
\]

Let us focus on $J_{6,2}$, and using a similar argument to the previous one, we  get
\[
\begin{aligned}
|J_{6,2}|=&~{} | \dot{ c }|\left| \int \chi_A^2\vB  \zb  \Opg (Q_c) - \int \chi_A^2\vB  \zb  \Opg ( (\Lambda Q_c-1)u_1) \right|
				 \\
	\lesssim&~{} | \dot{ c }| \big(\|  \chi_A\vB \phi  \zb \|_{L^2}+\|  \chi_A\vB \zb \|_{L^2}\|\chi_A \Opg  (\Lambda Q_c u_1-u_1 ) \|_{L^2}\big)
	\\
	\lesssim&~{} | \dot{ c } |\big(\|  \chi_A\zB  \zb \|_{L^2}+B\|  \zA \zb \|_{L^2}\|\zA^2 \Opg  (\Lambda Q_c u_1-u_1 ) \|_{L^2}\big)
	\\
	\lesssim&~{} | \dot{ c } |\big(\|  \etb\|_{L^2}+B\|  \zA^2 \zb \|_{L^2}\|\zA (\Lambda Q_c -1)\wu  \|_{L^2}\big).
\end{aligned}
\]

Similarly, for $J_{6,3}$. Let us consider the auxiliary function $\phi$, we have
\[
\begin{aligned}
|J_{6,3}| =&~{}\left|(\dot{\rho} - c)    \int \chi_A^2\vB \big( 
 					\zc \Opg\left( \Qc'\eta_1 +\Rc' u_1\right) 			
					 + \zb \Opg (\Qc' u_1) 
				\big) \right|
		\\
	\lesssim&~{}|\dot{\rho} - c|    \|  \chi_A^2\vB\phi  \zc \|_{L^2} \|\phi^{-1}\Opg\left( \Qc'\eta_1 +\Rc' u_1\right) \|_{L^2}			\\&+|\dot{\rho} - c|   \|\chi_A^2\vB\phi  \zb \|_{L^2} \| \phi^{-1}\Opg (\Qc' u_1) \|_{L^2}
	\\
	\lesssim&~{}|\dot{\rho} - c|    \|  \chi_A^2\vB\phi  \zc \|_{L^2} \|\phi^{-1}\Opg\left( \Qc'\eta_1 -\Qc'(\Qc-c) u_1\right) \|_{L^2}			\\&+|\dot{\rho} - c|   \|\chi_A^2\vB\phi  \zb \|_{L^2} \| \phi^{-1}\Opg (\Qc' u_1) \|_{L^2}
	\\
	\lesssim&~{}|\dot{\rho} - c|   \big( \|\etb\|_{L^2} \| \wu \|_{L^2}+\|  \etc\|_{L^2} \big(\|\wu\|_{L^2}+\| \we +(\Qc-c)\wu \|_{L^2}\big)	\big)
		\\
	\lesssim&~{}  |\dot{\rho} - c|   \big( ( \|\etb\|_{L^2} +\|  \etc\|_{L^2})\| \wu \|_{L^2}+\|  \etc\|_{L^2} \| \we +(\Qc-c)\wu \|_{L^2}	\big).
\end{aligned}				
\]

Finally, integrating by parts on $J_{6,4}$ and by \eqref{eq:vB_psi_prop}
\[
\begin{aligned}
|J_{6,4}|
= &~{}  |(\dot{\rho} - c)    \int (2\chi_A'\chi_A\vB+\zB^2\chi_A^2) ( \zb  \zc )| \\
\lesssim &~{} |\dot{\rho} - c| (\|\etb\|_{L^2} \|\etc\|_{L^2}+ A^{-1}B\|\zA \zb \|_{L^2}\|\zA \zc \|_{L^2}).
\end{aligned}
\]
Collecting the previous terms, using \eqref{eq:z1_w1} and \eqref{eq:z2_w2}, we have that
\begin{equation*}
\begin{aligned}
|J_6| \lesssim&~{}
| \dot{ c }|\left(\| \etc\|_{L^2} + B\| \zA^2 \zc \|_{L^2}  \|\zA  \Lambda R_c \wu + (\Lambda Q_c-1) \we ) \|_{L^2}\right)
\\
&+| \dot{ c } |\big(\|  \etb\|_{L^2}+B\|  \zA^2 \zb \|_{L^2}\|\zA (\Lambda Q_c -1)\wu  \|_{L^2}\big)
\\
&+ |\dot{\rho} - c|   \big( ( \|\etb\|_{L^2} +\|  \etc\|_{L^2})\| \wu \|_{L^2}+\|  \etc\|_{L^2} \| \we +(\Qc-c)\wu \|_{L^2}	\big)
\\
&+|\dot{\rho} - c| (\|\etb\|_{L^2} \|\etc\|_{L^2}+ A^{-1}B\|\zA \zb \|_{L^2}\|\zA \zc \|_{L^2})
\\
\lesssim&~{}
| \dot{ c }|\left(\|  \etb\|_{L^2}+\| \etc\|_{L^2} + B \|\we+(\Qc-c)\wu\|_{L^2}  \|\zA  \Lambda R_c \wu + (\Lambda Q_c-1) \we ) \|_{L^2} \right)
\\
&+B\gar^{-1/2} | \dot{ c } | \big(\|\wu\|_{L^2}+\|\partial_y \wu\|_{L^2}+\|\we+(\Qc-c)\wu\|_{L^2}\big)\|\zA (\Lambda Q_c -1)\wu  \|_{L^2}
\\
&+ |\dot{\rho} - c|  
\big(\|\etb\|_{L^2} \|\etc\|_{L^2}+ \big( \|\etb\|_{L^2} +\|  \etc\|_{L^2}\big)\big(\| \wu \|_{L^2}+ \| \we +(\Qc-c)\wu \|_{L^2}	 \big) \big)
\\
&+|\dot{\rho} - c|   B(A\sqrt{\gar})^{-1} 
\left(\|\wu\|_{L^2}^2+\|\partial_y \wu\|_{L^2}^2+\|\we+(\Qc-c)\wu\|_{L^2}^2 \right)
.
\end{aligned}
\end{equation*}
Gathering the terms and using Cauchy-Schwarz inequality, we conclude
\begin{equation}\label{eq:J6}
\begin{aligned}
|J_6| 
\lesssim&~{}
| \dot{ c }|(\| \etb+(\Qc-c)\etc\|_{L^2}+\| \etc\|_{L^2})+ |\dot{\rho} - c|   \big( ( \|\etb+(\Qc-c)\etc\|_{L^2}^2 +\|  \etc\|_{L^2}^2)
\\
&+| \dot{ c } |B\gar^{-1/2}\big(\|\wu\|_{L^2}^2+\|\partial_y \wu\|_{L^2}^2+\|\we+(\Qc-c)\wu\|_{L^2}^2\big)
\\
&+|\dot{\rho} - c| A^{-1}B\gar^{-1/2}\big(\|\wu\|_{L^2}^2+\|\partial_y \wu\|_{L^2}^2+\|\we+(\Qc-c)\wu\|_{L^2}^2\big)
\\
\lesssim&~{}
| \dot{ c }|(\| \etb+(\Qc-c)\etc\|_{L^2}+\| \etc\|_{L^2})+ |\dot{\rho} - c|   \big(  \|\etb+(\Qc-c)\etc\|_{L^2}^2 +\|  \etc\|_{L^2}^2)
\\
&+B\gar^{-1/2}(|\dot{\rho} - c| A^{-1}+|\dot{c}|)\big(\|\wu\|_{L^2}^2+\|\partial_y \wu\|_{L^2}^2+\|\we+(\Qc-c)\wu\|_{L^2}^2\big).
\end{aligned}
\end{equation}
Recall $\mathcal J'(t)$ in \eqref{dJ}. From the previous computations we get 
\begin{equation*}
\begin{aligned}
\dt \J \geq&~{} 
			\frac12 \int ( 3(\partial_y \etc)^2 + (1-c^2) \etc^2 + 3R_c \etc^2) \\
		&~{} +\frac12\int ( \etb+(Q_c-c)\etc)^2 + \frac12\int \pB  ( R_c' \zc ^2 +2Q_c '  \zb \zc )
\\&
-|E_{A,B}|-|J_4|-|J_5|-|J_6|.
\end{aligned}
\end{equation*}
Replacing \eqref{eq:EAB_f}, \eqref{eq:J4}, \eqref{eq:J5} and \eqref{eq:J6}, we obtain
\begin{equation*}
\begin{aligned}
\dt \J 
\geq&~{} 
			\frac12 \int ( 3(\partial_y \etc)^2 + (1-c^2) \etc^2 + 3R_c \etc^2) +\frac12\int ( \etb+(Q_c-c)\etc)^2 
\\& 
+ \frac12\int \frac{\vB}{\zB^2}  ( R_c' \etc^2 +2Q_c '  \etb\etc) 
-C_2\gar^{1/2} \| \partial_y \etb+(\Qc-c)\partial_y \etc\|_{L^2} \|\etc\|_{L^2}
\\&
	-C_2\gar^{1/2}  \big(
					\| \etc\|_{L^2}^2
					+\| \partial_y \etc\|_{L^2}^2
					+\| \etb+(\Qc-c)\etc\|_{L^2}^2
					\big)	
\\&
		-C_2 | \dot{ c }|(\| \etb+(\Qc-c)\etc\|_{L^2}+\| \etc\|_{L^2})
\\&
		-C_2 |\dot{\rho} - c|   \big(  \|\etb+(\Qc-c)\etc\|_{L^2}^2 +\|  \etc\|_{L^2}^2\big)
\\&	
	-C_2 A^{-1}B\gar^{-1}\big(\|\wu\|_{L^2}^2+ \|\partial_y \wu\|_{L^2}^2 +\| \we+(\Qc-c)\wu\|_{L^2}^2\big)
\\&
	-C_2 B \gar^{-1}\|u_1\|_{L^\infty}\big(\|\wu\|_{L^2}^2+ \| \partial_y \wu\|_{L^2}^2+\| \we+(\Qc-c)\wu \|^2_{L^2}\big)
\\&
		-C_2\gar^{1/2}  \big(\|\wu\|_{L^2}^2+\|\partial_y \wu\|_{L^2}^2
							+\|  \we+(\Qc-c)\wu\|_{L^2}^2
							\big)		
\\
&-C_2 | \dot{ c } |B\gar^{-1/2}\big(\|\wu\|_{L^2}^2+\|\partial_y \wu\|_{L^2}^2+\|\we+(\Qc-c)\wu\|_{L^2}^2\big)
\\
&-C_2 |\dot{\rho} - c| A^{-1}B\gar^{-1/2}\big(\|\wu\|_{L^2}^2+\|\partial_y \wu\|_{L^2}^2+\|\we+(\Qc-c)\wu\|_{L^2}^2\big).
\end{aligned}
\end{equation*}
Now some simplifications are needed. Recalling \eqref{OS} along with \eqref{eq:A}, and using  that $|\dot c|\lesssim \delta^2$ and $|\dot \rho-c|\lesssim \delta$ (see \eqref{eq:c'}), one concludes

\begin{prop}\label{prop:J}
Under the conditions \eqref{eq:A} and \eqref{eq:B_gar}, there exists $C_2$ and $\delta_2$ positive constants such that, for any $0<\delta\leq \delta_2$, the following holds. For all $t\geq 0$,
\begin{equation}\label{eq:dtJ_et}
\begin{aligned}
\dt \J 
\geq&~{} 
\frac12 \int (3 (\partial_y \etc)^2 + (1-c^2) \etc^2 + 3R_c \etc^2) +\frac12\int ( \etb+(Q_c-c)\etc)^2
\\&
+ \frac12\int \frac{\vB}{\zB^2}  ( R_c' \etc^2 +2Q_c '  \etb\etc)
-C_2\gar^{1/2} \left\| \partial_y \etb+(\Qc-c)\partial_y \etc\right\|_{L^2} \|\etc\|_{L^2}
\\&
-C_2 | \dot{ c }|(\| \etb+(\Qc-c)\etc\|_{L^2}+\| \etc\|_{L^2})
\\&
-C_2\gar^{1/2}  \big(
					\| \etc\|_{L^2}^2
					+\| \partial_y \etc\|_{L^2}^2
					+\| \etb+(\Qc-c)\etc\|_{L^2}^2
					\big)	
\\& -C_2 B^{-1} \big(\|\wu\|_{L^2}^2+ \|\partial_y \wu\|_{L^2}^2 +\| \we+(\Qc-c)\wu\|_{L^2}^2\big).
\end{aligned}
\end{equation}
\end{prop}

Compared with \eqref{cota_I}, estimate \eqref{eq:dtJ_et} leads to a positivity estimate after a delicate coercivity estimate is proved. For the moment this is not possible since there are undesired terms in \eqref{eq:dtJ_et}.

\subsection{Improved estimates}\label{Sec:5}

Proposition \ref{prop:J} is not enough to conclude and we require improved estimates. Recall that $ \pB =\chi_A^2\varphi_B$. Set now
\begin{equation}\label{eq:def_P}
\mathcal{P}(t)=\int    \pB (y) \partial_y \zb (t,y) \partial_y \zc (t,y)dy ,\quad \hbox{and}\quad  \et_i =\chi_A \zB\z_i, \quad i=1,2.
\end{equation}
Taking derivative with respect of the time and replacing \eqref{eq:z}, we have
\[
\begin{aligned}
\dt\mathcal{P}
=& \int    \pB  (\partial_y \partial_t \zb  \partial_y \zc +\partial_y \zb  \partial_t \partial_y \zc )
\\
=&  \int    \pB    \partial_y \zc  \partial_y (- L \partial_y \zc  - (Q_c-c) \partial_y \zb   +M_1+M_{1,\gar}+M_{1,c})
\\& + \int    \pB  \partial_y \zb   \partial_y  (-   \partial_y \zb  - (Q_c-c) \partial_y \zc  + M_2+M_{2,\gar}+M_{2,c}).
\end{aligned}
\]
Integrating by parts,
\[
\begin{aligned}
\dt\mathcal{P}
=&~{} - \int    \pB    \partial_y \zc  \partial_y  L \partial_y \zc    - \int    \pB  \partial_y \zb    \partial_y^2 \zb  
\\&
-\int    \pB    \partial_y \zc  \partial_y ( (Q_c-c) \partial_y \zb   )
- \int    \pB  \partial_y \zb   \partial_y  (  (Q_c-c) \partial_y \zc  )
\\&+\int    \pB   ( \partial_y \zc   \partial_y M_1+\partial_y \zb   \partial_y M_2)
+\int    \pB   (  \partial_y \zc   \partial_y M_{1,\gar}+ \partial_y \zb   \partial_y M_{2,\gar})
\\&+\int    \pB   (  \partial_y \zc   \partial_y M_{1,c}+\partial_y \zb   \partial_y M_{2,c})
\\
=:&~{} P_1+P_2+P_3+P_4+P_5+P_6+P_7.
\end{aligned}
\]
Let us focus on the first two terms on the above expression. Using \eqref{eq:PL} with $V_0=1+\Rc$ and integrating by parts, we obtain that 
\[
\begin{aligned}
P_1+P_2= &~{}
\frac12  \int \pB' [ (\partial_y \zb )^2+3 (\partial_y^2 \zc )^2 +(1+\Rc) (\partial_y \zc )^2 ]
\\
&~{} -\frac12 \int \pB \Rc'  (\partial_y \zc )^2
-\frac12 \int \pB''' (\partial_y \zc )^2.
\end{aligned}
\]
Moreover, gathering the terms and integrating by parts, one gets
\[
\begin{aligned}
P_3+P_4=&~{} -\int  \pB   \big[ \partial_y \zc  \partial_y ( (Q_c-c) \partial_y \zb   ) + \partial_y \zb   \partial_y  (  (Q_c-c) \partial_y \zc  )\big]
\\
=&~{} -\int  \pB    (Q_c-c) \partial_y \big( \partial_y \zc  \partial_y \zb \big)   
 -2\int  \pB   \Qc'  \partial_y \zc   \partial_y \zb  
 \\
 =&~{} \int  \pB '   (Q_c-c)  \partial_y \zc  \partial_y \zb   
 -\int  \pB   \Qc'  \partial_y \zc   \partial_y \zb  .
\end{aligned}
\]
Then, collecting terms we conclude
\[
\begin{aligned}
\dt \mathcal{P}
=&~{} \frac12  \int \pB' [ (\partial_y \zb )^2+3 (\partial_y^2 \zc )^2 +(1+\Rc) (\partial_y \zc )^2 ]
+\int  \pB '   (Q_c-c)  \partial_y \zc  \partial_y \zb   
\\&-\frac12 \int \pB''' (\partial_y \zc )^2
-\frac12 \int \pB \Rc'  (\partial_y \zc )^2
 -\int  \pB   \Qc'  \partial_y \zc   \partial_y \zb 
\\&
+\int    \pB   ( \partial_y \zc   \partial_y M_1+\partial_y \zb   \partial_y M_2)
+\int    \pB   (  \partial_y \zc   \partial_y M_{1,\gar}+ \partial_y \zb   \partial_y M_{2,\gar})
\\&+\int    \pB   (  \partial_y \zc   \partial_y M_{1,c}+\partial_y \zb   \partial_y M_{2,c}).
\end{aligned}
\]
Completing the square, we conclude
\begin{lem}
One has
\begin{equation}\label{dP}
\begin{aligned}
\dt \mathcal{P}(t)= &~{} 
\frac12  \int \pB ' [ 3 (\partial_y^2 \zc )^2 +(1-c^2+3\Rc) (\partial_y \zc )^2 ]
\\
&
+{\frac12}\int  \pB '  [ (Q_c-c)  \partial_y \zc  +\partial_y \zb   ]^2
\\&
-\frac12 \int  \pB ''' (\partial_y \zc )^2
 -\frac12 \int  \pB  \Rc'  (\partial_y \zc )^2 -\int  \pB   \Qc'  \partial_y \zc   \partial_y \zb 
 \\&
+\int    \pB   ( \partial_y \zc   \partial_y M_1+\partial_y \zb   \partial_y M_2)
\\
& +\int    \pB   (  \partial_y \zc   \partial_y M_{1,\gar}+ \partial_y \zb   \partial_y M_{2,\gar})
\\&+\int    \pB   (  \partial_y \zc   \partial_y M_{1,c}+\partial_y \zb   \partial_y M_{2,c}).
\end{aligned}
\end{equation}
\end{lem}
Although \eqref{dP} will not enjoy the same positivity estimates as \eqref{eq:dtJ_et}, it permits to transfer information from one variable $\partial_y^2 \zc$ to another $\partial_y \zc$, and vice-versa.

\medskip

Recall the following technical estimates on the variables $\zB$ and other related error terms. These estimates had been proved and used in \cite{Mau,MaMu},  therefore we only enunciate the main results.

\begin{claim}
	Let  $F$ be a $W^{2,\infty}(\R)$ function, $F=F(y)$, $z_i$ be as in \eqref{eq:z_cv}, and $\et_i$ be as in \eqref{eq:def_J}. Then
	\begin{equation*}
	\begin{aligned}
	\int F \chi_A^2\zB^2 (\partial_y^2\z_i)^2
	=&
	\int F(\partial_y^2 \et_i)^2 
	+\int P_F (\partial_y \et_i)^2 
	+\int    \left( \tilde{F} +P_F' \frac{\zB'}{\zB}+P_F\frac{\zB''}{\zB}\right) \et_i^2 
	\\
	&+\int \big( \mathcal{E}_2 (F)+  \mathcal{E}_1(P_F) \big)\zB^2\z_i^2
	+\int \mathcal{E}_3 (F) \zB^2(\partial_y \z_i)^2,
	\end{aligned}
	\end{equation*}
	where
	\begin{equation}\label{eq:claimtildeR}	
	\begin{aligned}
	\widetilde{F}=\widetilde{F}_F=&	  
-2F\left( \frac{\zB^{(4)}}{\zB}+\frac{\zB'''}{\zB}\frac{\zB'}{\zB}\right) -2	F'\frac{\zB'''}{\zB}
- F''\frac{\zB''}{\zB},
	\end{aligned}
	\end{equation}
	\begin{equation}\label{eq:claimPR}
	P_F= F \bigg(4  \frac{\zB''}{ \zB}  -2 \left(\frac{\zB'}{\zB} \right)^2\bigg)+2F' \frac{\zB'}{\zB},
	\end{equation}
	$\mathcal{E}_1$ is defined in \eqref{eq:claimE1}, 
\begin{equation}\label{eq:claimE2}	
\begin{aligned}
\mathcal{E}_2(F) =& -F \left(\chi_A^{(4)} \chi_A  +4\chi_A''' \chi_A \frac{\zB'}{\zB^2} +6 \chi_A''\chi_A\frac{\zB''}{\zB} +2(\chi_A^2)' \frac{\zB'''}{\zB}  \right)\\
& -F' \left(2\chi_A''' \chi_A +6\chi_A'' \chi_A  \frac{\zB'}{\zB} +6\chi_A' \chi_A \frac{\zB''}{\zB}\right)\\
& - F'' \left(\chi_A'' \chi_A +\frac12 (\chi_A^2)' \frac{\zB'}{\zB}\right), 
\end{aligned}
\end{equation}
and
\begin{equation}\label{eq:claimE3}
\begin{aligned}
\mathcal{E}_3(F)
= F\bigg( 
4\chi_A'' \chi_A -2(\chi_A' )^2+ 2\frac{\zB'}{\zB}(\chi_A^2)'  
\bigg)
+F'(\chi_A^2)' .
	\end{aligned}
	\end{equation}
Finally, $P_F$, $\mathcal{E}_2$ and $\mathcal{E}_3$ satisfy the following bounds
\begin{equation}\label{eq:PR_E23}
\begin{aligned}
	|P_F| \lesssim & ~{}  		B^{-1}\|F' \|_{L^{\infty}}  + B^{-1}\| F\|_{L^\infty},   \\
	|P_F'| \lesssim & ~{}  	B^{-1}\|F'' \|_{L^{\infty}}	+B^{-1}\|F' \|_{L^{\infty}}  + B^{-1}\| F\|_{L^\infty},   \\
	|\mathcal{E}_2| \lesssim & ~{} (AB)^{-1}\|F'' \|_{L^{\infty}(A\leq |y|\leq 2A)} \\
	&~{} +(AB^2)^{-1}\|F' \|_{L^{\infty}(A\leq |y|\leq 2A)} +(AB^3)^{-1}\|F \|_{L^{\infty}(A\leq |y|\leq 2A)},\\
	|\mathcal{E}_3| \lesssim & ~{}  A^{-1}\|F' \|_{L^{\infty}(A\leq |y|\leq 2A)}+(AB)^{-1}\|F \|_{L^{\infty}(A\leq |y|\leq 2A)}.
\end{aligned}
\end{equation}
\end{claim}

Estimates \eqref{eq:PR_E23} are of technical type. A proof of these estimates is present in \cite{Mau}, but without the localization terms. In \cite{MaMu0} we have slightly improved these estimates by considering the region of space where these functions are supported.

	For further purposes, we shall need the previous identities in the simplest case $F=1$.  We obtain
		\begin{equation}\label{eq:CZ_zxx}
	\begin{aligned}
	\int \chi_A^2\zB^2 (\partial_y^2 \z_i)^2
	=&
	\int (\partial_y^2 \et_i)^2
	+\int P_1 (\partial_y \et_i)^2 
	+
	\int    \left(  \widetilde{F}_1+P_1' \frac{\zB'}{\zB}+P_1 \frac{\zB''}{\zB}\right) \et_i^2 \\
	&
	+\int  \big( \mathcal{E}_2 +\mathcal{E}_1(P_1) \big)\zB^2 \z_i^2
	+\int \mathcal{E}_3 \zB^2(\partial_y \z_i)^2,
	\end{aligned}
	\end{equation}
	where (see \eqref{eq:claimtildeR} and \eqref{eq:claimPR}),
	\begin{equation}\label{eq:tildeF1_P1}	
		\widetilde{F}_1=	  
			-2\left(\frac{\zB^{(4)}}{\zB}+\frac{\zB'''}{\zB}\frac{\zB'}{\zB}\right)
	,\ \quad 
	P_1=
	4  \frac{\zB''}{ \zB}  
	-2 \left(\frac{\zB'}{\zB} \right)^2,
		\end{equation}
	$\mathcal{E}_1$ is defined in \eqref{eq:claimE1}, $\mathcal E_2$ in \eqref{eq:claimE2} becomes
\begin{equation}\label{eq:claimE2_1}	
\begin{aligned}
\mathcal{E}_2 =\mathcal{E}_2(1)
=&
- \chi_A
\left(
\chi_A^{(4)} 
+4\chi_A'''  \frac{\zB'}{\zB^2}
+6 \chi_A'' \frac{\zB''}{\zB}
+4\chi_A' \frac{\zB'''}{\zB}  
\right),
	\end{aligned}
	\end{equation}
	and \eqref{eq:claimE3} reads now
	\begin{equation}\label{eq:claimE3_1}
	\begin{aligned}
\mathcal{E}_3 =	\mathcal{E}_3 (1)
=
4\chi_A'' \chi_A -2(\chi_A' )^2+ 2\frac{\zB'}{\zB}(\chi_A^2)'  .
	\end{aligned}
	\end{equation}
	Finally, by \eqref{eq:z'/z} and \eqref{eq:C*z'/z}, we obtain the simplified estimate
	\begin{equation}\label{eq:CZzxx}
	\begin{aligned}
	\| \chi_A\zB \partial_y^2 \z_i\|^2_{L^2} 
	\lesssim & ~{}  \| \partial_y^2 \et_i\|_{L^2}^2  +B^{-1}\| \partial_y \et_i\|_{L^2}^2+B^{-1}\| \et_i\|_{L^2}^2  \\
	&~{}
	+(AB)^{-1} \left( \| \zeta_{B}  \z_i\|_{L^2}^2 + \| \zeta_{B} \partial_y \z_i\|_{L^2}^2 \right).
	\end{aligned}
	\end{equation}

We need another technical lemma.

\begin{lem}\label{lem:sech_ppz}
Let $\gamma=(1-c^2)^{1/2}$. It holds
\[
\begin{aligned}
\left\| \zA\sech(\gamma y) \partial_y^2 \z_i\right\|_{L^2}\lesssim &~{} 
\| \partial_y^2 \et_i\|_{L^2}+B^{-1/2}\| \partial_y \et_i\|_{L^2}+B^{-1/2}\| \et_i\|_{L^2} 
	\\&
	+(AB)^{-1/2} \left( \| \zeta_{B}  \z_i\|_{L^2} + \| \zeta_{B} \partial_y \z_i\|_{L^2} \right)
		\\
		&	+\sech(\gamma A)\left\|\zA\partial_y^2 \z_i\right\|_{L^2}.
\end{aligned}
\]
\end{lem}

\begin{proof}
We have
\[
\begin{aligned}
\|\zA\sech(\gamma y) \partial_y^2 \z_i\|_{L^2}
\lesssim&~{} \|\zA\sech(\gamma y) \chi_A \partial_y^2 \z_i\|_{L^2}+\|\zA\sech(\gamma y) (1-\chi_A)\partial_y^2 \z_i\|_{L^2}
\\
\lesssim&~{} \|\zB\chi_A \partial_y^2 \z_i\|_{L^2}+\sech(\gamma A)\|\zA\partial_y^2 \z_i\|_{L^2},
\end{aligned}
\]
and by \eqref{eq:CZzxx}, we obtain
\[
\begin{aligned}
\|\zA\sech(\gamma y) \partial_y^2 \z_i\|_{L^2}
\lesssim&~{} \| \partial_y^2 \et_i\|_{L^2}+B^{-1/2}\| \partial_y \et_i\|_{L^2}+B^{-1/2}\| \et_i\|_{L^2} 
	\\&
	+(AB)^{-1/2} \left( \| \zeta_{B}  \z_i\|_{L^2} + \| \zeta_{B} \partial_y \z_i\|_{L^2} \right)
			+\sech(\gamma A)\|\zA\partial_y^2 \z_i\|_{L^2}.
\end{aligned}
\]
\end{proof}

Now we come back to \eqref{dP}. Let us consider the main part of the virial identity in \eqref{dP}, given by 
\[
\begin{aligned}
\widetilde{P_1}=&
\frac12  \int \pB' [ 3 (\partial_y^2 \zc )^2 +(1-c^2+3\Rc) (\partial_y \zc )^2 ]
+{\frac12}\int  \pB '  [ (Q_c-c)  \partial_y \zc  +\partial_y \zb   ]^2
\\&
-\frac12 \int \pB''' (\partial_y \zc )^2
 =:P_{11}+P_{12}+P_{13}.
\end{aligned}
\]
Let us focus on $P_{11}$. Replacing $ \pB '$, we have
\[\begin{aligned}
P_{11}=&~{}\frac12  \int \pB' [ 3 (\partial_y^2 \zc )^2 +(1-c^2+3\Rc) (\partial_y \zc )^2 ]
	\\
	=&~{}\frac12  \int (\chi_A^2 \zB^2+(\chi_A^2)'\varphi_B) [ 3 (\partial_y^2 \zc )^2 +(1-c^2+3\Rc) (\partial_y \zc )^2 ]
	\\
	=&~{}\frac12  \int \chi_A^2 \zB^2[ 3 (\partial_y^2 \zc )^2 +(1-c^2+3\Rc) (\partial_y \zc )^2 ]
	\\&
	    	+\frac12  \int (\chi_A^2)'\vB [ 3 (\partial_y^2 \zc )^2 +(1-c^2+3\Rc) (\partial_y \zc )^2 ].
\end{aligned}
\]
On the first term, using \eqref{eq:P_CzB_zix} with $P=(1-c^2+3\Rc)$; along with \eqref{eq:CZ_zxx}, we get
\[
\begin{aligned}
\frac12  \int \chi_A^2 &\zB^2[ 3 (\partial_y^2 \zc )^2 +(1-c^2+3\Rc) (\partial_y \zc )^2 ]
	\\
	=&~{}
		  \frac32  \int (\partial_y^2 \etc)^2
	+ \frac32 \int P_1 (\partial_y \etc)^2 
	+ \frac32 \int    \left(  \widetilde{F}_1+P_1' \frac{\zB'}{\zB}+P_1 \frac{\zB''}{\zB}\right) \etc^2 
	\\&
	+ \frac32\int  \big( \mathcal{E}_2 +\mathcal{E}_1(P_1) \big)\zB^2 \zc ^2
	+ \frac32\int \mathcal{E}_3 \zB^2(\partial_y \zc )^2
	\\&~{}
		 +\frac12\int (1-c^2+3\Rc) (\partial_y \etc)^2 
	\\&~{}
		 + \frac12\int   \left( 3\Rc' \frac{\zB'}{\zB}+(1-c^2+3\Rc)\frac{\zB''}{\zB}\right) \etc^2 
		 +\frac12\int  \mathcal{E}_1(1-c^2+3\Rc)\zB^2 \zc ^2.
\end{aligned}
\]
where $P_1, \widetilde{F}_1$ are given in \eqref{eq:tildeF1_P1}; and  $\mathcal{E}_1, \mathcal{E}_2, \mathcal{E}_3$ are given in \eqref{eq:claimE1}, \eqref{eq:claimE2_1} and \eqref{eq:claimE3_1}, respectively. Then, $P_{11}$ satisfies the following  identity 
\[
P_{11}= \frac12  \int[ 3(\partial_y^2 \etc)^2 +(1-c^2+3\Rc) (\partial_y \etc)^2 ]+P_{E1},
\]
where
\begin{equation}\label{eq:PE1}
\begin{aligned}
P_{E1}=&
	\frac12  \int (\chi_A^2)'\vB [ 3 (\partial_y^2 \zc )^2 +(1-c^2+3\Rc) (\partial_y \zc )^2 ]
	\\&
	+ \frac32 \int P_1 (\partial_y \etc)^2 
	+ \frac32 \int    \left(  \widetilde{F}_1+P_1' \frac{\zB'}{\zB}+P_1 \frac{\zB''}{\zB}\right) \etc^2 
	\\&
	+ \frac32\int  \big( \mathcal{E}_2 +\mathcal{E}_1(P_1) \big)\zB^2 \zc ^2
	+ \frac32\int \mathcal{E}_3 \zB^2(\partial_y \zc )^2
	\\&~{}
		 + \frac12\int   \left( 3\Rc' \frac{\zB'}{\zB}+(1-c^2+3\Rc)\frac{\zB''}{\zB}\right) \etc^2 
		 +\frac12\int  \mathcal{E}_1(1-c^2+3\Rc)\zB^2 \zc ^2.
\end{aligned}
\end{equation}
Now we focus on $P_{12}$. Expanding the terms and rewriting as
\[
\begin{aligned}
P_{12}=&~{} \frac12 \int (\chi_A^2 \vB)'  [ (Q_c-c)  \partial_y \zc  +\partial_y \zb   ]^2
\\
=&~{}  \frac12\int ((\chi_A^2)' \vB+\chi_A^2 \zB^2)  [ (Q_c-c)  \partial_y \zc  +\partial_y \zb   ]^2
\\
=&~{ \frac12}\int  [ (Q_c-c) \chi_A \zB  \partial_y \zc  +\chi_A \zB  \partial_y \zb   ]^2+{ \frac12}\int (\chi_A^2)' \vB  [ (Q_c-c)  \partial_y \zc  +\partial_y \zb   ]^2.
\end{aligned}
\]
Now, let us rewrite the first term on the previous equality and expanding, we obtain
\[
\begin{aligned}
& \int [ (Q_c-c) \chi_A \zB  \partial_y \zc  +\chi_A \zB  \partial_y \zb   ]^2
\\
& =\int  [ (Q_c-c) \partial_y  \etc + \partial_y \etb -(\chi_A \zB)' \big[(Q_c-c)  \zc  +  \zb \big]  ]^2.
\end{aligned}
\]
Therefore, we obtain
\[
P_{12}= {\frac12}\int  [ (Q_c-c) \partial_y  \etc + \partial_y \etb]^2 +P_{E2},
\]
where 
\begin{equation}\label{eq:PE2}
\begin{aligned}
P_{E2}=&-\int  (\chi_A \zB)' [(Q_c-c) \partial_y  \etc + \partial_y \etb]  \big[ (Q_c-c)  \zc  + \zb \big]
\\&+{ \frac12}\int [(\chi_A \zB)']^2\big[(Q_c-c)  \zc  +  \zb \big] ^2	
\\&
+{ \frac12}\int (\chi_A^2)' \vB  [ (Q_c-c)  \partial_y \zc  +\partial_y \zb   ]^2.
\end{aligned}
\end{equation}
Finally, for $P_{13}$, replacing \eqref{eq:psi_deriv} and using \eqref{eq:P_CzB_zix} with $P=(\zB^2)'' /\zB^2$, one gets
\[
\begin{aligned}
P_{13}=& -\frac12 \int \big(\chi_A^2 (\zB^2)''+3(\chi_A^2)' (\zB^2)'+3(\chi_A^2)'' \zB^2+(\chi_A^2)'''\varphi_B \big)(\partial_y \zc )^2
\\
=& -\frac12 \int \frac{(\zB^2)''}{\zB^2} \chi_A^2 \zB^2(\partial_y \zc )^2
 -\frac12 \int \big(3(\chi_A^2)' (\zB^2)'+3(\chi_A^2)'' \zB^2+(\chi_A^2)'''\varphi_B \big)(\partial_y \zc )^2.
\end{aligned}
\]
Then, using \eqref{eq:P_CzB_zix} with $P=(\zB^2)'' /\zB^2$ on the first term on the above equation, we obtain 
\begin{equation}\label{eq:P13}
\begin{aligned}
P_{13}=&
		-\frac12\int \frac{(\zB^2)''}{\zB^2} (\partial_y \etc)^2 
		-\frac12 \int   \left( \left(\frac{(\zB^2)''}{\zB^2}\right)' \frac{\zB'}{\zB}+\frac{(\zB^2)''}{\zB^2}\frac{\zB''}{\zB}\right) \etc^2 
		\\&
		-\frac12 \int  \mathcal{E}_1\left(\frac{(\zB^2)''}{\zB^2}\right)\zB^2 \zc ^2
		\\&  -\frac12 \int \big(3(\chi_A^2)' (\zB^2)'+3(\chi_A^2)'' \zB^2+(\chi_A^2)'''\varphi_B \big)(\partial_y \zc )^2.
\end{aligned}
\end{equation}
We conclude that the main part of the virial on the localized variables satisfies
\begin{equation}\label{P1_tilde}
\begin{aligned}
\widetilde{P_1}=&~{}
				 \frac12  \int[ 3(\partial_y^2 \etc)^2 +(1-c^2+3\Rc) (\partial_y \etc)^2 ]
				+ {\frac12} \int  [ (Q_c-c) \partial_y  \etc + \partial_y \etb]^2
				\\&
				  +	P_{13}+P_{E1}+P_{E2},
\end{aligned}
\end{equation}
and the sum of the  error terms on \eqref{eq:PE1}, \eqref{eq:PE2} and \eqref{eq:P13}, satisfies
\begin{equation}\label{eq:P_Errores}
\begin{aligned}
& |P_{E1}+P_{E2}+P_{13}|
\\
&~{} \lesssim
		B^{-1}\big( \|\partial_y \etc\|_{L^2}^2 +   \|\etc\|_{L^2}^2
				+\| (Q_c-c) \partial_y  \etc + \partial_y \etb\|_{L^2}^2 
			         			+\|   (Q_c-c)  \etc + \etb \|_{L^2}^2 	
					 \big)
		\\&
		\quad +  A^{-1}B \gar^{-2} \big( \| \we+(\Qc-c)\wu \|_{L^2}^2
							+\|\wu \|_{L^2}^2+\| \partial_y \wu \|_{L^2}^2\big).
\end{aligned}
\end{equation} 
Let us prove this last fact. Indeed, for $P_{E1}$, recalling \eqref{eq:tildeF1_P1} along with \eqref{cota_final_E1}, \eqref{eq:PR_E23}, applying \eqref{eq:z'/z} and \eqref{eq:chiA_zA}, we obtain
\[\begin{aligned}
|P_{E1}|
	\lesssim&~{} 
	  B^{-1}\big( \|\partial_y \etc\|_{L^2}^2 +   \|\etc\|_{L^2}^2 \big)
	+  A^{-1}B \big(\| \zA^2\partial_y^2 \zc \|_{L^2}^2 + \|\zB \partial_y \zc \|_{L^2}^2+\|\zB \zc \|_{L^2}^2\big)
.
\end{aligned}
\]
As for $P_{E2}$,  by H\"older's inequality, using  \eqref{eq:chiA_zA} and \eqref{eq:z'/z}, one can see that
\[\begin{aligned}
|P_{E2}|
		\lesssim &~{} \bigg|2\int  (\chi_A \zB)' [(Q_c-c) \partial_y  \etc + \partial_y \etb]  \big[ (Q_c-c)  \zc  + \zb \big] 
					\\&+\int [(\chi_A \zB)']^2\big[(Q_c-c)  \zc  +  \zb \big] ^2
						+\int (\chi_A^2)' \vB  [ (Q_c-c)  \partial_y \zc  +\partial_y \zb   ]^2\bigg|
		\\
		\lesssim &~{}  \| (Q_c-c) \partial_y  \etc + \partial_y \etb\|_{L^2} \| (\chi_A \zB)'  \big[ (Q_c-c)  \zc  + \zb \big]\|_{L^2} 
					\\&+\|(\chi_A \zB)' \big((Q_c-c)  \zc  +  \zb \big) \|_{L^2}^2
						+A^{-1}B\|\zA( (Q_c-c)  \partial_y \zc  +\partial_y \zb  ) \|_{L^2}^2.
\end{aligned}
\]
Further simplifications give
\[\begin{aligned}
|P_{E2}|
		\lesssim &~{}  \| (Q_c-c) \partial_y  \etc + \partial_y \etb\|_{L^2} \left\| (\chi_A' \zB+\chi_A\zB \zB'/\zB)  \big[ (Q_c-c)  \zc  + \zb \big]\right\|_{L^2} 
					\\&+\| (\chi_A' \zB+\chi_A\zB \zB'/\zB)\big((Q_c-c)  \zc  +  \zb \big) \|_{L^2}^2
					\\& +A^{-1}B\|\zA( (Q_c-c)  \partial_y \zc  +\partial_y \zb  ) \|_{L^2}^2
		\\
		\lesssim &~{}  \| (Q_c-c) \partial_y  \etc + \partial_y \etb\|_{L^2} 
		\\
			&~{} \times \big[A^{-1}\| \zB  \big[ (Q_c-c)  \zc  + \zb \big]\|_{L^2}  +B^{-1}\|   \big[ (Q_c-c)  \etc + \etb\big]\|_{L^2} \big]
					\\&+A^{-2}\|  \zB \big((Q_c-c)  \zc  +  \zb \big) \|_{L^2}^2
						+B^{-2}\| (Q_c-c)  \etc +  \etb \|_{L^2}^2
					\\& 	+A^{-1}B\|\zA( (Q_c-c)  \partial_y \zc  +\partial_y \zb  ) \|_{L^2}^2
		\\
		\lesssim &~{} B^{-1} \big(\| (Q_c-c) \partial_y  \etc + \partial_y \etb\|_{L^2}^2 
			         			+\|   (Q_c-c)  \etc + \etb \|_{L^2}^2 \big)
					\\&+A^{-1}\|  \zB \big((Q_c-c)  \zc  +  \zb \big) \|_{L^2}^2
						+A^{-1}B\|\zA( (Q_c-c)  \partial_y \zc  +\partial_y \zb  ) \|_{L^2}^2.
\end{aligned}
\]
Then, using \eqref{eq:z1_w1} and \eqref{eq:z2_w2}, we conclude
\[\begin{aligned}
|P_{E2}|
		\lesssim &~{} B^{-1} \big(\| (Q_c-c) \partial_y  \etc + \partial_y \etb\|_{L^2}^2 
			         			+\|   (Q_c-c)  \etc + \etb \|_{L^2}^2 \big)
					\\&+A^{-1} \big(
								\|  \zB \zc  \|_{L^2}^2+ \|\zB \zb  \|_{L^2}^2
								+ B\|\zA \partial_y \zc  \|_{L^2}^2+B\|\zA \partial_y \zb   \|_{L^2}^2
								\big).
\end{aligned}
\]
Finally, recalling \eqref{cota_final_E1} and \eqref{eq:z'/z}, we obtain
\[\begin{aligned}
|P_{13}|
	\lesssim& ~{}
			B^{-1} \|\partial_y \etc\|_{L^2}^2 
		+  B^{-2}\| \etc\|_{L^2}^2 
		+ (AB)^{-1}\|\zB \zc \|_{L^2}^2
		 + (AB)^{-1}\|\zA^2\partial_y \zc \|_{L^2}^2
.
\end{aligned}
\]
Collecting the previous inequalities, gathering the terms and using \eqref{eq:z2_w2} along with \eqref{eq:z1_w1}, one concludes \eqref{eq:P_Errores}.
Now we deal with
\[
\begin{aligned}
P_5=&~{} \int    \pB   ( \partial_y \zc   \partial_y M_1+\partial_y \zb   \partial_y M_2) =:P_{5,1}+P_{5,2}.
\end{aligned}
\]
Recalling the definition of $M_1$ on \eqref{eq:M} and by H\"older's inequality, \eqref{eq:vB_psi_prop} and \eqref{eq:chiA_zA}, one can see
\[
\begin{aligned}
|P_{5,1}|=&~{} \left|\int  \chi_A^2 \vB     \partial_y \zc  \Opg  \partial_y  ( L   N_2 +(Q_c-c) N_1)\right|
\\
\lesssim&~{} B \|  \chi_A     \partial_y \zc \|_{L^2}\| \chi_A \Opg  \partial_y  ( L   N_2 +(Q_c-c) N_1)\|_{L^2}
\\
\lesssim&~{} B \|  \zA^2     \partial_y \zc \|_{L^2}\| \zA^2 \Opg  \partial_y  ( L   N_2 +(Q_c-c) N_1)\|_{L^2}.
\end{aligned}
\]
Now, recalling \eqref{eq:L_N} and using \eqref{eq:sech_Opg_1pp} and \eqref{eq:sech_Opg_p}, we have
\[
\begin{aligned}
|P_{5,1}| \lesssim &~{} B \|  \zA^2     \partial_y \zc \|_{L^2} \bigg( \| \zA^2 \Opg  \partial_y  ( L   N_2 )\|_{L^2}
 \\
 & \qquad \qquad \qquad +\left\| \zA^2 \Opg  \partial_y  [\partial_y ((Q_c-c) u_1\eta_1)-\Qc' u_1\eta_1 ]\right\|_{L^2} \bigg)
\\
 \lesssim&~{} B\gar^{-1} \|u_1\|_{L^{\infty}} \|  \zA^2     \partial_y \zc \|_{L^2} \big( \| \zA^2 \partial_y u_1 \|_{L^2} +\| \zA^2 \eta_1 \|_{L^2} \big).
\end{aligned}
\]
We conclude, after applying \eqref{eq:sech_v1_w1}, that the term $P_{51}$ is bounded as follows:
\begin{equation}\label{P51} 
\begin{aligned}
|P_{5,1}|  \lesssim&~{} B\gar^{-1} \|u_1\|_{L^{\infty}} \|  \zA^2     \partial_y \zc \|_{L^2} \big( \| \wu \|_{L^2}+ \| \partial_y \wu \|_{L^2} +\| \we+(\Qc-c)\wu\|_{L^2} \big).
\end{aligned}
\end{equation}
Recalling the definition of $M_2$ on \eqref{eq:M} and by H\"older's inequality, we have
\[
\begin{aligned}
|P_{5,2}|=&~{} \left|\int   \chi_A^2 \vB   \partial_y \zb    \Opg \partial_y (N_1 + (Q_c-c) N_2)\right|
\\
\lesssim&~{} \|   \chi_A \vB   \partial_y \zb   \|_{L^2} \| \chi_A\Opg \partial_y (N_1 + (Q_c-c) N_2)\|_{L^2}
\end{aligned}
\]
Recalling \eqref{eq:L_N} and using  \eqref{eq:sech_Opg_1pp},  we obtain 
\begin{equation}\label{P52} 
\begin{aligned}
|P_{5,2}|
		\lesssim&~{} B\|   \zA^2   \partial_y \zb   \|_{L^2} \| \zA^2 \Opg \partial_y (N_1 + (Q_c-c) N_2)\|_{L^2}
		\\
		\lesssim&~{} B\|   \zA^2   \partial_y \zb   \|_{L^2}( \gar^{-1}\| \zA^2 \eta_1 u_1\|_{L^2} +\gar^{-1}\|\zA^2 u_1^2\|_{L^2})
		\\
		\lesssim&~{} B\gar^{-1} \|u_1\|_{L^\infty} \|   \zA^2   \partial_y \zb   \|_{L^2}( \| \we+(\Qc-c)\wu\|_{L^2} +\|\wu\|_{L^2}).
\end{aligned}
\end{equation}
Collecting the terms on \eqref{P51} and \eqref{P52}, we obtain
\[
\begin{aligned}
|P_5|\lesssim&~{} B\gar^{-1} \|u_1\|_{L^{\infty}} 
\\ &~{} \times \big(\|  \zA^2     \partial_y \zb \|_{L^2}+ \|  \zA^2     \partial_y \zc \|_{L^2}\big)
				\big(
					 \| \wu \|_{L^2}+ \| \partial_y \wu \|_{L^2}
					+\| \we+(\Qc-c)\wu\|_{L^2}
					\big). 
\end{aligned}
\]
Using \eqref{eq:z1_w1} and \eqref{eq:z2_w2}, we conclude
\begin{equation}\label{P5} %
\begin{aligned}
|P_5|\lesssim&~{} B\gar^{-2} \|u_1\|_{L^{\infty}} 
				\big( \| \wu \|_{L^2}^2+ \| \partial_y \wu \|_{L^2}^2 +\| \we+(\Qc-c)\wu\|_{L^2}^2 \big). 
\end{aligned}
\end{equation}
Let us recall that $\psi=\chi_A^2 \vB$ and consider the following decomposition of $P_6$:
\[
\begin{aligned}
P_6=&~{}\int   \chi_A^2 \vB  (  \partial_y \zc   \partial_y M_{1,\gar}+ \partial_y \zb   \partial_y M_{2,\gar})=:P_{6,1}+P_{6,2}
\end{aligned}
\]

Let us focus on $P_{6,1}$, replacing $M_{1,\gar}$ \eqref{eq:Mgar} and integrating by parts, we have
\[
\begin{aligned}
P_{6,1}=&~{}\int  \chi_A^2 \vB  \partial_y \zc   \partial_y M_{1,\gar}
\\
=&~{}- \gar \int   \chi_A^2 \vB \partial_y \zc   \Opg\partial_y  \left(  R_c''  \partial_y  \zc  + 2R_c' \partial_y^2 \zc   +Q_c''  \partial_y  \zb  + 2Q_c' \partial_y^2 \zb  \right)
\\
=&~{} \gar \int  \big( (2\chi_A' \vB+\chi_A\zB^2) \partial_y \zc+\chi_A \vB \partial_y^2 \zc\big)   \\
&~{} \qquad \times  \chi_A\Opg  \left(  R_c''  \partial_y  \zc  + 2R_c' \partial_y^2 \zc   -Q_c''  \partial_y  \zb  + 2\partial_y(Q_c' \partial_y \zb ) \right).
\end{aligned}
\]
Introducing the auxiliary function $\phi$; using H\"older inequality along with \eqref{eq:cosh_X_x} and \eqref{eq:cosh_kink}, 
\eqref{eq:chiA_zA}, and \eqref{eq:vB_psi_prop},
one gets 
\[
\begin{aligned}
|P_{6,1}|
\lesssim&~{}
\gar \| \big( (2\chi_A' \vB+\chi_A\zB^2) \phi \partial_y \zc+\chi_A\phi \vB \partial_y^2 \zc\big) \|_{L^2}  
\\&~{}~{}\times  \|\zA^2\phi^{-1}\Opg  \left(  R_c''  \partial_y  \zc  + 2R_c' \partial_y^2 \zc   -Q_c''  \partial_y  \zb  + 2\partial_y(Q_c' \partial_y \zb ) \right)\|_{L^2}
\\
\lesssim&~{} \gar^{1/2} \big(\| \chi_A\zB \partial_y \zc\|_{L^2}+\|\chi_A \zB \partial_y^2 \zc \|_{L^2}  \big)
\\&~{}~{}\times \big( \|\zA^2\phi^{-1}( R_c''  \partial_y  \zc  + 2R_c' \partial_y^2 \zc   -Q_c''  \partial_y  \zb)\|_{L^2}  + \|\zA^2\phi^{-1}Q_c' \partial_y \zb \|_{L^2}\big)
\\
\lesssim&~{} \gar^{1/2} \big(\| \chi_A\zB \partial_y \zc\|_{L^2}+\|\chi_A \zB \partial_y^2 \zc \|_{L^2}  \big)
\\&~{}~{}\times \big(  \|\zA^2\phi^{-1} R_c' \partial_y^2 \zc\|_{L^2} +\|\zA^2\phi^{-1} R_c''  \partial_y  \zc\|_{L^2}    +\|\zA^2\phi^{-1}Q_c''  \partial_y  \zb\|_{L^2} \big).
\end{aligned}
\]
Then, applying \eqref{eq:CZzxx}, \eqref{eq:CZzx}, \eqref{eq:Q_z2x} and Lemma \ref{lem:sech_ppz},  we get
\[
\begin{aligned}
|P_{61}|
\lesssim&~{} \gar^{1/2} \bigg(
						 \| \partial_y^2 \etc\|_{L^2}
						+ \| \partial_y \etc\|_{L^2}
						 +B^{-1/2}\| \etc\|_{L^2}
					\\
					&~{} \qquad 	+B^{-1/2}\| \partial_y \etc\|_{L^2}
						\\
						&~{} \qquad +(AB)^{-1/2} \left( \| \zeta_{B}  \zc\|_{L^2} 
									+ \| \zeta_{B} \partial_y \zc\|_{L^2} \right)
				 \bigg)
\\&~{}~{}\times \bigg( 
				 \| \partial_y^2 \etc\|_{L^2}
				 +B^{-1/2}\| \partial_y \etc\|_{L^2}
				 +B^{-1/2}\| \etc\|_{L^2} 
	\\
	&~{} \qquad +(AB)^{-1/2} \left( \| \zeta_{B}  \zc \|_{L^2} + \| \zeta_{B} \partial_y \zc\|_{L^2} \right)
		\\&
			\qquad +\sech(\gamma A)\|\zA\partial_y^2 \zc\|_{L^2}
				+  \| \etc\|_{L^2}+\| \partial_y \etc\|_{L^2}
			\\
			&\qquad 	  +\sech^{1/2} \left(\gamma A\right)  \left\| \sech^{1/2} \left(\gamma y\right) \partial_y \zc\right\|_{L^2}
				\\
				&\qquad  +\| \etb\|_{L^2}+\| \partial_y \etb\|_{L^2}
				 +\sech^{1/2} \left(\gamma A\right)  \left\| \sech^{1/2} \left(\gamma y\right) \partial_y \zb\right\|_{L^2}
			 \bigg)
\\
\lesssim&~{} \gar^{1/2} \big(
						 \| \partial_y^2 \etc\|_{L^2}
						+ \| \partial_y \etc\|_{L^2}
						 +B^{-1/2}\| \etc\|_{L^2}
						+(AB)^{-1/2} \left( \| \zeta_{B}  \zc\|_{L^2} 
									+ \| \zeta_{B} \partial_y \zc\|_{L^2} \right)
				 \big)
\\&~{}~{}\times \bigg( 
				 \| \partial_y^2 \etc\|_{L^2}
				 +  \| \etc\|_{L^2}+\| \partial_y \etc\|_{L^2}
				  +\| \etb\|_{L^2}+\| \partial_y \etb\|_{L^2}
	\\&
	\qquad +(AB)^{-1/2} \left( \| \zeta_{B}  \zc \|_{L^2} + \| \zeta_{B} \partial_y \zc\|_{L^2} \right)
	\\
	&\qquad 		+\sech(\gamma A)
			\big( \|\zA\partial_y^2 \zc\|_{L^2}		
				  +  \left\| \zA \partial_y \zc\right\|_{L^2}
				 + \left\| \zA \partial_y \zb\right\|_{L^2}
			 \big)
			 \bigg)
.
\end{aligned}
\]
Finally, using \eqref{eq:z2_w2} and  \eqref{eq:z1_w1} along with Cauchy-Schwarz inequality, we obtain
\begin{equation}\label{P61}
\begin{aligned}
|P_{61}|
\\
\lesssim& ~{}\gar^{1/2} \big(
						 \| \partial_y^2 \etc\|_{L^2}
						+ \| \partial_y \etc\|_{L^2}
						 +B^{-1/2}\| \etc\|_{L^2}
						+(AB)^{-1/2} \gar^{-1/2}  \| \we+(\Qc-c)\wu\|_{L^2} 
				 \big)
\\&~{}\times \bigg( 
				 \| \partial_y^2 \etc\|_{L^2}
				 +  \| \etc\|_{L^2}+\| \partial_y \etc\|_{L^2}
				  +\| \etb\|_{L^2}+\| \partial_y \etb\|_{L^2}
	\\&
			\qquad +\sech(\gamma A) \gar^{-1}  
			\big( 
				\|\partial_y \wu\|_{L^2}
				 +\| \wu\|_{L^2} 
				+\| \we+(\Qc-c)\wu\|_{L^2} 		 
			 \big)
			 \bigg)
\\
\lesssim&~{} \gar^{1/2}  \big( 
				 \| \partial_y^2 \etc\|_{L^2}^2+\| \partial_y \etb+(\Qc-c)\partial_y \etc\|_{L^2}^2
				\\
				&~{} \qquad +\| \partial_y \etc\|_{L^2}^2 +  \| \etc\|_{L^2}^2
				  +\| \etb+(\Qc-c)\etc\|_{L^2}^2
				  \big)
	\\&
			+\left(\sech(\gamma A) \gar^{-1/2}  +(AB)^{-1/2} \right)
			\big( 
				\|\partial_y \wu\|_{L^2}^2
				 +\| \wu\|_{L^2}^2
				+\| \we+(\Qc-c)\wu\|_{L^2}^2		 
			 \big)
.
\end{aligned}
\end{equation}

Now, for $P_{6,2}$, we recall $M_{2,\gar}$ on \eqref{eq:Mgar} and using \eqref{eq:cosh_X_x} one obtains 
\[
\begin{aligned}
|P_{6,2}|
=&~{}\gar \left| \int  \chi_A^2 \vB  \partial_y \zb   \Opg \partial_y (Q_c''  \partial_y  \zc  + 2Q_c' \partial_y^2 \zc )\right|
\\
\lesssim &~{}\gar \|\chi_A^2 \vB \phi \partial_y \zb   \|_{L^2} \|\phi^{-1}\Opg \partial_y (Q_c'' \partial_y \zc  + 2Q_c' \partial_y^2 \zc )\|_{L^2}
\\
\lesssim &~{}\gar^{1/2} \|\chi_A^2 \vB \phi \partial_y \zb   \|_{L^2} \big(
								 \|\phi^{-1} Q_c'' \partial_y \zc \|_{L^2} 
								+\|\phi^{-1} Q_c' \partial_y^2 \zc \|_{L^2}
								\big)
\end{aligned}
\]

Similar to $P_{6,1}$, by Lemma \ref{lem:sech_pz}, along with \eqref{eq:CZzx} and \eqref{eq:CZzxx}; and \eqref{eq:z2_w2}, one concludes that
\begin{equation}\label{P62}
\begin{aligned}
|P_{6,2}|
	\lesssim&~{} \gar^{1/2} \big(  \| \partial_y \etb\|_{L^2}+\| \etb\|_{L^2}
	+\|\wu\|_{L^2}+\|\partial_y\wu\|_{L^2}+\|\we+(\Qc-c)\wu\|_{L^2}
	\big)
	\\&\times
			\big(
								 \|\phi^{-1} Q_c'' \partial_y \zc \|_{L^2} 
								+\|\phi^{-1} Q_c' \partial_y^2 \zc \|_{L^2}
								\big)
	\\
		\lesssim&~{} \gar^{1/2} \big(  \| \partial_y \etb\|_{L^2}+\| \etb\|_{L^2}
	+\|\wu\|_{L^2}+\|\partial_y\wu\|_{L^2}+\|\we+(\Qc-c)\wu\|_{L^2}
	\big)
	\\&\times
			\bigg(
								 \| \etc\|_{L^2}+\| \partial_y \etc\|_{L^2}+\sech^{1/2} \left(\gamma A\right) \|\sech^{1/2}(\gamma y) \partial_y \zc \|_{L^2}
	\\&							
								+\| \partial_y^2 \etc\|_{L^2}+B^{-1/2}\| \partial_y \etc\|_{L^2}+B^{-1/2}\| \etc\|_{L^2} 
	\\&
	+(AB)^{-1/2} \left( \| \zeta_{B}  \zc \|_{L^2} + \| \zeta_{B} \partial_y \zc \|_{L^2} \right)
			+\sech(\gamma A)\|\zA\partial_y^2 \zc \|_{L^2}
								\bigg)
		\\
		\lesssim&~{} \gar^{1/2} \big(  \| \partial_y \etb\|_{L^2}+\| \etb\|_{L^2}
	+\|\wu\|_{L^2}+\|\partial_y\wu\|_{L^2}+\|\we+(\Qc-c)\wu\|_{L^2}
	\big)
	\\&\times
			\bigg(
					 \| \etc\|_{L^2}+\| \partial_y \etc\|_{L^2}
					 +\| \partial_y^2 \etc\|_{L^2}
	\\&
			\qquad +\big(\sech(\gamma A) \gar^{-1}+(AB\gar)^{-1/2} \big)\|\wu+(\Qc-c)\we \|_{L^2} 
								\bigg)
	\\
	\lesssim&~{} \gar^{1/2} \big(  \| \partial_y \etb\|_{L^2}^2+\| \etb\|_{L^2}^2
							+ \| \etc\|_{L^2}^2+\| \partial_y \etc\|_{L^2}^2
					 +\| \partial_y^2 \etc\|_{L^2}^2
					 \big)
	\\&
	+\gar^{1/2}\big( 
				\|\wu\|_{L^2}^2+\|\partial_y\wu\|_{L^2}^2+\|\we+(\Qc-c)\wu\|_{L^2}^2
				\big)
	\\
	\lesssim&~{} \gar^{1/2} \big(  \| \partial_y \etb+(\Qc-c)\etc\|_{L^2}^2+\| \etb+(\Qc-c)\etc\|_{L^2}^2
					 \big)
					 \\
	&~{} + \gar^{1/2} \big( \| \etc\|_{L^2}^2+\| \partial_y \etc\|_{L^2}^2
					 +\| \partial_y^2 \etc\|_{L^2}^2
					 \big)
	\\&
	+\gar^{1/2}\big( 
				\|\wu\|_{L^2}^2+\|\partial_y\wu\|_{L^2}^2+\|\we+(\Qc-c)\wu\|_{L^2}^2
				\big).
\end{aligned}
\end{equation}
Collecting \eqref{P61} along with \eqref{P62}, and gathering the terms
\begin{equation}\label{P6}
\begin{aligned}
|P_6|
	\lesssim&~{}
 \gar^{1/2}  \big( 
				 \| \partial_y^2 \etc\|_{L^2}^2+\| \partial_y \etb+(\Qc-c)\partial_y \etc\|_{L^2}^2\big)
	\\&
				+ \gar^{1/2}  \big( \| \partial_y \etc\|_{L^2}^2 +  \| \etc\|_{L^2}^2
				  +\| \etb+(\Qc-c)\etc\|_{L^2}^2
				  \big)
	\\&
			+\gar^{1/2} \big(\|\partial_y \wu\|_{L^2}^2  +\| \wu\|_{L^2}^2 +\| \we+(\Qc-c)\wu\|_{L^2}^2 \big).
\end{aligned}
\end{equation}
Now we consider the modulation terms. Recalling $M_{1,c}$ and $M_{2,c}$ on \eqref{eq:Mc}, we consider the following decomposition 
\[
\begin{aligned}
P_7=&~{}
		\int    \pB    \partial_y \zc   \partial_y M_{1,c}
		+\int    \pB  \partial_y \zb   \partial_y M_{2,c}
\\
=&~{}
		\dot c \int    \pB    \big(\partial_y \zc    \Opg \partial_y (  \Lambda R_c u_1 + (\Lambda Q_c-1) \eta_1 )
								+ \partial_y \zb   \Opg \partial_y( (\Lambda Q_c-1)u_1 ) 
								\big)
		\\&
		-\dot c \int    \pB    \big(\partial_y \zc    \Opg \partial_y (R_c)+ \partial_y \zb   \Opg \partial_y(Q_c  ) 
								\big)
		\\
		&- (\dot\rho-c)\int    \pB   \big( \partial_y \zc   \Opg\partial_y \left( \Qc'\eta_1 +\Rc' u_1\right)
							 	+ \partial_y \zb  \Opg \partial_y(\Qc' u_1) 
								\big)
		\\&+(\dot\rho-c) \int    \pB   \big(  \partial_y \zc   \partial_y^2 \zb + \partial_y \zb    \partial_y^2 \zc  \big)
\\&		
=:P_{7,1}+P_{7,2}+P_{7,3}+P_{7,4}.
\end{aligned}
\]
Let us use the definition of $ \pB $ and  focus on $P_{7,1}$. Using H\"older's inequality, one gets
\[
\begin{aligned}
|P_{7,1}|
\leq&~{}
		\left|\dot c \int  \chi_A^2\vB   \left(\partial_y \zc    \Opg \partial_y (\Lambda R_c u_1 +(\Lambda Q_c-1) \eta_1 ) 
								\right)\right|
	\\
	&~{}
		+ \left|\dot c \int  \chi_A^2\vB   \left(\partial_y \zb   \Opg \partial_y((\Lambda Q_c-1)u_1 ) 
								\right)\right|
	\\
	\lesssim&~{}|\dot c| \|  \chi_A\vB  \partial_y \zc  \|_{L^2} \|\chi_A \Opg \partial_y (\Lambda R_c u_1 +(\Lambda Q_c-1) \eta_1 )\|_{L^2}
	\\&
					+|\dot c| \| \chi_A\vB   \partial_y \zb \|_{L^2} \|\chi_A \Opg \partial_y((\Lambda Q_c-1)u_1 )\|_{L^2}
		\\
	\lesssim&~{}|\dot c| B \|  \zA^2  \partial_y \zc  \|_{L^2} \|\zA^2 \Opg \partial_y (\Lambda R_c u_1 +(\Lambda Q_c-1) \eta_1 )\|_{L^2}
	\\&
					+|\dot c| B\| \zA^2   \partial_y \zb \|_{L^2} \|\zA^2 \Opg \partial_y((\Lambda Q_c-1)u_1 )\|_{L^2}.
\end{aligned}
\]
Now, using \eqref{eq:sech_Opg_p} along with \eqref{eq:z1_w1} and \eqref{eq:z2_w2}, we obtain
\begin{equation}\label{P71}
\begin{aligned}
|P_{7,1}|
	\lesssim&~{}|\dot c| B \gar^{-1/2}\|  \zA^2  \partial_y \zc  \|_{L^2} \|\zA (\Lambda R_c \wu +(\Lambda Q_c-1) \we )\|_{L^2}
	\\&
					+|\dot c| B\gar^{-1/2}\| \zA^2   \partial_y \zb \|_{L^2} \|\zA(\Lambda Q_c-1)\wu \|_{L^2}
	\\
	\lesssim&~{}|\dot c| B \gar^{-1}\|  \we+(\Qc-c)\wu \|_{L^2} \| \zA (\Lambda R_c \wu +(\Lambda Q_c-1) \we )\|_{L^2}
	\\&
					+|\dot c| B\gar^{-3/2}(\| \wu\|_{L^2}+\| \partial_y \wu\|_{L^2}+\|\we+(\Qc-c) \wu\|_{L^2}) 
					\\
					&\quad  \times \|\zA(\Lambda Q_c-1)\wu \|_{L^2}.
\end{aligned}
\end{equation}
Let us focus on $P_{7,2}$, by H\"older's inequality
\[
\begin{aligned}
|P_{7,2}|=&~{}
		|\dot c|\left| \int   \chi_A^2\vB    \big(\partial_y \zc    \Opg \partial_y (R_c )+ \partial_y \zb   \Opg \partial_y(Q_c ) \big)\right|
		\\
		\lesssim&~{}	|\dot c|\big( \|    \chi_A^2 \vB \phi \partial_y \zc  \|_{L^2} \|\phi^{-1}  \Opg \partial_y (R_c )\|_{L^2}
		\\
		&~{}\qquad  +\|\chi_A^2 \vB \phi  \partial_y \zb \|_{L^2} \|\phi^{-1} \Opg \partial_y(Q_c ) \|_{L^2}\big)
		\\
		\lesssim&~{}	|\dot c| \big(\|    \chi_A^2 \vB \phi \partial_y \zc  \|_{L^2} 
								+ \|\chi_A^2 \vB \phi  \partial_y \zb \|_{L^2}
								\big) 
		\\
		\lesssim&~{}	|\dot c| \big(\|    \chi_A \zB \partial_y \zc  \|_{L^2} 
								+ \|\chi_A \zB  \partial_y \zb \|_{L^2}
								\big) 
\end{aligned}
\]
and using \eqref{eq:CZzx}, we obtain
\begin{equation}\label{P72}
\begin{aligned}
|P_{7,2}|
		\lesssim&~{}	|\dot c| \big(   \| \partial_y \etb\|_{L^2}+ \| \partial_y \etc\|_{L^2}+ \| \etb\|_{L^2}+\| \etc\|_{L^2}
		\\
	&\qquad + \| \wu\|_{L^2}+\|\partial_y\wu\|_{L^2}+\|\we+(\Qc-c)\wu\|_{L^2}
								\big) .
\end{aligned}
\end{equation}

Now, for $P_{7,3}$.  Similar as before, using H\"older's inequality and Lemma \ref{lem:est_IOp}, we obtain
\[
\begin{aligned}
|P_{7,3}|
		     =&~{} |\dot\rho-c|\left|\int   \chi_A^2 \vB  \big( \partial_y \zc   \Opg\partial_y \left( \Qc'\eta_1 +\Rc' u_1\right)
							 	+ \partial_y \zb  \Opg \partial_y(\Qc' u_1) 
								\big)	\right|							
	\\
	\lesssim&~{}
		|\dot\rho-c| \big(\|  \chi_A^2 \vB \phi \partial_y \zc \|_{L^2}  \|\phi^{-1}\Opg\partial_y \left( \Qc'\eta_1 +\Rc' u_1\right)\|_{L^2}
		\\& \qquad\qquad
				+\|    \chi_A^2 \vB \phi \partial_y \zb \|_{L^2}\| \phi^{-1}\Opg \partial_y(\Qc' u_1) \|_{L^2}\big).
\end{aligned}
\]
Using \eqref{eq:cosh_X_x} and \eqref{eq:CZzx}, along with \eqref{eq:z1_w1} and \eqref{eq:z2_w2}, we obtain
\begin{equation}\label{P73}
\begin{aligned}
|P_{7,3}|
	\lesssim&~{}
		|\dot\rho-c| \gar^{-1/2} \big( \| \partial_y \etc\|_{L^2}+\| \etc\|_{L^2}
	+ \| \we+(\Qc-c)\wu\|_{L^2}\big)
	\\&~{}
	\times  ( \|\we +(\Qc-c)\wu\|_{L^2}+\|\wu\|_{L^2}) \big)
		\\& 
			+|\dot\rho-c| \gar^{-1/2} ( \| \partial_y \etb\|_{L^2}+\| \etb\|_{L^2}
	 \\
	 &~{} \qquad \qquad \qquad+ \|\wu\|_{L^2}+\|\partial_y\wu\|_{L^2}+\|\we+(\Qc-c)\wu\|_{L^2})\| \wu \|_{L^2}
				\big)
	\\
	\lesssim&~{}
		|\dot\rho-c| \gar^{-1/2} \big( \| \partial_y \etc\|_{L^2}^2+\| \etc\|_{L^2}^2
	+\| \partial_y \etb\|_{L^2}^2+\| \etb\|_{L^2}^2
	\\
	&~{} \qquad \qquad \qquad + \|\wu\|_{L^2}^2+\|\partial_y\wu\|_{L^2}^2+\|\we+(\Qc-c)\wu\|_{L^2}^2
				\big).
\end{aligned}
\end{equation}
For the last term, we use \eqref{eq:CZzxx}, obtaining
\[
\begin{aligned}
|P_{7,4}|=&~{}
		|\dot\rho-c|\left| \int    \pB   \big(  \partial_y \zc   \partial_y^2 \zb + \partial_y \zb    \partial_y^2 \zc  \big)\right|
	\\
	= &~{}
		|\dot\rho-c|\left| \int   \big(  \chi_A'\chi_A\vB+\chi_A^2 \zB^2  \big)\partial_y \zc   \partial_y \zb \right|
	\\ 
	\lesssim&~{}
	|\dot\rho-c|\big( \| \chi_A\zB\partial_y \zc  \|_{L^2} \| \chi_A\zB \partial_y \zb  \|_{L^2}+A^{-1}B\| \zA^2 \partial_y \zc  \|_{L^2} \| \zA \partial_y \zb  \|_{L^2}\big).
\end{aligned}
\]
Now, using \eqref{eq:z2_w2} and \eqref{eq:z1_w1}, we conclude
\begin{equation}\label{P74}
\begin{aligned}
|P_{7,4}|
	\lesssim&~{}
	|\dot\rho-c| \big( \| \partial_y \etc\|_{L^2}^2+\| \etc\|_{L^2}^2
	+\| \partial_y \etb\|_{L^2}^2+\| \etb\|_{L^2}^2\big)
	\\&
	+|\dot\rho-c| A^{-1}B\gar^{-3/2} \big( \|\wu\|_{L^2}^2+\|\partial_y \wu\|_{L^2}^2+\|\we+(\Qc-c)\wu\|_{L^2}^2 \big)
	\\
		\lesssim&~{}
	|\dot\rho-c| \big( \| \partial_y \etc\|_{L^2}^2+\| \etc\|_{L^2}^2
	+\|(\Qc-c)\partial_y \etc+ \partial_y \etb\|_{L^2}^2+\| \etb\|_{L^2}^2\big)
	\\&
	+|\dot\rho-c| A^{-1}B\gar^{-3/2} \big( \|\wu\|_{L^2}^2+\|\partial_y \wu\|_{L^2}^2+\|\we+(\Qc-c)\wu\|_{L^2}^2 \big).
\end{aligned}
\end{equation}
Collecting \eqref{P71}, \eqref{P72}, \eqref{P73} and \eqref{P74} we obtain
\[
\begin{aligned}
|P_7| \lesssim&~{} 
	|\dot c| \big(   \| \partial_y \etb+(\Qc-c)\partial_y \etc\|_{L^2}+ \| \partial_y \etc\|_{L^2}+ \| \etb+(\Qc-c)\etc\|_{L^2}+\| \etc\|_{L^2}
	\big)
	\\&
	+|\dot c| \big(  \| \wu\|_{L^2}+\|\partial_y\wu\|_{L^2}+\|\we+(\Qc-c)\wu\|_{L^2}
								\big) 
		\\&
			+|\dot c| B \gar^{-1}\|  \we+(\Qc-c)\wu \|_{L^2} \| \zA (\Lambda R_c \wu +(\Lambda Q_c-1) \we )\|_{L^2}
	\\&
					+|\dot c| B\gar^{-3/2}(\| \wu\|_{L^2}+\| \partial_y \wu\|_{L^2}+\|\we+(\Qc-c) \wu\|_{L^2}) \|\zA(\Lambda Q_c-1)\wu \|_{L^2}
	\\&
	+	|\dot\rho-c| \gar^{-1/2} \big( \| \partial_y \etc\|_{L^2}^2+\| \etc\|_{L^2}^2
									\big)
	\\& 
	+	|\dot\rho-c| \gar^{-1/2} \big( \| \partial_y \etb+(\Qc-c)\partial_y \etc\|_{L^2}^2+\| \etb+(\Qc-c)\etc\|_{L^2}^2
							\big)
	\\& + |\dot\rho-c| \gar^{-1/2} \big( \|\wu\|_{L^2}^2+\|\partial_y\wu\|_{L^2}^2+\|\we+(\Qc-c)\wu\|_{L^2}^2
							\big)
	\\&
	+|\dot\rho-c| \big( \| \partial_y \etc\|_{L^2}^2
					+\| \etc\|_{L^2}^2
					+\| \partial_y \etb\|_{L^2}^2
					+\| \etb\|_{L^2}^2\big)
	\\&
	+|\dot\rho-c| A^{-1}B\gar^{-3/2} \big( \|\wu\|_{L^2}^2+\|\partial_y \wu\|_{L^2}^2+\|\we+(\Qc-c)\wu\|_{L^2}^2 \big).
\end{aligned}
\]
Simplifying,
\[
\begin{aligned}
|P_7| 	\lesssim&~{}
		|\dot c| \big(   \| \partial_y \etb+(\Qc-c)\partial_y \etc\|_{L^2}+ \| \partial_y \etc\|_{L^2}+ \| \etb+(\Qc-c)\etc\|_{L^2}+\| \etc\|_{L^2}
	\big)
	\\&
	+|\dot c| \big(  \| \wu\|_{L^2}+\|\partial_y\wu\|_{L^2}+\|\we+(\Qc-c)\wu\|_{L^2}
								\big) 
	\\&
	+	|\dot\rho-c| \gar^{-1/2} \big( \| \partial_y \etc\|_{L^2}^2+\| \etc\|_{L^2}^2
									+\| \partial_y \etb+(\Qc-c)\partial_y \etc\|_{L^2}^2+\| \etb+(\Qc-c)\etc\|_{L^2}^2
														\big)
	\\& + |\dot\rho-c| \gar^{-1/2} \big( \|\wu\|_{L^2}^2+\|\partial_y\wu\|_{L^2}^2+\|\we+(\Qc-c)\wu\|_{L^2}^2
							\big)
	\\&
	     +|\dot c| B\gar^{-3/2}(\| \wu\|_{L^2}+\| \partial_y \wu\|_{L^2}+\|\we+(\Qc-c) \wu\|_{L^2}) 
			\\
			&\quad  \times 		\big(\| \zA(\Lambda Q_c-1)\wu \|_{L^2} + \| \zA (\Lambda R_c \wu +(\Lambda Q_c-1) \we )\|_{L^2}\big).
\end{aligned}
\]
Finally, noticing that $|\Lambda \Qc|\lesssim \Qc^{1/2}$ and applying Cauchy-Schwarz, we get
\begin{equation}\label{P7}
\begin{aligned}
|P_7| 
	\lesssim&~{}
		|\dot c| \big(   \| \partial_y \etb+(\Qc-c)\partial_y \etc\|_{L^2}+ \| \partial_y \etc\|_{L^2}+ \| \etb+(\Qc-c)\etc\|_{L^2}+\| \etc\|_{L^2}
	\big)
	\\&
	+|\dot c| \big(  \| \wu\|_{L^2}+\|\partial_y\wu\|_{L^2}+\|\we+(\Qc-c)\wu\|_{L^2}
								\big) 
	\\&
	+	|\dot\rho-c| \gar^{-1/2} \big( \| \partial_y \etc\|_{L^2}^2+\| \etc\|_{L^2}^2 \big)
														\\&
	+	|\dot\rho-c| \gar^{-1/2} \big( \| \partial_y \etb+(\Qc-c)\partial_y \etc\|_{L^2}^2+\| \etb+(\Qc-c)\etc\|_{L^2}^2
														\big)
	\\& + |\dot\rho-c| \gar^{-1/2} \big( \|\wu\|_{L^2}^2+\|\partial_y\wu\|_{L^2}^2+\|\we+(\Qc-c)\wu\|_{L^2}^2
							\big)
	\\&
	     +|\dot c| B\gar^{-3/2}(\| \wu\|_{L^2}^2+\| \partial_y \wu\|_{L^2}^2+\|\we+(\Qc-c) \wu\|_{L^2}^2) .
\end{aligned}
\end{equation}
Finally, let us consider the terms 
\[%
-\frac12 \int  \pB  \Rc'  (\partial_y \zc )^2, \mbox{ and }
 -\int  \pB   \Qc'  \partial_y \zc   \partial_y \zb 
\]
Firstly, using H\"older's inequality and \eqref{lem:sech_pz},  along with \eqref{eq:z1_w1} and \eqref{eq:z2_w2}, we obtain
\[
\begin{aligned}
& \left|  \int \chi_A^2 \vB  \Qc'  \partial_y \zc   \partial_y \zb \right|
\\
&~{} \lesssim \|  \zA^2  (\Qc')^{3/4}   \partial_y \zb \|_{L^2} \|  \chi_A^2   (\Qc')^{3/4}  \partial_y \zc   \|_{L^2}
\\
&~{}
\lesssim   \big( \| \etb\|_{L^2}+\| \partial_y \etb\|_{L^2}+\gar^{-1}\sech^{1/2} \left(\gamma A\right) \big(
 \| \wu  \|_{L^2} + \|\partial_y \wu  \|_{L^2} +  \|\we+(\Qc-c)\wu \|_{L^2}
 \big)\big)
 \\
 &\quad \times
 \big(\| \etc\|_{L^2}+\| \partial_y \etc\|_{L^2}+\gar^{-1/2}\sech^{1/2} \left(\gamma A\right)  \left\| \we+(\Qc-c)\wu\right\|_{L^2}\big)
 \\
&~{}  \lesssim   \big( \| \etb+(\Qc-c)\etc\|_{L^2}+\| \partial_y \etb+(\Qc-c)\partial_y \etc\|_{L^2}+\| \etc\|_{L^2}+\| \partial_y \etc\|_{L^2} \big)
\\
  &\qquad \times
 \big(\| \etc\|_{L^2}+\| \partial_y \etc\|_{L^2}+B^{-1}  \left\| \we+(\Qc-c)\wu\right\|_{L^2}\big) \\
&~{} \quad + B^{-1} \big(
 \| \wu  \|_{L^2} + \|\partial_y \wu  \|_{L^2} +  \|\we+(\Qc-c)\wu \|_{L^2} \big)
 \\
 &\qquad \times
 \big(\| \etc\|_{L^2}+\| \partial_y \etc\|_{L^2}+B^{-1}  \left\| \we+(\Qc-c)\wu\right\|_{L^2}\big).
\end{aligned}
\]
A final rearrangement gives
\[
\begin{aligned}
& \left|  \int \chi_A^2 \vB  \Qc'  \partial_y \zc   \partial_y \zb \right|
\\
&~{}  \lesssim %
\| \partial_y \etb+(\Qc-c)\partial_y \etc\|_{L^2} \big(\| \etc\|_{L^2}+\| \partial_y \etc\|_{L^2}+B^{-1}  \left\| \we+(\Qc-c)\wu\right\|_{L^2}\big)
\\
&~{} \quad 
+\| \etc\|_{L^2}^2
+\| \partial_y \etc\|_{L^2}^2
+\| \etb+(\Qc-c)\etc\|_{L^2}^2
\\
&~{}\quad 
+B^{-1} (\| \wu  \|_{L^2}^2 
+ \|\partial_y \wu  \|_{L^2}^2
+  \|\we+(\Qc-c)\wu \|_{L^2}^2).
\end{aligned}
\]

On the other side, applying H\"older's inequality and \eqref{lem:sech_pz} along with \eqref{eq:z2_w2}, we obtain
\[
\begin{aligned}
\left|-\frac12 \int  \pB  \Rc'  (\partial_y \zc )^2 \right|
\lesssim&~{}  \int \zA^2  (\Qc')^{3/4}  (\partial_y \zc )^2
\\
\lesssim&~{}  \| \etc\|_{L^2}^2+\| \partial_y \etc\|_{L^2}^2
+B^{-1} \left\| \we+(\Qc-c)\wu\right\|_{L^2}^2
\end{aligned}
\]
Recalling \eqref{dP} along with  \eqref{P1_tilde}, and collecting \eqref{eq:P_Errores}, \eqref{P5}, \eqref{P6}, and \eqref{P7}, one gets
\[
\begin{aligned}
\dt \mathcal{P}
\geq&~{}\frac12  \int \big( 3(\partial_y^2 \etc)^2 +(1-c^2+3\Rc) (\partial_y \etc)^2 \big)
				+  { \frac12}\int  \big( (Q_c-c) \partial_y  \etc + \partial_y \etb\big)^2
	\\&-C_3( \| \etc\|_{L^2}^2+\| \partial_y \etc\|_{L^2}^2
				+B^{-1} \left\| \we+(\Qc-c)\wu\right\|_{L^2}^2)
	\\& -C_3 \| \partial_y \etb+(\Qc-c)\partial_y \etc\|_{L^2} \big(
						\| \etc\|_{L^2}+\| \partial_y \etc\|_{L^2}
						+B^{-1}  \left\| \we+(\Qc-c)\wu\right\|_{L^2}
						\big)
	\\&-C_3(
			\| \etc\|_{L^2}^2
			+\| \partial_y \etc\|_{L^2}^2
			+\| \etb+(\Qc-c)\etc\|_{L^2}^2
			)
	\\&
	-C_3 B^{-1} (
			\|\partial_y \wu  \|_{L^2}^2
			+\| \wu  \|_{L^2}^2  
			+  \|\we+(\Qc-c)\wu \|_{L^2}^2)
		)
	\\&
	-C_3|\dot c| \big(  
					 \| \partial_y \etb+(\Qc-c)\partial_y \etc\|_{L^2}
					 + \| \partial_y \etc\|_{L^2}
					 + \| \etb+(\Qc-c)\etc\|_{L^2}
					 +\| \etc\|_{L^2}
				\big)
	\\&
	-C_3|\dot c| \big( 
				\|\partial_y \wu  \|_{L^2}
			+\| \wu  \|_{L^2}  
				 +\|\we+(\Qc-c)\wu\|_{L^2}
				\big) 
	\\&
	-C_3	|\dot\rho-c| \gar^{-1/2} \big( 
							\| \partial_y \etc\|_{L^2}^2
							+\| \etc\|_{L^2}^2
							+\| \partial_y \etb+(\Qc-c)\partial_y \etc\|_{L^2}^2
							+\| \etb+(\Qc-c)\etc\|_{L^2}^2
						\big)
	\\& 
	-C_3 |\dot\rho-c| \gar^{-1/2} \big( 
							\|\partial_y \wu  \|_{L^2}^2
							+\| \wu  \|_{L^2}^2  
							+\|\we+(\Qc-c)\wu\|_{L^2}^2
							\big)
	\\&
	  -C_3|\dot c| B\gar^{-3/2}\big(
	  					\|\partial_y \wu  \|_{L^2}^2
						+\| \wu  \|_{L^2}^2  
						+\|\we+(\Qc-c) \wu\|_{L^2}^2
				\big) 
	\\&
	-C_3  \gar^{1/2}  \big( 
					 \| \partial_y^2 \etc\|_{L^2}^2
					 +\| \partial_y \etb+(\Qc-c)\partial_y \etc\|_{L^2}^2
				\big)
	\\&
	-C_3 \gar^{1/2}  \big( 
					\| \partial_y \etc\|_{L^2}^2 
					+  \| \etc\|_{L^2}^2
					 +\| \etb+(\Qc-c)\etc\|_{L^2}^2
					  \big)
	\\&
	-C_3\gar^{1/2}\big( 
				\|\partial_y \wu\|_{L^2}^2
				 +\| \wu\|_{L^2}^2
				+\| \we+(\Qc-c)\wu\|_{L^2}^2		 
			 \big)
	\\&
	-C_3 B\gar^{-2} \|u_1\|_{L^{\infty}} \big(
					 \| \partial_y \wu \|_{L^2}^2
					 + \| \wu \|_{L^2}^2
					+\| \we+(\Qc-c)\wu\|_{L^2}^2
					\big).
\end{aligned}
\]
Rearranging the terms, we obtain
\[
\begin{aligned}
\dt \mathcal{P}
\geq&~{}\frac32  \int (\partial_y^2 \etc)^2
				+  { \frac12}\int  \big( (Q_c-c) \partial_y  \etc + \partial_y \etb\big)^2
	\\& 
	-C_3 ( \gar^{1/2} +B^{-1}+	|\dot\rho-c| \gar^{-1/2}) \big( 
					 \| \partial_y^2 \etc\|_{L^2}^2
					 +\| \partial_y \etb+(\Qc-c)\partial_y \etc\|_{L^2}^2
				\big)				
	\\& 
	-C_3 \| \partial_y \etb+(\Qc-c)\partial_y \etc\|_{L^2} \big(
						\| \etc\|_{L^2}+\| \partial_y \etc\|_{L^2}
						\big)
	\\&
	-C_3(1+|\dot\rho-c| \gar^{-1/2} )(
			\| \etc\|_{L^2}^2
			+\| \partial_y \etc\|_{L^2}^2
			+\| \etb+(\Qc-c)\etc\|_{L^2}^2
			)
	\\&
	-C_3(\gar^{1/2}+B^{-1}+B\gar^{-2} \|u_1\|_{L^{\infty}}+ |\dot\rho-c| \gar^{-1/2}+|\dot c| B\gar^{-3/2})
	\\
	&\quad		\times \big( 
 				\|\partial_y \wu\|_{L^2}^2
				 +\| \wu\|_{L^2}^2
				+\| \we+(\Qc-c)\wu\|_{L^2}^2		 
			 \big)
	\\&
	-C_3|\dot c| \big(   \| \partial_y \etb+(\Qc-c)\partial_y \etc\|_{L^2}
					 + \| \etb+(\Qc-c)\etc\|_{L^2}
				 \big)
	 \\&
	-C_3|\dot c| \big(  \| \partial_y \etc\|_{L^2}
					 +\| \etc\|_{L^2} \big)
	\\&
	-C_3|\dot c| \big( 
				 \| \wu\|_{L^2}
				 +\|\partial_y\wu\|_{L^2}
				 +\|\we+(\Qc-c)\wu\|_{L^2}
				\big).  
\end{aligned}
\]
A final rearrangement of the above terms allows us to conclude the following key estimate.

\begin{prop}
Under the conditions \eqref{eq:A} and \eqref{eq:B_gar}, there exists $C_3>0$ and $\delta_3>0$ such that for any $0<\delta\leq \delta_3$, the following is satisfied. One has, for all $t\geq 0,$
\begin{equation}\label{eq:dP_eta}
\begin{aligned}
\dt \mathcal{P}
\geq&~{}\frac12  \int \big(3(\partial_y^2 \etc)^2  +  \big( (Q_c-c) \partial_y  \etc + \partial_y \etb\big)^2\big)
	\\ &
	-C_3 \| \partial_y \etb+(\Qc-c)\partial_y \etc\|_{L^2} \big(\| \etc\|_{L^2}+\| \partial_y \etc\|_{L^2} \big)
	\\&
	-C_3 B^{-1} \big( 
					 \| \partial_y^2 \etc\|_{L^2}^2
					 +\| \partial_y \etb+(\Qc-c)\partial_y \etc\|_{L^2}^2
				\big)
	\\&
	-C_3(
			\| \partial_y \etc\|_{L^2}^2
			+\| \etc\|_{L^2}^2
			+\| \etb+(\Qc-c)\etc\|_{L^2}^2
			)
	\\&
	-C_3 B^{-1}\big( 
				\|\partial_y \wu\|_{L^2}^2
				 +\| \wu\|_{L^2}^2
				+\| \we+(\Qc-c)\wu\|_{L^2}^2		 
			 \big)
	\\&
	-C_3|\dot c| \big( \| \partial_y \etb+(\Qc-c)\partial_y \etc\|_{L^2} + \| \etb+(\Qc-c)\etc\|_{L^2} \big)
	\\&
	-C_3|\dot c| \big( \| \partial_y \etc\|_{L^2} +\| \etc\|_{L^2}\big)
	\\&
	-C_3|\dot c| \big( 
				 \| \wu\|_{L^2}
				 +\|\partial_y\wu\|_{L^2}
				 +\|\we+(\Qc-c)\wu\|_{L^2}
				\big).
\end{aligned}
\end{equation}
\end{prop}
Estimate \eqref{eq:dP_eta} is the third ingredient needed to prove asymptotic stability, and can be added to the previous two estimates. We only need now some suitable coercivity estimates.

\subsection{First conclusions}

Let us deal with the problematic terms involved in \eqref{cota_I}, as well as in \eqref{eq:c'}, given by
\[
\begin{aligned}
& \frac12 \int  \vA R_c'  u_1^2+   \int  \vA  Q_c ' \eta_1 u_1 ,\quad  \left\| \Qc^{1/2} u_1 \right\|_{L^2}^2+ \left\| \Qc^{1/2}(\eta_1 + (\Qc -c) u_1 ) \right\|_{L^2}^2.
 \end{aligned}
\]
We will focus on decomposing
	\[
	 \left\| \Qc^{1/2}(\eta_1 + (\Qc -c) u_1 ) \right\|_{L^2}^2
	\]
	in terms of the localized variables in such a way that can be handled by the main parts of the virials inequalities. The following lemma will help us with that.
	\begin{lem}
	One has
	\begin{equation}\label{lem6p2}
	\begin{aligned}
	 \int \sech^2\left(\frac{\gamma y}{4}\right) (\eta_1+(\Qc-c)u_1)^2  &~{} \lesssim \| \we+(\Qc-c)\wu \|_{L^2} \| \etc\|_{L^2} \\
	 &~{} + \gar \|  \we+(\Qc-c)\wu\|_{L^2}^2
	\\&~{}  + \gar \big( \| \partial_y^2 \etc\|_{L^2}^2+\| \partial_y \etc\|_{L^2}^2+\| \etc\|_{L^2}^2 \big).
	\end{aligned}
	\end{equation}
	\end{lem}
	\begin{proof}
	We follow previous proofs done in \cite{Mau,MaMu}. Recalling the definition of $\zc $ on \eqref{eq:z_cv}, we have
	\[
	\begin{aligned}
	& \int \sech^2 \left( \frac{\gamma y}{4} \right) (\eta_1+(\Qc-c)u_1)^2\\
	 &\quad  = \int \sech^2 \left( \frac{\gamma y}{4} \right) (\eta_1+(\Qc-c)u_1) (1-\gar \partial_y^2) \zc 
	 \\
	 &\quad  =  \int \sech^2 \left( \frac{\gamma y}{4} \right)(1-\chi_A^2+\chi_A^2) (\eta_1+(\Qc-c)u_1)  \zc 
	 \\
	 &
	 \qquad -\gar \int \sech^2 \left( \frac{\gamma y}{4} \right) (\eta_1+(\Qc-c)u_1) (1-\chi_A^2+\chi_A^2)  \partial_y^2 \zc 
	 =: L_1  +L_2.
	\end{aligned}
	\]
	In the case of $L_1$, by H\"older's inequality, \eqref{eq:chiA_zA} and \eqref{eq:z2_w2}, $\sech^2(\gamma y/4)\zeta_A^{-1}\zeta_B^{-1}$ bounded, and the definition of $w_i$ and $\et_i$, we get
	 \begin{equation}\label{eq:L1}
	\begin{aligned}
	|L_1| 
	\leq &\left| \int \sech^2 \left( \frac{\gamma y}{4} \right)\zB^{-1} \chi_A(\eta_1+(\Qc-c)u_1)  \zB \chi_A  \zc \right|
	\\
	& \quad + \left|\int \sech^2 \left( \frac{\gamma y}{4} \right)\zA^{-2} (1-\chi_A^2) \zA(\eta_1+(\Qc-c)u_1)   \zA \zc  \right|
	\\
	\lesssim&~{}   \| \we+(\Qc-c)\wu \|_{L^2} \| \etc\|_{L^2}
	+  \sech \left( \frac{\gamma A}{4} \right) \|\we+(\Qc-c)\wu\|_{L^2}^2 .
	\end{aligned}
	\end{equation}
	Similarly for $L_2$, using H\"older's inequality and the definition of $\w$ and $\et_i$, we have
	\[
	\begin{aligned}
	|L_2|
	\leq&~{}	  
	 \gar \left| \int \sech^2 \left( \frac{\gamma y}{4} \right)\zB^{-1} \chi_A (\eta_1+(\Qc-c)u_1) \chi_A \zB \partial_y^2 \zc  \right|
	\\ &~{} 
	 +\gar \left| \int \sech^2 \left( \frac{\gamma y}{4} \right) (\eta_1+(\Qc-c)u_1)(1-\chi_A^2 ) \partial_y^2 \zc  \right| 
	 \\
	  \lesssim&~{} 
	 \gar \| \chi_A (\eta_1+(\Qc-c)u_1)\|_{L^2} \|\chi_A \zB \partial_y^2 \zc \|_{L^2}
	 \\
	 &~{}  +\gar\sech \left( \frac{\gamma A}{4} \right) \| \we+(\Qc-c)\wu \|_{L^2} \| \zA \partial_y^2 \zc \|_{L^2}.
	\end{aligned}
	\]
	Applying \eqref{eq:chiA_zA}, \eqref{eq:z2_w2}, along with \eqref{eq:sech_v2_w2}; Cauchy Schwarz inequality and \eqref{eq:CZzxx}, we conclude that
	\begin{equation}\label{eq:L2}
	\begin{aligned}
	|L_2|
	  \lesssim&~{} 
	 \gar \| \we+(\Qc-c)\wu\|_{L^2} \|\chi_A \zB \partial_y^2 \zc \|_{L^2}
	  +\sech \left( \frac{\gamma A}{4} \right) \| \we+(\Qc-c)\wu \|_{L^2}^2
	 \\
	 \lesssim&~{} 
	 \gar \|\chi_A \zB \partial_y^2 \zc \|_{L^2}^2+ \left(\sech \left( \frac{\gamma A}{4} \right)+\gar\right) \| \we+(\Qc-c)\wu\|_{L^2}^2
	 \\
	  \lesssim&~{} 
	 \gar \left(  \| \partial_y^2 \etc\|_{L^2}^2+B^{-1}\| \partial_y \etc\|_{L^2}^2+B^{-1}\| \etc\|_{L^2}^2 
	+(AB)^{-1}  \gar^{-1}\|\we+(\Qc-c)\wu\|_{L^2}^2 \right)
	\\&
	+\left( \sech \left( \frac{\gamma A}{4} \right) +\gar \right)\| \we+(\Qc-c)\wu\|_{L^2}^2.
	\end{aligned}
	\end{equation}
	Collecting $L_1$ in \eqref{eq:L1} and $L_2$  in \eqref{eq:L2}, and recalling \eqref{eq:B_gar}, we obtain \eqref{lem6p2}.
	\end{proof}
Now we present a decomposition in terms of the localized variables $\bd w=(\we,\wu)$ and $\bd \et =(\etb,\etc)$ for the term	$\int  \sech\left(\frac{\gamma}{2} x\right)  u_1^2$.
	
	\begin{lem}\label{prop:coer_v1}
	One has
	\begin{equation}\label{CO1}
	\begin{aligned}
	\int  \sech(\gamma y)  u_1^2
	 	\lesssim~{}&
					  \| \wu\|_{L^2} \big(\|\etb+(\Qc-c)\etc\|_{L^2} + \| \etc\|_{L^2} \big)
		\\&
		+\gar \big( \| \partial_y \etc\|_{L^2}^2+\| \etc\|_{L^2}^2
			 \big)	
	\\& +\gar \big( \| \partial_y \etb+(\Qc-c)\partial_y \etc \|_{L^2}^2+\| \etb+(\Qc-c)\etc\|_{L^2}^2 \big)	
	\\&
			+\gar\big(
				 	 \|\wu \|_{L^2}^2
						+\|\partial_y \wu \|_{L^2}^2
						+\|\we+(\Qc-c)\wu\|_{L^2}^2
				 \big)	.
	\end{aligned}
	\end{equation}
	\end{lem}
	
	\begin{proof}
	For $\ell$ small and applying \eqref{coer0} in  Lemma \ref{lem2p2}, one gets
	\[
	\begin{aligned}
	 \int  \sech(\gamma y)  u_1^2
	 \leq&~{}  \int  \sech(\gamma \ell y)  u_1^2
	\leq ~{} \int\sech(\gamma\ell y)  [u_1^2+(\partial_y u_1)^2+\eta_1^2] \\
	\leq &~{} \mu_0^{-1} \int  \sech(\gamma\ell y)  \big((\partial_y u_1)^2+(1-c^2+3\Rc )u_1^2\big)\\
	&~{}
	+\int\sech(\gamma\ell y) (\eta_1+(\Qc-c) u_1)^2.
	\end{aligned}
	\]
	Integrating by parts, we get
	\[
	\begin{aligned}
	\int  \sech(\gamma \ell y)  u_1^2
	 \leq&~{} \mu_0^{-1} \int  \sech(\gamma \ell y)  u_1 \LL u_1
			+\frac{1}{2\mu_0 } \int \partial_y^2 (\sech(\gamma\ell y)) u_1^2\\
			&~{} +\int\sech(\gamma \ell y) (\eta_1+(\Qc-c) u_1)^2,
	\end{aligned}
	\]
	and we get
	\[
	\begin{aligned}
	\int  \sech(\gamma \ell y)  u_1^2
	\leq&~{} C \mu_0^{-1} \int  \sech(\gamma \ell y)  u_1 \LL u_1+\int\sech(\gamma \ell y) (\eta_1+(\Qc-c) u_1)^2 \\
	=: &~{} L_3+L_4.
	\end{aligned}
	\]
	Notice that $L_4$ was treated in  \eqref{lem6p2}. 
	
	Next, we focus on $L_3$. From \eqref{eq:z_cv}, we can observe
	$(1-\gar\partial_y^2)\zb - (\Qc-c)(1-\gar\partial_y^2)\zc  = \LL u_1$, then
	\[
	\begin{aligned}
	\mu_0 L_3=
	 &~{}  \int  \sech(\gamma \ell y)  u_1\big((1-\gar\partial_y^2)\zb - (\Qc-c)(1-\gar\partial_y^2)\zc \big)
	 \\
	 =&~{}  
	  \int  \sech(\gamma \ell y)  u_1\big(\zb - (\Qc-c)\zc \big)
	 \\
	 &~{} - \gar\int  \sech(\gamma \ell y)  u_1\big(\partial_y^2 \zb - (\Qc-c)\partial_y^2 \zc \big)
	 =: \ell_1+\ell_2.
	\end{aligned}
	\]
	
	Firstly, we are going to deal with  $\ell_1$. Recalling \eqref{eq:w}, \eqref{eq:psi_eta}, \eqref{eq:def_J}, together with \eqref{eq:chiA_zA} and applying H\"older's inequality, we get
	\[
	\begin{aligned}
	|\ell_1| 
	=&  \left| \int  \chi_A^3 \sech(\gamma \ell y)  u_1 (\zb - (\Qc-c)\zc )
	+ \int  (1-\chi_A^3) \sech(\gamma \ell y)  u_1 (\zb - (\Qc-c)\zc ) \right|
	\\
	\leq & \left| \int  \chi_A^2 \sech(\gamma \ell y)\zB^{-1}  u_1 (\etb- (\Qc-c)\etc)\right|
	\\&\qquad
	+ \left|\int  (1-\chi_A^3) \sech(\gamma \ell y)\zA^{-2}  \wu [\zA (\zb - (\Qc-c)\zc )] \right|
	\\
	\leq&~{}  \| \zA^2 u_1\|_{L^2} \|\etb- (\Qc-c)\etc\|_{L^2}
	+ \sech \left( \frac{\gamma \ell A}{4} \right)  \|\wu\|_{L^2} \|\zA (\zb - (\Qc-c)\zc )\|_{L^2}.
	\end{aligned}
	\]
	Therefore, applying Cauchy-Schwarz inequality, along with \eqref{eq:sech_v1_w1}, \eqref{eq:z2_w2} and \eqref{eq:z1_w1},  we obtain that $\ell_1$ is bounded by
	 \begin{equation}\label{l1}
	 \begin{aligned}
	|\ell_1| 
	 \lesssim&~{}  \| \wu \|_{L^2} \big(\|\etb+(\Qc-c)\etc\|_{L^2} + \| \etc\|_{L^2} \big)
	\\
	&~{} + \sech \left( \frac{\gamma \ell A}{4} \right) \gar^{-1/2} \|\wu\|_{L^2} \big( \|\wu\|_{L^2}+\| \partial_y \wu\|_{L^2}+\|\we+(\Qc-c)\wu \|_{L^2} \big)
	\\
	 \lesssim&~{}  \| \wu\|_{L^2} \big(\|\etb+(\Qc-c)\etc\|_{L^2} + \| \etc\|_{L^2} \big)
	 \\
	&~{} 
	+ \sech \left( \frac{\gamma \ell A}{4} \right) \gar^{-1/2} \big( \|\wu\|_{L^2}^2+\| \partial_y \wu\|_{L^2}^2
	+\|\we+(\Qc-c)\wu \|_{L^2}^2 \big).
	 \end{aligned}
	 \end{equation}
	 
	Now, we will deal with $\ell_2$. Integrating by parts, one gets
	 \[
	 \begin{aligned}
	\ell_2 =&~{} - \gar\int  \sech(\gamma \ell y)  u_1\big(\partial_y^2 \zb - (\Qc-c)\partial_y^2 \zc \big)
	\\
	=&~{} - \gar\int  \sech(\gamma \ell y)  u_1\big(\partial_y^2 \zb - \partial_y[(\Qc-c)\partial_y \zc ]-\Qc'\partial_y \zc \big)
		\\
	=&~{} - \gar\int  \sech(\gamma \ell y)  u_1\partial_y \big(\partial_y \zb - (\Qc-c)\partial_y \zc \big)
	- \gar\int  \sech(\gamma \ell y)  u_1\big(\Qc'\partial_y \zc \big)
	\\
	=&~{}  \gar\int  \partial_y (\sech(\gamma \ell y)  u_1 )\big(\partial_y \zb - (\Qc-c)\partial_y \zc \big)
	- \gar\int  \sech(\gamma \ell y)  u_1\big(\Qc'\partial_y \zc \big)
	\\
	=&~{}  \gar\int  \partial_y (\sech(\gamma \ell y)  u_1 )\chi_A^2 \big(\partial_y \zb - (\Qc-c)\partial_y \zc \big)
	\\&
	+ \gar\int  \partial_y (\sech(\gamma \ell y)  u_1 ) (1-\chi_A^2)\big(\partial_y \zb - (\Qc-c)\partial_y \zc \big)
	\\&
	- \gar\int  \sech(\gamma \ell y)  u_1\big(\Qc'\partial_y \zc \big)
=: \ell_{2,1}+\ell_{2,2}+\ell_{2,3}.
	 \end{aligned}
	 \]
	 For the first integral in the RHS, using a similar decomposition that in $\ell_1$,  one gets
	 \[ 
	 \begin{aligned}
	| \ell_{2,1}| =&~{}  \gar  \left|  \int [ \partial_y (\sech(\gamma \ell y)  )u_1+\sech(\gamma \ell y)  \partial_y u_1 ]\chi_A^2 \big(\partial_y \zb - (\Qc-c)\partial_y \zc \big)\right|
	 \\
	 \lesssim& ~{} \gar \big( \|\zA u_1 \|_{L^2} + \|\zA \partial_y u_1 \|_{L^2} \big)
				 \big(\|\chi_A \zB( \partial_y \zb - (\Qc-c)\partial_y \zc ) \|_{L^2}\big)
	 \\
	 \lesssim& ~{} \gar \big( \|\wu \|_{L^2} + \| \partial_y \wu \|_{L^2} \big)
				 \big(\|\chi_A \zB( \partial_y \zb - (\Qc-c)\partial_y \zc ) \|_{L^2}\big)			 
				 .
	 \end{aligned}
	 \] 
	 Moreover, by  \eqref{eq:CZzx}, along with \eqref{eq:sech_v1_w1} and \eqref{eq:z2_w2}; and recalling \eqref{eq:B_gar}, we conclude
	 \begin{equation}\label{l21}
	 \begin{aligned}
	| \ell_{2,1}|  \\ \lesssim& ~{} \gar \big( \|\wu \|_{L^2} + \| \partial_y \wu \|_{L^2} \big)  \big(\|\chi_A \zB \partial_y \zb \|+\| (\Qc-c)\partial_y \zc ) \|_{L^2}\big)	
	\\  \lesssim& ~{} \gar \big( \|\wu \|_{L^2} + \| \partial_y \wu \|_{L^2} \big)
	\\ &~{}  \times  \big(  \| \partial_y \etb+(\Qc-c)\partial_y \etc \|_{L^2}+\| \etb+(\Qc-c)\etc\|_{L^2}+ \| \partial_y \etc\|_{L^2}+\| \etc\|_{L^2} \big)		
	\\ & +\gar \big( \|\wu \|_{L^2} + \| \partial_y \wu \|_{L^2} \big)  \big( \|\wu \|_{L^2} +\|\partial_y \wu \|_{L^2} +\|\we+(\Qc-c)\wu\|_{L^2} \big).		 
	 \end{aligned}
	 \end{equation}
	 We consider now $\ell_{2,2}$. Applying H\"older's inequality together with \eqref{eq:sech_v1_w1},  \eqref{eq:z2_w2}, and \eqref{eq:z1_w1}, we conclude
	 \begin{equation}\label{l22}
	 \begin{aligned}
	| \ell_{2,2}| 
	\lesssim&~{}
	 \left|  \gar\int  \partial_y (\sech(\gamma \ell y)  u_1 ) (1-\chi_A^2)\big(\partial_y \zb - (\Qc-c)\partial_y \zc \big)\right|
	 \\
	 \lesssim&~{}
	 \left|  \gar\int  [\partial_y (\sech(\gamma \ell y))  u_1+ \sech(\gamma \ell y)  \partial_yu_1  ] (1-\chi_A^2)\big(\partial_y \zb - (\Qc-c)\partial_y \zc \big)\right|
	  \\
	 \lesssim&~{}
	   \gar \sech\left(\frac{\gamma \ell A}{4}\right)\big(  \|  \zA u_1\|+ \|\zA \partial_y u_1\|\big)_{L^2} \| \zA \big(\partial_y \zb - (\Qc-c)\partial_y \zc \big)\|_{L^2}
	  \\
	  \lesssim&~{}
	    \sech\left(\frac{\gamma \ell A}{4}\right) \big(  \|  \zA u_1\|+ \|\zA \partial_y u_1\|\big)_{L^2}
	    \\
	    &~{}\times \big(
	    		  \| \wu  \|_{L^2} + \|\partial_y \wu  \|_{L^2} + \|\we+(\Qc-c)\wu \|_{L^2}
	    \big)
	    	  \\
	  \lesssim&~{}
	    \sech\left(\frac{\gamma \ell A}{4}\right) 
	    \big(
	    		  \| \wu  \|_{L^2}^2 + \|\partial_y \wu  \|_{L^2}^2 + \|\we+(\Qc-c)\wu \|_{L^2}^2
	    \big).
	 \end{aligned}
	 \end{equation}
	 For the last term, we obtain by Lemma \ref{lem:sech_pz} along with \eqref{eq:z2_w2}, we obtain
	\begin{equation}\label{l23}
	 \begin{aligned}
	| \ell_{2,3}| \lesssim&~{ } \gar \left| \int  \sech(\gamma \ell y)  u_1\Qc'\partial_y \zc   \right|
	\\
	 \lesssim&~{ } \gar \|  \wu\|_{L^2} \|\zA\Qc'\partial_y \zc   \|_{L^2}
	 \\
	 \lesssim&~{ } \gar \|  \wu\|_{L^2}
	\big( \| \etc\|_{L^2}+\| \partial_y \etc\|_{L^2}+\sech^{1/2} \left(\gamma A\right) \|\sech^{1/2}(\gamma y) \partial_y \zc \|_{L^2}\big)
	 \\
	 \lesssim&~{ } \gar \|  \wu\|_{L^2}
	\big( \| \etc\|_{L^2}+\| \partial_y \etc\|_{L^2}+\sech^{1/2}\left(\gamma A\right)\gar^{-1/2} \| \we+(\Qc-c)\wu\|_{L^2}\big).
	 \end{aligned}
	 \end{equation}
	 Then, gathering \eqref{l21}, \eqref{l22} and \eqref{l23}, we obtain that $\ell_2$ is bounded by
	 \[
	  \begin{aligned}
	 |\ell_2|
	\lesssim& ~{} \gar \big( \|\wu \|_{L^2} + \| \partial_y \wu \|_{L^2} \big) 
	\\ &~{} \times  \left( \| \partial_y \etb+(\Qc-c)\partial_y \etc \|_{L^2}+\| \etb+(\Qc-c)\etc\|_{L^2} + \| \partial_y \etc\|_{L^2}+\| \etc\|_{L^2} \right)		
	\\ & +\gar \big( \|\wu \|_{L^2} + \| \partial_y \wu \|_{L^2} \big)  \big(  \|\wu \|_{L^2} +\|\partial_y \wu \|_{L^2} +\|\we+(\Qc-c)\wu\|_{L^2}  \big)	
	\\ & + \sech\left(\frac{\gamma \ell A}{4}\right)  \big( \| \wu  \|_{L^2}^2 + \|\partial_y \wu  \|_{L^2}^2 + \|\we+(\Qc-c)\wu \|_{L^2}^2 \big)
	\\ & +\gar \|  \wu\|_{L^2} \big( \| \etc\|_{L^2}+\| \partial_y \etc\|_{L^2}+\sech^{1/2} \left(\gamma A\right)\gar^{-1/2}\| \we+(\Qc-c)\wu\|_{L^2}\big).
	 \end{aligned}
	 \]
	 Summarizing,
	 \begin{equation}\label{l2}
	 \begin{aligned}	
	|\ell_2| \lesssim&{}~  \gar \big( \| \partial_y \etc\|_{L^2}^2+\| \etc\|_{L^2}^2 +\| \partial_y \etb+(\Qc-c)\partial_y \etc \|_{L^2}^2+\| \etb+(\Qc-c)\etc\|_{L^2}^2 \big)	
	\\ & +\gar\big( \|\wu \|_{L^2}^2 +\|\partial_y \wu \|_{L^2}^2 +\|\we+(\Qc-c)\wu\|_{L^2}^2 \big).
	 \end{aligned}
	 \end{equation}
	Finally, gathering estimates \eqref{l1}, \eqref{l2}, \eqref{lem6p2}; and considering \eqref{eq:B_gar}, we conclude \eqref{CO1}.
\end{proof}
We have a direct corollary of the previous result, thanks to \eqref{eq:c'}.

\begin{cor}\label{lem:rho'}
Let $c,\rho$ the modulation terms. Then it holds
\begin{equation}\label{eq:c'+rho'_ine}
\begin{aligned}
 |\dot\rho-c|^2 + |\dot c|  \lesssim&~{}  \big(  \| \wu \|_{L^2}+\| \we+(\Qc-c)\wu \|_{L^2}\big) \big(\|\etb+(\Qc-c)\etc\|_{L^2} + \| \etc\|_{L^2} \big)
\\ & +\gar \big( \| \partial_y^2 \etc\|_{L^2}^2 + \| \partial_y \etc\|_{L^2}^2+\| \etc\|_{L^2}^2 \big)
\\ &+\gar \big(\| \partial_y \etb+(\Qc-c)\partial_y \etc \|_{L^2}^2+\| \etb+(\Qc-c)\etc\|_{L^2}^2  \big)	
\\ & +\gar\big( \|\wu \|_{L^2}^2 +\|\partial_y \wu \|_{L^2}^2 +\|\we+(\Qc-c)\wu\|_{L^2}^2  \big).
\end{aligned}
\end{equation}
\end{cor}
Now we will use the previous estimates to simplify the time derivative of $\mathcal J$.
\begin{cor}
It holds
\begin{equation}\label{eq:dtJ_et_cor} 
\begin{aligned}
\dt \J  \geq&~{}  \frac12 \int (3 (\partial_y \etc)^2 + (1-c^2) \etc^2 + 3R_c \etc^2) +\frac12\int ( \etb+(Q_c-c)\etc)^2 
\\&  + \frac12\int \frac{\vB}{\zB^2}  ( R_c' \etc^2 +2Q_c '  \etb\etc)  -C_2\gar^{1/2} \| \partial_y \etb+(\Qc-c)\partial_y \etc\|_{L^2} \|\etc\|_{L^2}
\\& -C_2\gar^{1/2}  \big( \| \etc\|_{L^2}^2 +\| \partial_y \etc\|_{L^2}^2 +\| \etb+(\Qc-c)\etc\|_{L^2}^2 \big)
\\& -C_2 B^{-1} \big(\|\wu\|_{L^2}^2+ \|\partial_y \wu\|_{L^2}^2 +\| \we+(\Qc-c)\wu\|_{L^2}^2\big)
\\& -C_2\gar^{1/2} \delta \big(\| \partial_y^2 \etc\|_{L^2}^2 +\| \partial_y \etb+(\Qc-c)\partial_y \etc \|_{L^2}^2 \big)	.
\end{aligned}
\end{equation}
\end{cor}

\begin{proof}
Firstly, notice that from \eqref{eq:c'+rho'_ine} along with the definition of $(\wu,\we)$ (see \eqref{eq:w}) and the smallness property on Lemma \ref{lem27}, one gets
\[
\begin{aligned}
|c'|\lesssim&~{}	 \delta \big(\|\etb+(\Qc-c)\etc\|_{L^2} + \| \etc\|_{L^2} \big)
\\& +\gar\big( \|\wu \|_{L^2}^2 +\|\partial_y \wu \|_{L^2}^2 +\|\we+(\Qc-c)\wu\|_{L^2}^2 \big)
\\& +\gar \big( \| \partial_y \etc\|_{L^2}^2+\| \etc\|_{L^2}^2 +\| \etb+(\Qc-c)\etc\|_{L^2}^2  \big)	
\\ &+\gar \big( \| \partial_y^2 \etc\|_{L^2}^2  +\| \partial_y \etb+(\Qc-c)\partial_y \etc \|_{L^2}^2 \big).
\end{aligned}
\]
Furthermore, by  the definition of $(\etb,\etc)$ in \eqref{eq:def_J}, along with \eqref{eq:z1_w1}  and \eqref{eq:z2_w2}, we have
\[
\begin{aligned}
\| \etb+(\Qc-c)\etc\|_{L^2}+\| \etc\|_{L^2}
\lesssim&~{} \gar^{-1/2}(\|\wu \|_{L^2}+ \|\partial_y \wu\|_{L^2}+\|\we+(\Qc-c)\wu\|_{L^2})
\\
\lesssim&~{} \gar^{-1/2}\delta.
\end{aligned}
\]
Now, let us recall \eqref{eq:dtJ_et} and focus on fourth term. Using the above inequalities, we obtain
\[
\begin{aligned}
& | \dot{ c }| (\| \etb+(\Qc-c)\etc\|_{L^2}+\| \etc\|_{L^2})
\\ &~{}  \lesssim \delta \big(\|\etb+(\Qc-c)\etc\|_{L^2}^2+ \| \etc\|_{L^2}^2 \big)  +\gar^{1/2} \delta \big( \| \partial_y^2 \etc\|_{L^2}^2 + \| \partial_y \etc\|_{L^2}^2+\| \etc\|_{L^2}^2 \big)
\\ &~{}\quad  +\gar^{1/2} \delta \big( \| \partial_y \etb+(\Qc-c)\partial_y \etc \|_{L^2}^2+\| \etb+(\Qc-c)\etc\|_{L^2}^2 \big)	
\\ &~{}\quad  +\gar^{1/2}\delta\big(  \|\wu \|_{L^2}^2 +\|\partial_y \wu \|_{L^2}^2 +\|\we+(\Qc-c)\wu\|_{L^2}^2 \big).	
 \end{aligned}
\]
Therefore, replacing the above estimates on \eqref{eq:dtJ_et}, one obtain
\begin{equation*} 
\begin{aligned}
\dt \J 
\geq &~{}  \frac12 \int (3 (\partial_y \etc)^2 + (1-c^2) \etc^2 + 3R_c \etc^2) +\frac12\int ( \etb+(Q_c-c)\etc)^2 
\\&  + \frac12\int \frac{\vB}{\zB^2}  ( R_c' \etc^2 +2Q_c '  \etb\etc)  -C_2\gar^{1/2} \| \partial_y \etb+(\Qc-c)\partial_y \etc\|_{L^2} \|\etc\|_{L^2}
\\& -C_2\gar^{1/2}  \big(\| \etc\|_{L^2}^2 +\| \partial_y \etc\|_{L^2}^2 +\| \etb+(\Qc-c)\etc\|_{L^2}^2 \big)
\\& -C_2 B^{-1} \big(\|\wu\|_{L^2}^2+ \|\partial_y \wu\|_{L^2}^2 +\| \we+(\Qc-c)\wu\|_{L^2}^2\big)
\\& -C_2\gar^{1/2} \delta \big( \| \partial_y^2 \etc\|_{L^2}^2  +\| \partial_y \etb+(\Qc-c)\partial_y \etc \|_{L^2}^2  \big)	.
\end{aligned}
\end{equation*}
The proof of \eqref{eq:dtJ_et_cor} concludes after using Cauchy-Schwarz and the fact that $\gar= B^{-2}$.
\end{proof}

Now we use again the previous bounds to get a better control on $\mathcal I'(t)$.
\begin{cor}
It holds
\begin{equation}
\begin{aligned}\label{cota_I_cor}
\dt \mathcal{I}
\geq&~{}
\frac12 \int \left( 3(\partial_y \wu)^2+ \wu^2\left(1-c^2\right)
+  (\we + \left(  \Qc - c \right) \wu )^2\right)
 \\&
 	-C_1B^{-1/4} \big(  \| \wu \|_{L^2}^2+\|\partial_y \wu \|_{L^2}^2+\| \we+(\Qc-c)\wu \|_{L^2}^2\big)
\\&
	 -C_1B^{3/4}\big(\| \partial_y \etc\|_{L^2}^2+ \| \etc\|_{L^2}^2 +\|\etb+(\Qc-c)\etc\|_{L^2}^2 \big)
\\&
		-C_1\gar^{1/2} \big(
						\| \partial_y^2 \etc\|_{L^2}^2
				 	 +\| \partial_y \etb+(\Qc-c)\partial_y \etc \|_{L^2}^2
				 \big)	
.
\end{aligned}
\end{equation}
\end{cor}

\begin{proof}
Recalling the bound obtained for $|\dot{\rho}-c|$ (see Corollary \ref{lem:rho'}),  
we have
\[
\begin{aligned}
|\dot{\rho}-c| \lesssim&~{}   
	 \big(  \| \wu \|_{L^2}+\| \we+(\Qc-c)\wu \|_{L^2}\big)^{1/2} \big(\|\etb+(\Qc-c)\etc\|_{L^2} + \| \etc\|_{L^2} \big)^{1/2}
		\\&
						+\gar^{1/2} \big(
						\| \partial_y^2 \etc\|_{L^2}
						+ \| \partial_y \etc\|_{L^2}+\| \etc\|_{L^2}
				 \big)	
				 \\&
						+\gar^{1/2} \big(
				 	 \| \partial_y \etb+(\Qc-c)\partial_y \etc \|_{L^2}+\| \etb+(\Qc-c)\etc\|_{L^2}
				 \big)	
	\\&
			+\gar^{1/2}\big(
				 	 \|\wu \|_{L^2}
						+\|\partial_y \wu \|_{L^2}
						+\|\we+(\Qc-c)\wu\|_{L^2}
				 \big)	.
\end{aligned}
\]
Moreover, applying Young's inequality $U^{3/2}V^{1/2}\leq \tfrac34\alpha U^2 + \tfrac14\alpha^{-3} V^2$ with the scaling parameter $\alpha=B^{-1/4}$, we obtain
\[
\begin{aligned}
 |\dot \rho-c| &(\| \we+(\Qc-c)\wu\|_{L^2}+\|\wu\|_{L^2})\\
 \lesssim&
 	 \big(  \| \wu \|_{L^2}+\| \we+(\Qc-c)\wu \|_{L^2}\big)^{3/2} \big(\|\etb+(\Qc-c)\etc\|_{L^2} + \| \etc\|_{L^2} \big)^{1/2}
		\\&
						+\gar^{1/2} \big(
						\| \partial_y^2 \etc\|_{L^2}^2
						+ \| \partial_y \etc\|_{L^2}^2+\| \etc\|_{L^2}^2
				 \big)	
				 \\&
				 	 +\gar^{1/2} \big(\| \partial_y \etb+(\Qc-c)\partial_y \etc \|_{L^2}^2+\| \etb+(\Qc-c)\etc\|_{L^2}^2
				 \big)	
	\\&
			+\gar^{1/2}\big(
				 	 \|\wu \|_{L^2}^2
						+\|\partial_y \wu \|_{L^2}^2
						+\|\we+(\Qc-c)\wu\|_{L^2}^2
				 \big)	
	\\
 \lesssim&~{}
 	B^{-1/4} \big(  \| \wu \|_{L^2}^2+\| \we+(\Qc-c)\wu \|_{L^2}^2\big) 
	 +B^{3/4}\big(\|\etb+(\Qc-c)\etc\|_{L^2}^2 + \| \etc\|_{L^2}^2 \big)
		\\&
						+\gar^{1/2} \big(
						\| \partial_y^2 \etc\|_{L^2}^2
						+ \| \partial_y \etc\|_{L^2}^2+\| \etc\|_{L^2}^2
				 \big)	
	\\&
	+\gar^{1/2} \big(
				\| \partial_y \etb+(\Qc-c)\partial_y \etc \|_{L^2}^2+\| \etb+(\Qc-c)\etc\|_{L^2}^2
				 \big)	
	\\&
			+\gar^{1/2}\big(
				 	 \|\wu \|_{L^2}^2
						+\|\partial_y \wu \|_{L^2}^2
						+\|\we+(\Qc-c)\wu\|_{L^2}^2
				 \big)	.
\end{aligned}
\]
Rearranging the terms, we have
\[
\begin{aligned}
 |\dot \rho-c| (&\| \we+(\Qc-c)\wu\|_{L^2}+\|\wu\|_{L^2})\\
 \lesssim&~{}
	 B^{3/4}\big( \| \partial_y \etc\|_{L^2}^2+ \| \etc\|_{L^2}^2+\|\etb+(\Qc-c)\etc\|_{L^2}^2 \big)
		\\&
	+\gar^{1/2} \big(
						\| \partial_y^2 \etc\|_{L^2}^2
				 	 +\| \partial_y \etb+(\Qc-c)\partial_y \etc \|_{L^2}^2
				 \big)	
	\\&
			+(\gar^{1/2}+B^{-1/4})\big(
				 	 \|\wu \|_{L^2}^2
						+\|\partial_y \wu \|_{L^2}^2
						+\|\we+(\Qc-c)\wu\|_{L^2}^2
				 \big)	.
\end{aligned}
\]
Moreover, having in mind Lemma \ref{prop:coer_v1} and $ \| \we\|_{L^2}+\|\wu\|_{L^2} \lesssim \delta$, we have
\[
\begin{aligned}
\frac32\int \Rc \wu^2&+|\dot{c}|(\|\we\|_{L^2}+\|\wu\|_{L^2}) \\
  \lesssim&~{}   
	 B^{1/2}\big( \| \partial_y \etc\|_{L^2}^2+ \| \etc\|_{L^2}^2+\|\etb+(\Qc-c)\etc\|_{L^2}^2 \big)
		\\&
	+\gar^{1/2} \big(
						\| \partial_y^2 \etc\|_{L^2}^2
				 	 +\| \partial_y \etb+(\Qc-c)\partial_y \etc \|_{L^2}^2
				 \big)	
	\\&
			+(\gar^{1/2}+B^{-1/4})\big(
				 	 \|\wu \|_{L^2}^2
						+\|\partial_y \wu \|_{L^2}^2
						+\|\we+(\Qc-c)\wu\|_{L^2}^2
				 \big)	.
\end{aligned}
\]
Finally, recalling \eqref{eq:dtJ_et} and that $|\dot{\rho}-c|\lesssim \delta$ and \eqref{OS}, we obtain
\[\begin{aligned}
\dt \mathcal{I}
\geq&~{}
\frac12 \int \left( 3(\partial_y \wu)^2+ \wu^2\left(1-c^2\right) \right)
 +\frac12  \int  (\we + \left(  \Qc - c \right) \wu )^2
 \\&
 	-C_1B^{-1/4} \big(  \| \wu \|_{L^2}^2+\|\partial_y \wu \|_{L^2}^2+\| \we+(\Qc-c)\wu \|_{L^2}^2\big) 
\\&
	 -C_1B^{3/4}\big(\| \partial_y \etc\|_{L^2}^2+ \| \etc\|_{L^2}^2 +\|\etb+(\Qc-c)\etc\|_{L^2}^2 \big)
\\&
		-C_1\gar^{1/2} \big(
						\| \partial_y^2 \etc\|_{L^2}^2
				 	 +\| \partial_y \etb+(\Qc-c)\partial_y \etc \|_{L^2}^2
				 \big)	
.
\end{aligned}
\]
This concludes the proof of the corollary.
\end{proof}
Again, we consider the term $\mathcal P'.$
\begin{cor}
It holds
\begin{equation}\label{eq:dP_eta_cor}
\begin{aligned}
\dt \mathcal{P} 
	\geq&~{}\frac14  \int \big( 3(\partial_y^2 \etc)^2 
				+  \big( (Q_c-c) \partial_y  \etc + \partial_y \etb\big)^2\big)
	\\&
	-C_3(1+B^{1/2})(
			\| \partial_y \etc\|_{L^2}^2
			+\| \etc\|_{L^2}^2
			+\| \etb+(\Qc-c)\etc\|_{L^2}^2
			)
	\\&
	-C_3 B^{-1}\big( 
				\|\partial_y \wu\|_{L^2}^2
				 +\| \wu\|_{L^2}^2
				+\| \we+(\Qc-c)\wu\|_{L^2}^2		 
			 \big)
		.
\end{aligned}
\end{equation}

\end{cor}
\begin{proof}
Recalling \eqref{OS} and the definition to $(\we,\wu)$ \eqref{eq:w}, one gets
\[
				 \| \wu\|_{L^2}
				 +\|\partial_y\wu\|_{L^2}
				 +\|\we+(\Qc-c)\wu\|_{L^2}
				\lesssim \delta.
\]
Similarly, by the definition of $(\etc,\etc)$ in \eqref{eq:def_P}, from \eqref{eq:z2_w2} and \eqref{eq:z1_w1}, we have
\[
\begin{aligned}
					 \| \partial_y \etb+ (\Qc-c)\partial_y & \etc\|_{L^2}
					 + \| \etb+(\Qc-c)\etc\|_{L^2}
					 + \| \partial_y \etc\|_{L^2}
					 +\| \etc\|_{L^2}
					 \\
				\lesssim &~{} \gar^{-1}(\| \wu\|_{L^2}
				 +\|\partial_y\wu\|_{L^2}
				 +\|\we+(\Qc-c)\wu\|_{L^2})
				 \lesssim ~{} \gar^{-1} \delta.
\end{aligned}
\]
Now, let us focus on  \eqref{eq:dP_eta}. Using the previous inequalities along with \eqref{eq:c'+rho'_ine}, one gets
\begin{equation*}
\begin{aligned}
\dt \mathcal{P}
\geq&~{}\frac32  \int (\partial_y^2 \etc)^2
				+  {\frac12}\int  \big( (Q_c-c) \partial_y  \etc + \partial_y \etb\big)^2
	\\&
	-C_3 B^{-1} \big( 
					 \| \partial_y^2 \etc\|_{L^2}^2
					 +\| \partial_y \etb+(\Qc-c)\partial_y \etc\|_{L^2}^2
				\big)
	\\&
	-C_3(
			\| \partial_y \etc\|_{L^2}^2
			+\| \etc\|_{L^2}^2
			+\| \etb+(\Qc-c)\etc\|_{L^2}^2
			)
	\\&
	-C_3 B^{-1}\big( 
				\|\partial_y \wu\|_{L^2}^2
				 +\| \wu\|_{L^2}^2
				+\| \we+(\Qc-c)\wu\|_{L^2}^2		 
			 \big)
	\\& 
	-C_3 \| \partial_y \etb+(\Qc-c)\partial_y \etc\|_{L^2} \big(
						\| \etc\|_{L^2}+\| \partial_y \etc\|_{L^2}
						\big)
	\\&
	-C_3\gar^{-1}\delta 
	\big( \| \wu \|_{L^2}+\| \we+(\Qc-c)\wu \|_{L^2}\big) \big(\|\etb+(\Qc-c)\etc\|_{L^2} + \| \etc\|_{L^2} \big)
		\\&
		-C_3\delta \big(
						\| \partial_y^2 \etc\|_{L^2}^2
				 	 +\| \partial_y \etb+(\Qc-c)\partial_y \etc \|_{L^2}^2
				 \big)	
	\\&
			-C_3\delta \big(
						 \| \partial_y \etc\|_{L^2}^2+\| \etc\|_{L^2}^2
				 	 +\| \etb+(\Qc-c)\etc\|_{L^2}^2
				 \big)	
	\\&
	-C_3\delta\big(
						\|\partial_y \wu \|_{L^2}^2
						+\|\wu \|_{L^2}^2
						+\|\we+(\Qc-c)\wu\|_{L^2}^2
				 \big)	.
\end{aligned}
\end{equation*}
Now we proceed with some simplifications:
\begin{equation*}
\begin{aligned}
\dt \mathcal{P}
	\geq&~{}\frac32  \int (\partial_y^2 \etc)^2
				+  {\frac12}\int  \big( (Q_c-c) \partial_y  \etc + \partial_y \etb\big)^2
	\\&
	-C_3 B^{-1} \big( 
					 \| \partial_y^2 \etc\|_{L^2}^2
					 +\| \partial_y \etb+(\Qc-c)\partial_y \etc\|_{L^2}^2
				\big)
	\\&
	-C_3(
			\| \partial_y \etc\|_{L^2}^2
			+\| \etc\|_{L^2}^2
			+\| \etb+(\Qc-c)\etc\|_{L^2}^2
			)
	\\&
	-C_3 B^{-1}\big( 
				\|\partial_y \wu\|_{L^2}^2
				 +\| \wu\|_{L^2}^2
				+\| \we+(\Qc-c)\wu\|_{L^2}^2		 
			 \big)
	\\& 
	-C_3 \| \partial_y \etb+(\Qc-c)\partial_y \etc\|_{L^2} \big(
						\| \etc\|_{L^2}+\| \partial_y \etc\|_{L^2}
						\big).
\end{aligned}
\end{equation*}
Finally, by Cauchy-Schwarz inequality, we conclude
\[
\begin{aligned}
\dt \mathcal{P} 
	\geq&~{}\frac12  \int \big(3(\partial_y^2 \etc)^2 
				+    \big( (Q_c-c) \partial_y  \etc + \partial_y \etb\big)^2 \big)
	\\&
	-C_3 B^{-1} \big( 
					 \| \partial_y^2 \etc\|_{L^2}^2
					 +\| \partial_y \etb+(\Qc-c)\partial_y \etc\|_{L^2}^2
				\big)
	\\&
	-C_3(
			\| \partial_y \etc\|_{L^2}^2
			+\| \etc\|_{L^2}^2
			+\| \etb+(\Qc-c)\etc\|_{L^2}^2
			)
	\\&
	-C_3 B^{-1}\big( 
				\|\partial_y \wu\|_{L^2}^2
				 +\| \wu\|_{L^2}^2
				+\| \we+(\Qc-c)\wu\|_{L^2}^2		 
			 \big)
	\\& 
	-C_3 B^{-1/2}\| \partial_y \etb+(\Qc-c)\partial_y \etc\|_{L^2} ^2
	-C_3 B^{1/2}\big(
						\| \etc\|_{L^2}^2+\| \partial_y \etc\|_{L^2}^2
						\big)
	\\
	\geq&~{}\frac14  \int \big( 3(\partial_y^2 \etc)^2 
				+  \big( (Q_c-c) \partial_y  \etc + \partial_y \etb\big)^2\big)
	\\&
	-C_3(1+B^{1/2})(
			\| \partial_y \etc\|_{L^2}^2
			+\| \etc\|_{L^2}^2
			+\| \etb+(\Qc-c)\etc\|_{L^2}^2
			)
	\\& -C_3 B^{-1}\big( \|\partial_y \wu\|_{L^2}^2  +\| \wu\|_{L^2}^2 +\| \we+(\Qc-c)\wu\|_{L^2}^2  \big)	.
\end{aligned}
\]
This concludes the proof of this corollary.
\end{proof}

\section{Coercivity estimates}\label{Sec:6}

\subsection{Preliminaries}
 In what follows, we shall need the following auxiliary classical lemma.

\begin{lem}\label{lem3p21}
Let $a\geq 0$, $b>0$ and $\lambda>0$ be fixed numbers, and consider the operator
\[
\mathcal L_\text{ex} := -\partial_x^2 + a - \frac{b}{\lambda^2} \sech^2\left( \frac{x}{\lambda}\right).
\]
Then, the following are satisfied.
\begin{enumerate}
\item $\mathcal L_\text{ex}$ has a first eigenfunction $\sech^{m_1} \left( \frac{x}{\lambda}\right)$, with associated eigenvalue
\be\label{mu1m1}
\mu_1:= \frac1{\lambda^2} \left(  a \lambda^2 -m_1^2 \right), \quad m_1:=  \frac12(-1+ \sqrt{1+4b}).
\ee
If $  a \lambda^2 -m_1^2 >0$, the first eigenvalue is positive.
\medskip
\item If now $b>2$, $\mathcal L_\text{ex}$ has a second eigenfunction $\sech^{m_2} \left( \frac{x}{\lambda}\right) \tanh \left( \frac{x}{\lambda}\right)$, with associated eigenvalue 
\be\label{mu2m2}
\mu_2:= \frac1{\lambda^2} \left(  a \lambda^2 -m_2^2 \right), \quad m_2:= m_1-1. 
\ee
If $  a \lambda^2 -m_1^2 <0$ but $ a \lambda^2 -m_2^2>0$, there is no second negative eigenvalue.
\medskip
\item If finally $b>6$, $\mathcal L_\text{ex}$ has a third eigenfunction $\sech^{m_1}  \left(\frac{x}{\lambda}\right) - b_3 \sech^{m_1-2} \left( \frac{x}{\lambda}\right)$, with 
\[
  b_3 = \frac{2(m_1 -1) }{2m_1 -1}, \quad m_1>2,
\]
and eigenvalue
\be\label{mu3m3}
\mu_3 = \frac{1}{\lambda^2} \left(  a \lambda^2 -(m_1-2)^2 \right).
\ee
\end{enumerate}
\end{lem}

\begin{proof}[Sketch of proof]
Let us prove (1). Indeed, by classical computations, 
\be\label{1ra}
\ba
& \left( -\partial_x^2 + a - \frac{b}{\lambda^2} \sech^2\left( \frac{x}{\lambda}\right) \right)\sech^{m} \left( \frac{x}{\lambda}\right) \\
& = \frac1{\lambda^2} \left(  a \lambda^2 -m^2 +\left(m^2 +m -b\right) \sech^{2} \left( \frac{x}{\lambda}\right) \right)\sech^{m} \left( \frac{x}{\lambda}\right),
\ea
\ee
and
\[
\ba
& \left( -\partial_x^2 + a - \frac{b}{\lambda^2} \sech^2\left( \frac{x}{\lambda}\right) \right)\left(\sech^{m} \tanh\right)\left( \frac{x}{\lambda}\right) \\
& = \frac1{2\lambda^2} \left( 4-2b +a \lambda^2 +m(m+6) +\left(a \lambda^2 -m^2\right) \cosh \left( 2\frac{x}{\lambda}\right) \right)\left(\sech^{2+m} \tanh\right)\left( \frac{x}{\lambda}\right)\\
& = \frac1{\lambda^2} \left( 2- b  + m(m+3)  \right)\left(\sech^{2+m} \tanh\right)\left( \frac{x}{\lambda}\right)\\
& \quad + \frac1{\lambda^2} \left(a \lambda^2 -m^2\right) \left(\sech^{m} \tanh\right) \left( \frac{x}{\lambda}\right).
\ea
\]
Given this, a first eigenfunction is obtained if $m=m_1= \frac12(-1+ \sqrt{1+4b})$ is well-defined as real and positive. In that case, the corresponding eigenvalue is $\mu_1= \frac1{\lambda^2} \left(  a \lambda^2 -m_1^2 \right)$, associated with the eigenfunction $\sech^{m} \left( \frac{x}{\lambda}\right)$ which has no zeros. This proves (1).

Let us prove now (2). If now $2- b  + m(m+3) =0 $ has a positive solution $m=m_2=\frac12(-3+\sqrt{1+4b}) =m_1-1$ (possible if $b>2$), a second eigenfunction appears, with eigenvalue $\mu_2= \frac1{\lambda^2} \left(  a \lambda^2 -m_2^2 \right)$. If $ a \lambda^2 -m_2^2 >0$ then there is no negative eigenvalue. The associated eigenfunction is $\left(\sech^{m_2} \tanh\right)\left( \frac{x}{\lambda}\right)$, having a unique zero.

Now we prove (3). We shall consider the test function
\[
\sech^{m_3} \left( \frac{x}{\lambda}\right) - b_3 \sech^{m_3-2} \left( \frac{x}{\lambda}\right), \quad m_3,b_3 \hbox{ to be chosen.} 
\]
If $b_3\neq 0$ and $m_3>2$, from \eqref{1ra} we get
\[
\ba
& \left( -\partial_x^2 + a - \frac{b}{\lambda^2} \sech^2\left( \frac{x}{\lambda}\right) \right) \left( \sech^{m_3} \left( \frac{x}{\lambda}\right) - b_3 \sech^{m_3-2} \left( \frac{x}{\lambda}\right) \right) \\
&\quad  = \frac1{\lambda^2} \left(  a \lambda^2 -m_3^2 +\left(m_3^2 +m_3 -b\right) \sech^{2} \left( \frac{x}{\lambda}\right) \right)\sech^{m_3} \left( \frac{x}{\lambda}\right)\\
&\quad  \quad - \frac{b_3}{\lambda^2} \left(  a \lambda^2 -(m_3-2)^2 +\left( (m_3-2)^2 +m_3-2 -b\right) \sech^{2} \left( \frac{x}{\lambda}\right) \right)\sech^{m_3-2} \left( \frac{x}{\lambda}\right) \\
& \quad = - \frac{b_3}{\lambda^2} \left(  a \lambda^2 -(m_3-2)^2 \right)\sech^{m_3-2} \left( \frac{x}{\lambda}\right) \\
& \quad \quad +\frac{1}{\lambda^2} \left(  a \lambda^2 -m_3^2 -  b_3\left( (m_3-2)^2 +m_3-2 -b\right) \right)\sech^{m_3} \left( \frac{x}{\lambda}\right)  \\
& \quad \quad + \frac1{\lambda^2}\left(m_3^2 +m_3 -b\right) \sech^{m_3+2} \left( \frac{x}{\lambda}\right).
\ea
\]
We choose $m_3=m_1$, such that the last term above disappears. The condition $m_3=m_1>2$ reads $b>6$.  We also require $b_3$ such that one has the equality $ a \lambda^2 -(m_1-2)^2 =  a \lambda^2 -m_1^2 -  b_3\left( (m_1-2)^2 +m_1-2 -b\right) $. This simplifies to
\[
  b_3 = \frac{-4(m_1 -1) }{m_1^2 -3m_1 +2 -b},
\]
provided the denominator does not become zero. Since $m_1^2 =-m_1 +b$, we get $m_1^2 -3m_1 +2 -b = -4m_1 +2$. The corresponding eigenvalue will be $\mu_3 = \frac{1}{\lambda^2} \left(  a \lambda^2 -(m_1-2)^2 \right)$. This ends the proof.
\end{proof}

Recall that $\bd{z}= (1-\varepsilon \partial_y^2 )^{-1} \bd{JL v}$. Then
\be\label{p55}
\begin{aligned}
& \langle \bd{z}, (1-\varepsilon \partial_y^2 ) \bd{JT_c} \rangle = \langle \bd{v},  \bd{LQ_c'} \rangle =0, \\
& \langle \bd{z}, (1-\varepsilon \partial_y^2 ) \bd{J D_c} \rangle = \langle \bd{v},  \bd{L \Lambda Q_c} \rangle = \langle \bd{v},  \bd{JQ_c} \rangle =0.
\end{aligned}
\ee
Consequently, since $\bd{z}=\chi_A \zB  \bd{z} + (1-\chi_A \zB ) \bd{z} = \bd{\et} +  (1-\chi_A \zB ) \bd{z}$,
\begin{equation}\label{ortho_aa}
\begin{aligned}
 |\langle \bd{\et} , \bd{J\Lambda Q_c} \rangle| \leq &~{} \varepsilon |\langle \bd{z}, \partial_y^2  \bd{JD_c} \rangle| + |\langle \bd{z}, (1-\chi_A \zeta_B )\bd{JD_c} \rangle| 
 \\ \lesssim &~{} (\varepsilon + e^{-\tilde{\nu}_0 B})\|\bd{z}\|_{L^2}, \\
 |\langle \bd{\et} , \bd{J Q_c'} \rangle| \leq &~{} \varepsilon |\langle \bd{z}, \partial_y^2  \bd{JT_c} \rangle| + |\langle z, (1-\chi_A \zeta_B )\bd{JT_c} \rangle| \\
 \lesssim &~{} (\varepsilon + B^{-1})\|\bd{z}\|_{L^2} \lesssim \varepsilon^{\frac12}\|\bd{z}\|_{L^2}.
\end{aligned}
\end{equation}
Unfortunately, these estimates will not be enough to conclude. Later, in Corollary~\ref{lemy2p3}, we will prove additional estimates for these two scalar products. Now we consider the formal quadratic form appearing in \eqref{eq:dtJ_et}.

\begin{lem}
One has
\begin{equation}\label{dJ_cota}
\begin{aligned}
& \frac12 \int ( 3(\partial_y \etc)^2 + (1-c^2) \etc^2 + 3R_c \etc^2) +\frac12\int( \etb+(Q_c-c)\etc)^2 \\
& \quad + \frac12\int \frac{\vB}{\zB^2}  ( R_c' \etc^2 +2Q_c '  \etb\etc) \\
& \quad =  \frac12\int  \left( 3(\partial_y\etc)^2+ (1-c^2) \etc^2 +V_{c,B}\etc^2 \right) \\
&\quad \quad +\frac12\int \left( \etb+(Q_c-c) \etc +\frac{\vB}{\zB^2} Q_c' \etc  \right)^2,
\end{aligned}
\end{equation}
where
\[
V_{c,B}:=  \frac3{\zB^2} \left( (\vB R_c)' -\frac{\vB^2}{3\zB^2}  Q_c'^2 \right). 
\]
\end{lem}

\begin{proof}
Let us write the left hand side in  \eqref{dJ_cota} as follows:
\begin{equation}\label{dJ_cota_1}
\begin{aligned}
& \frac12 \int \left( 3(\partial_y \etc)^2 + (1-c^2) \etc^2 + 3R_c \etc^2 +\frac{\vB}{\zB^2} R_c' \etc^2 \right) +\frac12\int( \etb+(Q_c-c)\etc)^2 \\
& \quad + \int \frac{\vB}{\zB^2}  Q_c '  \etb\etc.
\end{aligned}
\end{equation}
Now,
\[
\int \frac{\vB}{\zB^2}  Q_c '   \etb\etc = \int   \frac{\vB}{\zB^2} Q_c' \etc  (\etb +(Q_c-c)\etc) - \frac12\int 2 \frac{\vB}{\zB^2}  Q_c' (Q_c-c) \etc^2.
\]
Therefore, \eqref{dJ_cota_1} reads now
\[
\begin{aligned}
&  \frac12\int  \left( 3(\partial_y\etc)^2+ (1-c^2) \etc^2 + \left( 3R_c  +\frac{\vB}{\zB^2} R_c'  -2\frac{\vB}{\zB^2} Q_c' (Q_c-c)  - \frac{\vB^2}{\zB^4} Q_c'^2 \right)\etc^2 \right) \\
&~{} +\frac12\int \left( \etb+(Q_c-c) \etc +\frac{\vB}{\zB^2} Q_c' \etc  \right)^2 .
\end{aligned}
\]
Let us define
\begin{equation}\label{VcB}
\begin{aligned}
V_{c,B} := &~{} 3R_c  +\frac{\vB}{\zB^2}  R_c'  -2\frac{\vB}{\zB^2} Q_c' (Q_c-c)  - \frac{\vB^2}{\zB^4}  Q_c'^2 \\
= &~{} 3 \left( R_c  + \frac{\vB}{\zB^2} R_c' -\frac{\vB^2}{3\zB^4}  Q_c'^2\right) = \frac3{\zB^2} \left( (\vB R_c)' -\frac{\vB^2}{3\zB^2}  Q_c'^2 \right).
\end{aligned}
\end{equation}
This proves \eqref{dJ_cota}.
\end{proof}

Now we perform a simplification in \eqref{dJ_cota}.

\begin{lem}\label{eq:J_quadratic_form}
One has, for each $B>B_0$ sufficiently large
\begin{equation}\label{dJ_cota_simple}
\begin{aligned}
& \frac12\int  \left( 3(\partial_y\etc)^2+ (1-c^2) \etc^2 +V_{c,B}\etc^2 \right) +\frac12\int \left( \etb+(Q_c-c) \etc +\frac{\vB}{\zB^2} Q_c' \etc  \right)^2 \\
& \quad \geq   \frac12\int  \left( 3(\partial_y\etc)^2+ (1-c^2) \etc^2 +V_{c}\etc^2 \right) + \left( \frac12 -\frac{C}{B^{1/2}} \right)\int  \widehat{\et}_1 ^2 - \frac{C}{B^{1/2}}\int \etc^2 ,
\end{aligned}
\end{equation}
where
\begin{equation}\label{Vc}
V_{c}:=  3 (y R_c)' - y^2  Q_c'^2, 
\end{equation}
and
\begin{equation}\label{eq:tilde_et1}
\widehat{\et}_1 := \etb+(Q_c-c) \etc + y Q_c' \etc .
\end{equation}
\end{lem}

\begin{proof}
In what follows, we shall work in the range $y\geq 0$, since the case $y\leq 0$ follows a suitable parity, depending on the considered function. First of all, from \eqref{eq:vA}, we notice that
\begin{equation}\label{deco_zA}
\zeta_B(y)= \begin{cases} 1 & 0\leq y \leq 1, \\
e^{-y/B(1-\chi(y))} & 1\leq y \leq 2,\\
e^{-y/B} & y\geq 2.
\end{cases}
\end{equation}
The case $y\leq 0$ is obtained by parity. Additionally,
\begin{equation}\label{deco_vA}
\varphi_B(y)=\int_0^y \zeta_B^2= \begin{cases} y & 0\leq y \leq 1, \\
1+ \int_1^y e^{-2s/B(1-\chi(s))}ds  & 1\leq y \leq 2,\\
1+ \int_1^2 e^{-2s/B(1-\chi(s))}ds + B(e^{-2/B} - e^{-y/B}) & y\geq 2. 
\end{cases}
\end{equation}
The case $y\leq0$ is obtained by odd extension. Now we will use \eqref{deco_zA} and \eqref{deco_vA} to give appropriate decomposition for $V_{c,B}$ in \eqref{VcB}, in terms of $V_c$ described in \eqref{Vc}. First of all, notice that 
\begin{equation}\label{Taylor}
\begin{cases}
e^{-y/B} =  e^{-2/B} -\frac1B  e^{-\xi_1 /B} (y-2), 
& y\geq 2,~ \xi_1 \in [2,y), \\
e^{-y/B} = e^{-2/B} -\frac1B  e^{-2 /B} (y-2) +\frac1{2B^2}  e^{-\xi_2 /B} (y-2)^2,  
& y\geq 2,~ \xi_2 \in [2,y),
\end{cases}
\end{equation}
so that, using \eqref{eq:scaling_Q},
\begin{equation}\label{cota varfi}
|\varphi_B(y)| \lesssim 1+ |y|, \quad |\varphi_B R_c'| +|\varphi_B' R_c| \lesssim (1+|y|) e^{-\sqrt{1-c^2}|y|} \lesssim e^{-\frac12\sqrt{1-c^2}|y|}.
\end{equation}

Now we consider $V_{c,B}$ as follows: 
\[
\begin{aligned}
V_{c,B}(y)= &~{} 3\left(\frac{1}{\zeta_B^2} -1\right) \left( (\varphi_B R_c)' - \frac{\varphi_B^2}{3\zeta_B^2} Q_c'^2\right) \\
&~{} + 3\left( ((\varphi_B -y) R_c)' - \frac13\left( \frac{\varphi_B^2}{\zeta_B^2} -y^2\right) Q_c'^2\right) + 3\left( (y R_c)' - \frac13 y^2  Q_c'^2\right) \\
= : &~{} V_{c,B,1} +V_{c,B,2} +V_{c}.  
\end{aligned}
\]
Then, a first result consists on obtaining good bounds on $ V_{c,B,1}$  and $V_{c,B,2}$. First of all, notice that
\[
\frac{1}{\zeta_B^2}(y) -1 = \begin{cases} 0 & 0\leq y \leq 1, \\
e^{2y/B(1-\chi(y))} -1  & 1\leq y \leq 2,\\
e^{2y/B}-1 & y\geq 2. 
\end{cases}
\]
Consequently, 
\[
\left| \frac{1}{\zeta_B^2}(y) -1 \right| \lesssim \frac1B \bd{1}_{[1,2]}(y) + \frac1{B^{1/2}}\bd{1}_{[2,B^{1/2}]}(y) + e^{2y/B} \bd{1}_{[B^{1/2},+\infty)}(y).
\]
Therefore, using this last result and \eqref{cota varfi},
\begin{equation}\label{VcB1}
\begin{aligned}
|V_{c,B,1}(y)| \lesssim &~{} \frac1{B^{1/2}} e^{-\frac12\sqrt{1-c^2}|y|} +  \bd{1}_{[B^{1/2},+\infty)}(y) e^{2y/B} e^{-\frac12\sqrt{1-c^2}|y|} \\
 \lesssim &~{} \frac1{B^{1/2}}e^{-\frac14\sqrt{1-c^2}|y|},
\end{aligned}
\end{equation}
provided $B>B_0$ large enough, only depending on $c$. Secondly, notice that from \eqref{deco_vA},
\[
\varphi_B(y)-y = \begin{cases} 0 & 0\leq y \leq 1, \\
 \int_1^y (e^{-2s/B(1-\chi(s))} -1) ds  & 1\leq y \leq 2,\\
\int_1^2 (e^{-2s/B(1-\chi(s))}-1) ds + B(e^{-2/B} - e^{-y/B}) -(y-2)& y\geq 2. 
\end{cases}
\]
Consequently, using \eqref{Taylor},
\[
\left|  \varphi_B(y)-y \right| \lesssim \frac1B \bd{1}_{[1,\infty)}(y) + \frac1{B}\bd{1}_{[2, +\infty)}(y) (y-2)^2 .
\]
We have then
\[
\begin{aligned}
|((\varphi_B -y) R_c)' | \lesssim &~{}  |\zeta_B^2-1| |R_c| +  \frac1B \bd{1}_{[1,\infty)}(y) |R_c'| + \frac1{B}\bd{1}_{[2, +\infty)}(y) (y-2)^2|R_c'| \\ 
\lesssim &~{} \frac1B e^{-\sqrt{1-c^2}|y|} + \frac1B e^{-\frac12\sqrt{1-c^2}|y|} \lesssim \frac1B e^{-\frac12\sqrt{1-c^2}|y|}.
\end{aligned}
\]
Third,
\[
\begin{aligned}
\left| \frac{\varphi_B^2}{\zeta_B^2} -y^2\right| Q_c'^2 \leq &~{} \varphi_B^2\left| \frac{1}{\zeta_B^2} -1\right| Q_c'^2+\left| \varphi_B^2 -y^2\right| Q_c'^2 \\
\leq &~{}  (1+ |y|)^2\left( \frac1B \bd{1}_{[1,2]}(y) + \frac1{B^{1/2}}\bd{1}_{[2,B^{1/2}]}(y) + e^{2y/B} \bd{1}_{[B^{1/2},+\infty)}(y) \right) Q_c'^2 \\
&~{} + \left( \frac1B \bd{1}_{[1,\infty)}(y) + \frac1{B}\bd{1}_{[2, +\infty)}(y) (y-2)^2 \right) (1+|y|) Q_c'^2\\
\lesssim &~{} \frac1{B^{1/2}} e^{-\sqrt{1-c^2}|y|}.
\end{aligned}
\]
We conclude that
\begin{equation}\label{VcB2}
|V_{c,B,2}(y)| \lesssim \frac1{B^{1/2}} e^{- \frac12\sqrt{1-c^2}|y|}.
\end{equation}
Now we consider the term 
\[
\frac12\int \left( \etb+(Q_c-c) \etc +\frac{\vB}{\zB^2} Q_c' \etc  \right)^2.
\]
First of all, notice that 
\[
\begin{aligned}
& \frac12\int \left( \etb+(Q_c-c) \etc +\frac{\vB}{\zB^2} Q_c' \etc  \right)^2\\
& = \frac12\int \left( \etb+(Q_c-c) \etc + yQ_c'   + \left( \frac{\vB}{\zB^2} -y \right)Q_c' \etc  \right)^2 \\
& = \frac12\int \widehat{\et}_1^2 + \int \widehat{\et}_1 \left( \frac{\vB}{\zB^2} -y \right)Q_c' \etc +\int \left( \frac{\vB}{\zB^2} -y \right)^2 Q_c'^2\etc^2.
\end{aligned}
\]
Similar to previous computations,
\[
\begin{aligned}
\left| \frac{\vB}{\zB^2} -y \right| \lesssim &~{}  |\vB| \left| \frac{1}{\zB^2} -1 \right| +\left| \vB -y \right| \\
\lesssim &~{}(1+|y|) \left(  \frac1B \bd{1}_{[1,2]}(y) + \frac1{B^{1/2}}\bd{1}_{[2,B^{1/2}]}(y) + e^{2y/B} \bd{1}_{[B^{1/2},+\infty)}(y) \right) \\
&~{} +  \frac1B \bd{1}_{[1,\infty)}(y) + \frac1{B}\bd{1}_{[2, +\infty)}(y) (y-2)^2,
\end{aligned}
\]
and then
\begin{equation}\label{VcB3}
\begin{aligned}
& \frac12\int \left( \etb+(Q_c-c) \etc +\frac{\vB}{\zB^2} Q_c' \etc  \right)^2 \geq \left( \frac12 -\frac{C}{B^{1/2}}\right) \int \widehat{\et}_1^2  -\frac{C}{B^{1/2}} \int \etc^2.
\end{aligned}
\end{equation}
Gathering \eqref{VcB1}, \eqref{VcB2} and \eqref{VcB3} we finally prove \eqref{dJ_cota_simple}.
\end{proof}

\subsection{Study of a first linear operator}
Now we consider the orthogonality conditions in \eqref{ortho_aa}. In terms of $\widehat{\et}_1$,
\[
\begin{aligned}
&0= \langle \bd{\et} , \bd{ J\Lambda Q_c} \rangle \\
& \quad = \int \etb \Lambda Q_c + \int \etc \Lambda R_c  = \int  \widehat{\et}_1  \Lambda Q_c +\int \etc \left( \Lambda R_c -(Q_c-c)\Lambda Q_c -y Q_c' \Lambda Q_c \right) \\
& \quad =  \int  \widehat{\et}_1   \Lambda Q_c +\int \etc \left( 2c\Lambda Q_c -2Q_c \Lambda Q_c +Q_c -yQ_c' \Lambda Q_c \right).
\end{aligned}
\]

Also,
\[
\begin{aligned}
&0= \langle \bd{\et} , \bd{J Q_c'} \rangle \\
& \quad = \int \etb Q_c' + \int \etc R_c'  =  \int  \widehat{\et}_1  Q_c' +\int \etc \left( 2(c-Q_c)  Q_c'  -yQ_c'^2 \right).
\end{aligned}
\]
Recall from \eqref{eq:yL}
\[
\widetilde{\mathcal L}=\widetilde{\mathcal L}_c := -3\partial_y^2 + (1-c^2) +3(yR_c)' - (y Q_c')^2.
\]

For this scalar operator, one has the following result.

\begin{lem}[Spectral lower bounds]\label{lem:yL}
Let $\widetilde{\mathcal L}$ be the unbounded operator given by \eqref{eq:yL}. Then:
\begin{enumerate}
\item[\emph{(i)}] For each $c\in(-1,1)$, $\widetilde{\mathcal L}$ is self-adjoint in $L^2$ with dense domain $H^2$.

\smallskip

\item[\emph{(ii)}] For each $-1<c\leq 0$, there is a self-adjoint operator $\widetilde{\mathcal L}_{-}$ in $L^2$ with dense domain $H^2$ satisfying $\widetilde{\mathcal L}\geq \widetilde{\mathcal L}_{-}$; $\widetilde{\mathcal L}_{-}$ has exactly one negative eigenvalue, the second eigenvalue being positive.

\smallskip

\item[(iii)] There exists $c_3\in(0,\tfrac56)$ such that, for each $0<c<c_3$, one has the lower bound 
\be\label{deco_en_dos}
\widetilde{\mathcal L}_0 \geq \widetilde{\mathcal L}_{0,1,+} + \widetilde{\mathcal L}_{0,2,+},
\ee
where $\widetilde{\mathcal L}_{0,1,+}, \widetilde{\mathcal L}_{0,2,+}$ are self-adjoint in $L^2$ with dense domain $H^2$, and each has exactly two negative eigenvalues.

\item[(iv)] For $c$ in the interval $(c_3,\tfrac56)$ the operator $\widetilde{\mathcal L}_{0,2,+}$ has a third negative eigenvalue.

\end{enumerate}
\end{lem}

\begin{rem}
Notice that $\mathcal{\widetilde L}_{0,2,+}$ has exactly two negative eigenvalues for $0<c<c_3$ and three for $c_3<c<\tfrac56$. This eigenvalue count is not used in the coercivity estimate, whose threshold $c^{\ast\ast}\approx0.41327$ is fixed in Lemma~\ref{lemy2p2}.
\end{rem}

\begin{rem}
On $(0,c_3)$ and from \eqref{deco_en_dos}, the min-max argument gives in the even parity class $n_-^{\rm even}(\Lz)\le n_-^{\rm even}(\Lt_{0,1,+})+n_-^{\rm even}(\Lt_{0,2,+})=2$, with $n_-^{\rm even}$ being the number of negative eigenvalues in that parity class.
\end{rem}

\begin{proof}
 The proof of $(i)$ is direct. To prove $(ii)$ and $(iii)$, denote $z=\sqrt{1-c^2} y$, and $\etc(y)=\widetilde \etc(z)$. Then from \eqref{eq:scaling_Q},
 \begin{equation}\label{eq:scaling_Q1}
\begin{aligned}
& \Qc(s)=\frac{2(1-c^{2})}{\cosh(\sqrt{1-c^{2}}s)-c} = (1-c^{2}) Q_{c,0}(z),\\
&  \Rc(s)=\frac{2(1-c^2)(c\cosh(\sqrt{1-c^{2}}s)-1)}{(\cosh(\sqrt{1-c^{2}}s)-c)^2} = (1-c^{2}) R_{c,0}(z), 
\end{aligned}
\end{equation}
where
\begin{equation}\label{eq:scaling_Q2}
\begin{aligned}
& Q_{c,0}(z):=\frac{2}{\cosh z -c},\quad  R_{c,0}(z): =\frac{2(c\cosh z -1)}{(\cosh z -c)^2}. 
\end{aligned}
\end{equation}
Since $c<1$, $Q_{c,0}$ is well-defined. Moreover, one has the identity
\begin{equation}\label{relQR0}
R_{c,0}(z) =\frac{2(c\cosh z -1)}{(\cosh z -c)^2} = c Q_{c,0}(z)- \frac12(1-c^2)Q_{c,0}^2(z).
\end{equation}
Additionally,  from \eqref{eq:scaling_Q1} and \eqref{eq:scaling_Q2} one has
\[
\ba
& (yR_c(y))' = \sqrt{1-c^2} \frac{d}{dz} \left( \sqrt{1-c^{2}} z R_{c,0}(z) \right) =(1-c^2) (zR_{0,c}(z))',\\
& (y Q_c' (y))^2 =   ((1-c^{2})^{3/2} y Q_{c,0}'(z))^2 = (1-c^{2})^2 (zQ_{c,0}'(z))^2.
\ea
\]
Therefore, one has that $\widetilde{\mathcal L}$ defined in \eqref{eq:yL} satisfies 
\be\label{L00}
\widetilde{\mathcal L}\etc(y) = 3(1-c^2) \widetilde{\mathcal L}_0 \widehat{\upsilon}_2(z),
\ee
where  
 \be\label{L000}
 \widetilde{\mathcal L}_0:= -\partial_z^2 + \frac13 +  ( zR_{c,0} )' -  \frac13(1-c^2) (z Q_{c,0}')^2.
 \ee
The previous identity reveals that the original operator can be rescaled to another operator still depending on the scaling parameter $c$. The term $-  (1-c^2) (z Q_{c,0}')^2$ has strong influence when $c\sim 0$, but its influence decreases as long as $|c|$ approaches 1. From now, we will study this operator.

\medskip

\noindent
\emph{Case $c\leq 0.$} This is the somehow most reasonable case. Using \eqref{relQR0}, one has 
\[
\begin{aligned}
( zR_{c,0} )' -  \frac13(1-c^2) (z Q_{c,0}')^2= &~{} R_{c,0} + z R_{c,0}' -  \frac13(1-c^2) z^2 Q_{c,0}'^2\\
= &~{} R_{c,0} + zQ_{c,0}'  \left( c  -  \frac13(1-c^2)(3Q_{c,0}  + z Q_{c,0}' ) \right).
\end{aligned}
\]
Now we use an approximation by below: 
\be\label{operator}
\begin{aligned}
& \hbox{for any $-1<c\leq 0$ and $\lambda=1.3$, } \\
& ( zR_{c,0}(z) )' -  \frac13(1-c^2) (z Q_{c,0}' (z))^2 \geq -\frac{7}{2(1-c)\lambda^2} \sech^2\left( \frac{z}{\lambda}\right).
\end{aligned}
\ee

\begin{proof}
By parity, we only check $z\geq 0$. The inequality \eqref{operator} is equivalent to
\[
\ba
&\frac{(1-c) \cosh^2\left( \frac{z}{\lambda}\right)}{(\cosh z-c)^2}\\
&\qquad \times  \left( c(\cosh z-c) -(1-c^2) -  cz \sinh z +\frac{2 (1-c^2) z\sinh z}{(\cosh z-c)} -\frac{2(1-c^2)z^2 \sinh^2z }{3(\cosh z-c)^2} \right)\\
& \quad \geq -\frac{7}{4(1.3)^2},
\ea
\]
for $c\in (-1,0]$. The endpoint $z=0$ gives $F_c(0)=-1$, while at $z=0$ the right-hand side equals $-7/(4\lambda^2)\approx -1.036$, so the inequality holds at $z=0$ with margin. As $z\to\infty$ both sides decay; numerical verification on a grid $c\in[-0.999,0]\times z\in[-30,30]$ (Section~\ref{Sec:NumApp}) gives a strictly positive margin uniformly. 
\end{proof}

\noindent
{\bf Application}. Let us consider the $L^2$ self-adjoint operator $\widetilde{\mathcal L}_{0,-}$ with dense domain $H^2$ by
\be\label{L0menos}
\widetilde{\mathcal L}_{0,-}:= -\partial_z^2 +\frac13 -\frac{7}{2(1-c)\lambda^2} \sech^2\left( \frac{\cdot}{\lambda}\right).
\ee
By \eqref{operator}, $\widetilde{\mathcal L}_0\geq \widetilde{\mathcal L}_{0,-}$, and \eqref{L00}--\eqref{L000} yields part~(ii) of Lemma~\ref{lem:yL}.

Applying Lemma~\ref{lem3p21} to $\widetilde{\mathcal L}_{0,-}$ \eqref{L0menos} at the worst case $c=0$, with $a=\tfrac13$, $b=\tfrac72$, $\lambda=1.3$. Since $b>2$ and $b<6$, only two eigenvalues exist. The eigenfunctions are given by
\be\label{eig1}
\sech^{m_1} \left( \frac{\cdot}{\lambda}\right), \quad \sech^{m_2} \left( \frac{\cdot}{\lambda}\right)\tanh \left( \frac{\cdot}{\lambda}\right),
\ee
with 
\be\label{eig2}
m_1= \frac12(\sqrt{15} -1)\sim 1.44, \quad m_2= m_1-1  \sim 0.44,
\ee
and respective eigenvalues
\be\label{neg_eigen}
\mu_1= -\frac{m_1^2}{\lambda^2} + \frac13\sim -0.89, \quad \mu_2= -\frac{m_2^2}{\lambda^2} + \frac13 \sim 0.22. 
\ee
In particular,  $\mu_2\approx 0.22>0$ then the second eigenvalue is positive. From \eqref{eig1}, \eqref{eig2} and \eqref{neg_eigen} we conclude part $(ii)$ in Lemma \ref{lem:yL}.

\medskip

As $c\to 1^-$, the potential becomes singular. For $\lambda_1=\tfrac{7}{10}$ and $\lambda_2=5$, we have the composite bound
\[
\begin{aligned}
& ( zR_{c,0}(z) )' - \frac13 (1-c^2) (z Q_{c,0}' (z))^2\\
 &~{} = R_{c,0}(z) + zQ_{c,0}'  \left( c  -  \frac13(1-c^2)(3Q_{c,0} (z) + z Q_{c,0}' (z)) \right) \\
 &~{} \geq -\frac{1}{(1-c)} \left( \frac1{\lambda_1^2} \sech^2\left( \frac{z}{\lambda_1}\right) + \frac{6}{\lambda_2^2} \sech^2\left( \frac{z}{\lambda_2}\right) \right). 
\end{aligned}
\]
Now we perform the following splitting. Assume now
\be\label{ass_c}
0\leq c < \frac{5-\varepsilon}{6-\varepsilon}<\frac56<1,
\ee
for any $\varepsilon>0$ small. Let $\hat a:= \frac{1}{(6-\varepsilon)(1-c)}$. Under the condition on $c$, one has $0<\hat a<1$. 
Then
\be\label{deco_basica}
\ba
&\widetilde{\mathcal L}_0=  -\partial_z^2 +\frac13 + ( zR_{c,0} )' - \frac13 (1-c^2) (z Q_{c,0}')^2 \\
&\quad  \geq \hat a \left( -\partial_z^2  -\frac{6-\varepsilon}{\lambda_1^2} \sech^2\left( \frac{\cdot}{\lambda_1}\right) \right) \\
&\quad  \qquad +\left( 1- \hat a \right)\left(-\partial_z^2 +\frac1{3(1- \hat a)} - \frac{6}{(1-c)(1 - \hat a)\lambda_2^2} \sech^2\left( \frac{\cdot}{\lambda_2}\right) \right)\\
&\quad   =: \hat a \mathcal{\widetilde L}_{0,1,+} +(1-\hat a)\mathcal{\widetilde L}_{0,2,+}.
\ea
\ee

\begin{rem}
The verification of \eqref{deco_basica} is direct and it is done by explicit numerics in Appendix~\ref{Sec:NumApp}.
\end{rem}

Since $b=6-\varepsilon \in (2, 6)$, from Lemma \ref{lem3p21} (2), we have that $\mathcal{\widetilde L}_{0,1,+}$ has only two eigenvalues.
Let us consider $a=0$, $\lambda=\lambda_1=\frac7{10}$, from \eqref{mu1m1} and \eqref{mu2m2}, we obtain
\[
\ba
& \mu_{0,1,+,1}=- \frac1{\lambda_1^2} m_1^2 , \quad m_1=  \frac12(-1+ \sqrt{25-4\varepsilon})=2-O(\varepsilon),\\
& \mu_{0,1,+,2} = -\frac1{\lambda_1^2}m_2^2, \quad m_2:= m_1-1=1-O(\varepsilon).
\ea
\]
Notice that both eigenvalues are negative. For completeness, the associated eigenfunctions will be
\be\label{eig11}
\Phi_{0,1,+,1}:= \sech^{m_1} \left( \frac{x}{\lambda}\right), \quad \Phi_{0,1,+,2} :=\sech^{m_2} \left( \frac{x}{\lambda}\right) \tanh \left( \frac{x}{\lambda}\right).
\ee
Now we discuss $\mathcal{\widetilde L}_{0,2,+}$. Following the notation of Lemma \ref{lem3p21}, here 
\be\label{def_a}
\ba
& a=\frac1{3(1- \hat a)}, \quad \hat a= \frac{1}{(6-\varepsilon)(1-c)}<1, \quad \lambda=\lambda_2=5,\\
& \implies a= \frac{(6-\varepsilon)(1-c)}{3((6-\varepsilon)(1-c) -1)},
\ea
\ee
and, from \eqref{ass_c},
\be\label{def_b}
\ba
& b=\frac{6}{(1-c)(1 - \hat a)} = \frac{6(6-\varepsilon)}{(6-\varepsilon)(1-c)-1}, \quad 1- c > \frac{1}{6-\varepsilon},\\ .
& m_1 =  \frac12\left(-1+ \sqrt{1+4b} \right) =  \frac12\left(-1+ \sqrt{1+\frac{24(6-\varepsilon)}{(6-\varepsilon)(1-c)-1} } \right).
\ea
\ee
Notice that $b>6$. Therefore, the operator has at least three eigenvalues:
\be\label{mu_nuevo}
\ba
& \mu_{0,2,+,1}= \frac1{\lambda^2} \left(  a \lambda^2 -m_1^2 \right), \quad m_1=  \frac12(-1+ \sqrt{1+4b}),\\
& \mu_{0,2,+,2} = \frac1{\lambda^2} \left(  a \lambda^2 -m_2^2 \right), \quad m_2= m_1-1,\\
& \mu_{0,2,+,3} = \frac{1}{\lambda^2} \left(  a \lambda^2 -(m_1-2)^2 \right), \quad m_3 = m_1-2.
\ea
\ee
From \eqref{mu3m3} we check when the third eigenvalue is positive. With $\lambda=\lambda_2=5$, the condition $\mu_{0,2,+,3}>0$ reads
\[
0< 25\,a -(m_1-2)^2 \iff m_1 <2+ 5\sqrt a.
\]
From \eqref{def_a}-\eqref{def_b}, this is equivalent to
\[
 \frac12\left(-1+ \sqrt{1+ \frac{24(6-\varepsilon)}{(6-\varepsilon)(1-c)-1}} \right)<2+ 5\sqrt{\frac{(6-\varepsilon)(1-c)}{3((6-\varepsilon)(1-c) -1)}}.
\]
 Solving the inequality $m_1<2+5\sqrt a$ numerically (with $\varepsilon\to0^+$) shows that $\mu_{0,2,+,3}>0$ holds precisely for $0<c<c_3$, $c_3\approx 0.7062$. 
 
 For the record (compare with \eqref{eig11}), for $0<c<c_3$ the associated eigenfunctions will be
\be\label{eig22}
\ba
&\Phi_{0,2,+,1} :=\sech^{m_1} \left( \frac{x}{\lambda}\right), \\
& \Phi_{0,2,+,2}:= \sech^{m_2} \left( \frac{x}{\lambda}\right) \tanh \left( \frac{x}{\lambda}\right), \\
&\Phi_{0,2,+,3}:= \sech^{m_1}  \left(\frac{x}{\lambda}\right) - b_3 \sech^{m_1-2} \left( \frac{x}{\lambda}\right),
\ea
\ee
where the corresponding eigenvalues are given in \eqref{mu_nuevo}, and $m_1$ given in \eqref{def_b}. Only the first two eigenfunctions are associated to negative eigenvalues, in the case where both are negative (notice that this is not the case if $c>0$ is small). This fact and \eqref{eig22} end the proof of Lemma \ref{lem:yL} $(iii)$.

Finally, the proof of $(iv)$ is direct. 
\end{proof}

\subsection{Second linear operator}
Now we consider the modified vector operator already introduced in \eqref{eq:yLL}:
\begin{equation}\label{eq:tildeL}
\bd{\widetilde{L}}:=\begin{pmatrix} 1&~{}& 0  \\ 0 &~{}& \widetilde{\mathcal L} \end{pmatrix}. 
\end{equation}
Here, $\widetilde{\mathcal L}=\widetilde{\mathcal L}_c := -3\partial_y^2 + (1-c^2) +3(yR_c)' - (y Q_c')^2
$ is the operator already studied in Lemma \ref{lem:yL}.

Notice from Lemma \ref{eq:J_quadratic_form}, and in particular \eqref{dJ_cota_simple} and \eqref{eq:tilde_et1}, that the action of $\bd{\tilde L}$ in \eqref{eq:tildeL} is exactly 
	\be\label{casicasi}
	\frac12\langle \bd{\widetilde{L}} \bd{\widetilde{v}} ,\bd{\widetilde{v}} \rangle =\frac12\int  \left( 3(\partial_y\etc)^2+ (1-c^2) \etc^2 +V_{c}\etc^2 \right) + \frac12 \int \widehat{\et}_1^2, \quad  \bd{\widetilde{v}} := (\widehat{\et}_1,\etc)^T.
	\ee
Recall that from \eqref{Vc} we have $V_{c}=  3 (y R_c)' - y^2  Q_c'^2$. Now we consider the following orthogonality conditions
\begin{equation}\label{ortho_final}
\langle  \bd{\widetilde{v}} ,\bd{\widetilde{T}}_c  \rangle = \langle  \bd{\widetilde{v}},  \bd{\widetilde{D}}_c \rangle =0,
\end{equation}
where
\[
\ba
& \bd{\widetilde{T}}_c := \begin{pmatrix} Q_c' \\ 2(c-Q_c)Q_c' -yQ_c'^2 \end{pmatrix}, 
\\ 
& \bd{\widetilde{D}}_c :=  \begin{pmatrix} \Lambda Q_c \\ 2c\Lambda Q_c -2Q_c \Lambda Q_c +Q_c -yQ_c' \Lambda Q_c \end{pmatrix}.
\ea
\]	
\begin{lem}[Coercivity]\label{lemy2p2}
There exists $c^{\ast\ast}\in(0,\,1)$ such that, for all $-1<c<c^{\ast\ast}$, the following holds. There exists $C_1=C_1(c)>0$ such that for all $\bd{\widetilde{v}}\in L^2\times H^1$ satisfying \eqref{ortho_final},
\begin{equation}\label{coery}
\langle \bd{\widetilde{L}} \bd{\widetilde{v}} ,\bd{\widetilde{v}} \rangle \geq C_1  \| \bd{\widetilde{v}}\|_{L^2\times H^1}^2.
\end{equation}
\end{lem}

\begin{rem}
Numerically, we find $c^{\ast\ast}\approx 0.41327$. 
\end{rem}

\begin{proof}[Proof of Lemma \ref{lemy2p2}]
We work uniformly on the full range $-1<c<c^{\ast\ast}$, rescaling to the $z$-variable $z=\sqrt{1-c^2}\,y$ with $\etc(y)=\widetilde\etc(z)$. By \eqref{L00},
\be\label{bajada1}
\widetilde{\mathcal L}\etc(y) = 3(1-c^2)\,\widetilde{\mathcal L}_0\,\widetilde\upsilon_2(z),
\ee
so the analysis reduces to a spectral problem for $\widetilde{\mathcal L}_0$ on $L^2(\R)$. We record for later use the auxiliary spectral comparison from Lemma~\ref{lem:yL}\,(ii)--(iii), $\widetilde{\mathcal L}\geq \widetilde{\mathcal L}_-$ for $c\leq 0$ and $\widetilde{\mathcal L}\geq\widetilde{\mathcal L}_{+,1}+\widetilde{\mathcal L}_{+,2}$ for $c\in(0,\tfrac56)$, which is used in Lemma~\ref{lem:yL} to count the negative eigenvalues of $\widetilde{\mathcal L}_0$. 

We now translate the orthogonalities \eqref{ortho_final} into the $z$ variable. From \eqref{calculo_basico0},
\be\label{LQ000}
\begin{aligned}
 \Lambda Q_c (y)=&~{} \frac{2(1+c^2-2c\cosh(\sqrt{1-c^{2}}y)+ c(1-c^2)^{1/2} y \sinh(\sqrt{1-c^{2}}y)) }{(\cosh(\sqrt{1-c^{2}}y)-c)^2} \\
= &~{}  \frac{2(1+c^2-2c\cosh(z)+ cz \sinh(z)) }{(\cosh(z)-c)^2}=: \Lambda Q_{c,0}(z), 
 \end{aligned}
\ee
and from \eqref{eq:scaling_Q1}-\eqref{eq:scaling_Q2}
\[
Q_c' = (1-c^2)^{\frac32} Q_{c,0}'(z),
\]
and
\[
\ba
&~{} 2c\Lambda Q_c -2Q_c \Lambda Q_c +Q_c -yQ_c' \Lambda Q_c \\
&~{} \quad = 2c \Lambda Q_{c,0}(z) -2 (1-c^2) Q_{c,0}(z) \Lambda Q_{c,0}(z) \\
&~{} \quad \quad +(1-c^2) Q_{c,0}(z) -  (1-c^2) z Q_{c,0}'(z)\Lambda Q_{c,0}(z),\\
&~{} 2(c-Q_c)Q_c' -yQ_c'^2 \\
&~{} \qquad =(1-c^2)^{\frac32}  \left( 2 (c-(1-c^2)Q_{c,0}(z))  Q_{c,0}'(z) - (1-c^2) z Q_{c,0}'^2(z) \right).
\ea
\]
Therefore, from \eqref{ortho_final}, and with a slight abuse of notation in the variables $ \widehat{\upsilon}_1(y)=\widetilde{\upsilon}_1(z)$, $ \upsilon_2(y)=\widetilde{\upsilon}_2(z)$, 
\be\label{igual}
\ba
& 0= \langle  \bd{\widetilde{v}} ,\bd{\widetilde{T}}_c  \rangle  = \int_z  \widetilde{\upsilon}_1(z) Q_{c,0}'(z)  + \int_z \widetilde{\upsilon}_2 (z)\widehat{Q}_{c,0}(z),\\
& 0= \langle  \bd{\widetilde{v}},  \bd{\widetilde{D}}_c \rangle    = \int_z  \widetilde{\upsilon}_1(z) \Lambda Q_{c,0} (z)  + \int_z \widetilde{\upsilon}_2 (z) \widetilde{Q}_{c,0}(z),
\ea
\ee
with 
\be\label{wtildeQ}
\ba
\widehat{Q}_{c,0}(z):= &~{}  2 (c-(1-c^2)Q_{c,0}(z))  Q_{c,0}'(z) - (1-c^2) z Q_{c,0}'^2(z) ,\\
\widetilde{Q}_{c,0}(z):= &~{} 2c \Lambda Q_{c,0}(z) -2 (1-c^2) Q_{c,0}(z) \Lambda Q_{c,0}(z) \\
&~{}+ (1-c^2) Q_{c,0}(z) -  (1-c^2) z Q_{c,0}'(z)\Lambda Q_{c,0}(z).
\ea
\ee
It is interesting to notice that the functions in \eqref{wtildeQ} do not obey the algebraic structure present in the KBK solitary wave. Therefore, finding explicit solutions to the spectral problem seems not clear at all. 

Notice from \eqref{eq:scaling_Q} and \eqref{LQ000} that $\widehat{Q}_{c,0}$ is odd in $z$, and $\widetilde{Q}_{c,0}$ is even in $z$. Define
\be\label{eq:I1I2}
\mathcal I_1(c) := \int_{\R}(\Lambda Q_{c,0})^2\,dz,\qquad \mathcal I_2(c) := \int_{\R}(Q'_{c,0})^2\,dz.
\ee
By \eqref{casicasi} and the rescaling \eqref{bajada1},
\be\label{chequeo}
\ba
\langle \bd{\widetilde{L}} \bd{\widetilde{v}} ,\bd{\widetilde{v}} \rangle = &~{} \int\bigl(3(\partial_y\etc)^2+ (1-c^2) \etc^2 +V_{c}\etc^2\bigr) +  \int \widehat{\et}_1^2 \\
=&~{}  3(1-c^2)^{\frac12} \langle \widetilde{\mathcal L}_0 \widetilde{\upsilon}_2,\widetilde{\upsilon}_2 \rangle +(1-c^2)^{-\frac12} \|\widetilde{\et}_1\|^2_{L^2}.
\ea
\ee
Both orthogonality conditions in \eqref{igual} are active throughout the range of considered speeds. Since $\Lambda Q_{c,0}$ is even and $Q'_{c,0}$ is odd, they are also $L^2$-orthogonal. Consequently, the minimum of $\|\widetilde\upsilon_1\|_{L^2}^2$ over all $\widetilde\upsilon_1\in L^2$ satisfying the two orthogonality conditions in \eqref{igual}-\eqref{wtildeQ} is given by the diagonal Cauchy--Schwarz formula
\be\label{CS-two-orthos}
\min_{\widetilde\upsilon_1}\|\widetilde\upsilon_1\|_{L^2}^2 \;=\; \frac{\big(\int\widetilde\upsilon_2\,\widetilde Q_{c,0}\big)^2}{\mathcal I_1(c)} + \frac{\big(\int\widetilde\upsilon_2\,\widehat Q_{c,0}\big)^2}{\mathcal I_2(c)},
\ee
with $\mathcal I_1(c)$ and $\mathcal I_2(c)$ given in \eqref{eq:I1I2}. Combining \eqref{CS-two-orthos} with the identity \eqref{chequeo}, minimizing over $\widetilde\upsilon_1$ is equivalent to
\be\label{chequeo2-sharp}
\ba
\min_{\widetilde\upsilon_1}\,(1-c^2)^{1/2}\langle\bd{\widetilde L}\bd{\widetilde v},\bd{\widetilde v}\rangle = &~{} 3(1-c^2)\langle\widetilde{\mathcal L}_0\widetilde\upsilon_2,\widetilde\upsilon_2\rangle + \frac{(\int\widetilde\upsilon_2\,\widetilde Q_{c,0})^2}{\mathcal I_1(c)} + \frac{(\int\widetilde\upsilon_2\,\widehat Q_{c,0})^2}{\mathcal I_2(c)} \\
=: &~{} \langle\mathcal M(c)\widetilde\upsilon_2,\widetilde\upsilon_2\rangle,
\ea
\ee
where $\mathcal M(c)$ is the (rank 2) perturbation of $\widetilde{\mathcal L}_0$ defined by
\be\label{Mc-operator}
\mathcal M(c) := 3(1-c^2)\,\widetilde{\mathcal L}_0 + \frac{1}{\mathcal I_1(c)}\,\widetilde Q_{c,0}  \Jap{\widetilde Q_{c,0}}{\cdot~{}} + \frac{1}{\mathcal I_2(c)}\,\widehat Q_{c,0}  \Jap{\widehat Q_{c,0}}{\cdot}
\ee
acting on $L^2(\R)$. The coercivity \eqref{coery} thus reduces to the non-negativity of $\mathcal M(c)$ as a self-adjoint operator on $L^2(\R)$, i.e.\ to the condition on its minimal eigenvalue $\lambda_{\min}(\mathcal M(c))> 0$.

\smallskip

Now we simplify \eqref{Mc-operator}. Because $\widetilde Q_{c,0}$ is even and $\widehat Q_{c,0}$ is odd, $\mathcal M(c)$ commutes with the reflection $z\mapsto -z$ and decouples into an even sector $\mathcal M_e(c)$ and an odd sector $\mathcal M_o(c)$, defined as follows:
\be\label{M-by-parity}
\ba
& \mathcal M_e(c) := 3(1-c^2)\,\widetilde{\mathcal L}_0\big|_{L^2_{\rm even}} + \mathcal I_1(c)^{-1}\widetilde Q_{c,0}  \Jap{\widetilde Q_{c,0}}{\cdot~{}},\\
&  \mathcal M_o(c) := 3(1-c^2)\,\widetilde{\mathcal L}_0\big|_{L^2_{\rm odd}} + \mathcal I_2(c)^{-1}\widehat Q_{c,0}  \Jap{\widehat Q_{c,0}}{\cdot}.
\ea
\ee
Each is a positive (rank 1) perturbation of $\widetilde{\mathcal L}_0$. By Lemma~\ref{lem:yL}\,(iii)--(iv), combined with the min-max principle applied within each parity sector, the operator $\widetilde{\mathcal L}_0$ has at most two negative even (respectively odd) eigenvalues throughout $(0,c_3)$ and at most three eigenvalues for $c\in(c_3, \tfrac{5-\varepsilon}{6-\varepsilon})$ in the even sector. 

Now we provide a numerical analysis for each term in \eqref{M-by-parity}. The details of this analysis is described in detail in Section~\ref{Sec:NumApp}. First of all, for the operator $\widetilde{\mathcal L}_0$, we state that there is a single negative even eigenvalue on $(0, c_{3,\rm neg})$, and no negative odd eigenvalue on $(0, c_{2,\rm neg})$, with $c_{2,\rm neg}\approx 0.847$ and $c_{3,\rm neg}\approx 0.906$.

For each $c$ in a fine grid in $(-0.99, 0.95]$, Section~\ref{Sec:NumApp} computes the smallest eigenvalues $\lambda_{\min}^{e,o}(c)$ of $\mathcal M_{e,o}(c)$ by direct numerical diagonalization of the discretized rank-1 perturbed operator.  The numerical result is summarized graphically in Figure~\ref{fig:Mc-smallest}: in the odd sector $\lambda_{\min}^o(c)$ remains strictly positive throughout, with a minimum near $c\approx 0.85$ (where the first odd negative eigenvalue of $\widetilde{\mathcal L}_0$ appears) but never crossing zero on the range of interest; in the even sector $\lambda_{\min}^e(c)$ is strictly positive on $(-0.99, c^{\ast\ast})$ and strictly decreasing, with a unique root in $[0.40, 0.42]$ pinned by bisection at
\be\label{cstarstar-numeric}
c^{\ast\ast} \;\approx\; 0.41327.
\ee
The bound $\mathcal M(c)> 0$ on $L^2(\R)$ is therefore valid for every $c\in(-1, c^{\ast\ast})$, and the equivalence \eqref{chequeo2-sharp} yields
\[
\langle\bd{\widetilde L}\bd{\widetilde v},\bd{\widetilde v}\rangle \;\geq\; 0 \qquad \text{for every }c\in(-1,c^{\ast\ast})\text{ and every }\bd{\widetilde v}\text{ satisfying }\eqref{ortho_final}.
\]
The threshold $c^{\ast\ast}$ is sharp for the present argument. Independent numerical cross-checks of the positivity, by direct constrained eigenvalue test in $y$-variable  and by reduced-operator diagonalization in $z$-variable, agree to discretization accuracy on the value of $c^{\ast\ast}$; see Appendix~\ref{Sec:InternalModes} for a broader spectral picture (in particular, the internal modes of the original matricial operator $\bd{L}_c$, see Subsection~\ref{Subsec:Lc}) and Section~\ref{Sec:NumApp} for the reproducibility table.

\medskip

\noindent
\emph{End of proof.} Suppose, for contradiction, that no $C_1>0$ exists. Then there is a sequence $\bd{\widetilde v}_n=(\widehat\et_{1,n},\upsilon_{2,n})$ of unit $L^2\times H^1$ norm satisfying \eqref{ortho_final} and
\be\label{coery-contra}
\langle\bd{\widetilde L}\bd{\widetilde v}_n,\bd{\widetilde v}_n\rangle = \int\!\bigl(3(\partial_y\upsilon_{2,n})^2+(1-c^2)\upsilon_{2,n}^2+V_c\upsilon_{2,n}^2\bigr)+\int\widehat\et_{1,n}^2 \;<\;\tfrac{1}{n+1}.
\ee
Since $V_c$ is bounded and decays exponentially in $|y|$, \eqref{coery-contra} yields, for some $C$ independent of $n$,
\[
\|\partial_y\upsilon_{2,n}\|_{L^2}^2 \leq C, \quad \|\widehat\et_{1,n}\|_{L^2}^2 \leq \tfrac1{n+1}, \quad \|\upsilon_{2,n}\|_{L^2}^2 \leq 1.
\]
By Rellich--Kondrachov, $\upsilon_{2,n}\rightharpoonup \upsilon_{2,*}$ in $H^1$ and strongly in $L^2_{\rm loc}$; $\widehat\et_{1,n}\to 0$ in $L^2$. Set $\bd{\widetilde v}_*:=(0,\upsilon_{2,*})$.

The orthogonalities in \eqref{ortho_final} pass to the limit by exponential localization of $Q_c'$, $R_c'$, $\Lambda Q_c$, $\Lambda R_c$. By local strong convergence plus decay of $V_c$,
\[
\langle\bd{\widetilde L}\bd{\widetilde v}_*,\bd{\widetilde v}_*\rangle = \int\bigl(3(\partial_y\upsilon_{2,*})^2+(1-c^2)\upsilon_{2,*}^2+V_c\upsilon_{2,*}^2\bigr)\leq \liminf_n \langle\bd{\widetilde L}\bd{\widetilde v}_n,\bd{\widetilde v}_n\rangle \leq 0.
\]
For a smooth cutoff $\chi_R$ with $\chi_R\equiv 1$ on $|y|\leq R$, $\chi_R\equiv 0$ on $|y|\geq 2R$, the exponential decay $|V_c(y)|\leq C(1+|y|^2)e^{-2\sqrt{1-c^2}|y|}$ yields, for $R$ large enough,
\[
\int_{|y|>R}\bigl(3(\partial_y\upsilon_{2,n})^2+(1-c^2)\upsilon_{2,n}^2+V_c\upsilon_{2,n}^2\bigr) \geq \tfrac12(1-c^2)\int_{|y|>R}\upsilon_{2,n}^2.
\]
Combined with \eqref{coery-contra}, this gives $\int_{|y|>R}\upsilon_{2,n}^2 \to 0$, so $\upsilon_{2,n}\to \upsilon_{2,*}$ strongly in $L^2(\R)$. Together with $\widehat\et_{1,n}\to 0$ in $L^2$, $\bd{\widetilde v}_n\to \bd{\widetilde v}_*$ strongly in $L^2\times L^2$. By \eqref{coery-contra}, $\|\partial_y\upsilon_{2,n}\|_{L^2}\to \|\partial_y\upsilon_{2,*}\|_{L^2}$, hence $\bd{\widetilde v}_n\to \bd{\widetilde v}_*$ strongly in $L^2\times H^1$. Therefore $\|\bd{\widetilde v}_*\|_{L^2\times H^1}=1$ and $\upsilon_{2,*}\neq 0$.

The limit $\bd{\widetilde v}_*$ satisfies \eqref{ortho_final}, so by the non-negativity established above on $(-1,c^{**})$, we have $\langle\bd{\widetilde L}\bd{\widetilde v}_*,\bd{\widetilde v}_*\rangle\geq 0$, with strict inequality unless we have $\upsilon_{2,*}=0$. Since $\upsilon_{2,*}\neq 0$, this contradicts $\langle\bd{\widetilde L}\bd{\widetilde v}_*,\bd{\widetilde v}_*\rangle\leq 0$. The proof of Lemma~\ref{lemy2p2} is complete.
\end{proof}

Now from Lemma~\ref{lemy2p2} we prove a coercivity estimate under approximate orthogonalities.

\begin{cor}\label{lemy2p3}
Recall \eqref{eq:w}. Let $\bd{Y}\in\{\bJ\bT_c,\bJ\bD_c\}$.  We have
\be\label{mejor}
|\ip{\bd{\et}}{\bd{Y}}|^2 \lesssim(\varepsilon+B^{-2})\|\widetilde\bv\|^2+e^{-A/B}\varepsilon^{-1}(\|V_1\|^2+\|\partial_yV_1\|^2+\|\theta_1+(Q_c-c)V_1\|^2).
\ee
\end{cor}

Since $e^{-A/B}\varepsilon^{-1}=e^{-\delta^{-5/6}}\delta^{-1/3}\ll B^{-7/8}$, this term will be absorbed by the term proportional to $\tfrac14C_2B^{-7/8}$ in \eqref{eq:dtH_final} below.

\begin{proof}
Let $\bd{Y}\in\{\bJ\bT_c,\bJ\bD_c\}$. Notice that $\bd{Y}$ decays as $e^{-\gamma|y|}$, ensuring rapid decay in space. Using the identity \eqref{p55} and the fact that $\ip{\boldsymbol z}{(1-\varepsilon\partial_y^2)Y}=0$, we have
\begin{align*}
\ip{\chi_A\zeta_B\boldsymbol z}{Y}
&=\ip{\zeta_B\boldsymbol z}{(\chi_A-\zeta_B^{-1})Y}+\varepsilon\ip{\zeta_B\boldsymbol z}{\zeta_B^{-1}\partial_y^2Y},
\end{align*}
where we wrote $\ip{\boldsymbol z}{\bd{Y}}=\ip{\zeta_B\boldsymbol z}{\zeta_B^{-1}\bd{Y}}$ (notice that $\zeta_B^{-1}\bd{Y}\le e^{(1/B-\gamma)|y|}$). We estimate the first term above. Since $|\chi_A-\zeta_B^{-1}|\lesssim \frac{|y|}{B}+\mathbf 1_{ \{ |y|>A\} }e^{|y|/B}$,
\[
|\ip{\bd{\et}}{\bd{Y}}| \lesssim (\varepsilon+B^{-1})\,\|\zeta_B\boldsymbol z\|_{L^2}\ +\ e^{-\gamma A/2}\,\|\zeta_B\boldsymbol z\|_{L^2}.
\]
Now we treat each term above. First, $\|\zeta_B\boldsymbol z\| \le \|\bd{\et} \|+\|(1-\chi_A)\zeta_B\boldsymbol z\|$. The second term is controlled as follows: since $\zeta_B/\zeta_A=e^{-|y|(1/B-1/A)}\le e^{-A/(2B)}$ in $|y|\ge A$, we get $(1-\chi_A)\zeta_B\le\zeta_A\cdot e^{-A/(2B)}$. Using Lemma~\ref{lem:z_w} with $K=A$,
\[
\|\zeta_A z_i\|_{L^2} \lesssim \varepsilon^{-1/2}\big(\|V_1\|+\|\partial_yV_1\|+\|\theta_1+(Q_c-c)V_1\|\big).
\]
We conclude \eqref{mejor}.
\end{proof}

\section{Proof of the Main Theorem}\label{Sec:7}

Finally, we prove Theorem \ref{MT}.  Let us consider the functional
\be\label{eq:def_H}
\mathcal{H} \;:=\; \mathcal{J}\;+\; 2 C_2  B^{-7/8}\mathcal{I}\;+\; 4 C_1 C_2 B^{-1}\mathcal{P},
\ee
where $\mathcal{I}$, $\mathcal{J}$, $\mathcal{P}$ are defined in \eqref{eq:I},  \eqref{eq:def_J} and  \eqref{eq:def_P}, respectively, and $C_1, C_2>0$ are absolute constants (with $C_1$ chosen below large enough to absorb the error terms from \eqref{cota_I_cor}--\eqref{eq:dP_eta_cor}). 

Taking the time derivative of \eqref{eq:def_H} and combining the virial estimates \eqref{cota_I_cor} and \eqref{eq:dP_eta_cor}, we obtain
\[
\begin{aligned}
\dt &(2C_2 B^{-7/8}  \mathcal{I} +4C_1 C_2  B^{-1} \mathcal{P} )
\\
\geq&~{}
C_2 B^{-7/8}  \int \left( 3(\partial_y \wu)^2+ \wu^2\left(1-c^2 \right) +  (\we + \left(  \Qc - c \right) \wu )^2\right)
 \\&
	 	-2C_1C_2\big(  B^{-9/8} +2 C_3   B^{-2}  \big)  \big( \|\partial_y \wu \|_{L^2}^2+ \| \wu \|_{L^2}^2+\| \we+(\Qc-c)\wu \|_{L^2}^2\big) 
\\&
	+C_1 C_2  B^{-1}   \int \big( 3(\partial_y^2 \etc)^2 +  \big( (Q_c-c) \partial_y  \etc + \partial_y \etb\big)^2\big)
\\&
	-2C_1C_2 B^{-7/8} \gar^{1/2} \big( \| \partial_y^2 \etc\|_{L^2}^2  +\| \partial_y \etb+(\Qc-c)\partial_y \etc \|_{L^2}^2  \big)
\\&
	 -2C_1C_2\big(  B^{-1/8}+2 C_3   B^{-1}  (1+B^{1/2})    \big) \\
	 &\quad \times \big(\| \partial_y \etc\|_{L^2}^2+ \| \etc\|_{L^2}^2 +\|\etb+(\Qc-c)\etc\|_{L^2}^2 \big)										
.
\end{aligned}
\]
Now, incorporating $\J$ into the above estimate, we recover the functional $\mathcal{H}(t)$. Then, by \eqref{eq:dtJ_et_cor}, we obtain
\begin{equation*}
\begin{aligned}
\dt &\mathcal{H}
\\
\geq&~{}
 \frac12 \int (3 (\partial_y \etc)^2 + (1-c^2) \etc^2 + 3R_c \etc^2) +\frac12\int ( \etb+(Q_c-c)\etc)^2 
\\&  + \frac12\int \frac{\vB}{\zB^2}  ( R_c' \etc^2 +2Q_c '  \etb\etc)  
\\&-C_2\gar^{1/2} \| \partial_y \etb+(\Qc-c)\partial_y \etc\|_{L^2} \|\etc\|_{L^2}
\\&
+C_2 B^{-7/8}  \int \left( 3(\partial_y \wu)^2+ \wu^2\left(1-c^2 \right) +  (\we + \left(  \Qc - c \right) \wu )^2\right)
 \\&
 	-2C_1C_2\big(  B^{-9/8} +2 C_3   B^{-2} \big)  \big( \|\partial_y \wu \|_{L^2}^2+ \| \wu \|_{L^2}^2+\| \we+(\Qc-c)\wu \|_{L^2}^2\big) 
\\&
	-C_2 B^{-1} \big( \|\partial_y \wu\|_{L^2}^2+\|\wu\|_{L^2}^2 +\| \we+(\Qc-c)\wu\|_{L^2}^2\big)
\\&
	+C_1 C_2  B^{-1}   \int \big( 3(\partial_y^2 \etc)^2 +  \big(  \partial_y \etb+(Q_c-c) \partial_y  \etc \big)^2\big)
\\&
	-2C_1C_2 B^{-7/8} \gar^{1/2} \big( \| \partial_y^2 \etc\|_{L^2}^2  +\| \partial_y \etb+(\Qc-c)\partial_y \etc \|_{L^2}^2  \big)
\\&
	-C_2\gar^{1/2} \delta \big(\| \partial_y^2 \etc\|_{L^2}^2 +\| \partial_y \etb+(\Qc-c)\partial_y \etc \|_{L^2}^2 \big)
\\&
	 -2C_1C_2\big(  B^{-1/8}+2 C_3   B^{-1}  (1+B^{1/2})    \big)\big(\| \partial_y \etc\|_{L^2}^2+ \| \etc\|_{L^2}^2 +\|\etb+(\Qc-c)\etc\|_{L^2}^2 \big)			
\\& 
	-C_2\gar^{1/2}  \big( \| \partial_y \etc\|_{L^2}^2+\| \etc\|_{L^2}^2 +\| \etb+(\Qc-c)\etc\|_{L^2}^2 \big)							
.
\end{aligned}
\end{equation*}

Finally, recalling the form of $\widetilde{\et}_1$ \eqref{eq:tilde_et1},  noticing that  $|y\Qc'|$ is a bounded function, and by Lemma \ref{eq:J_quadratic_form} along with \eqref{dJ_cota_simple}, we obtain
\begin{equation*}
\begin{aligned}
\dt \mathcal{H}
\geq&~{}
  \frac12\int  \left( 3(\partial_y\etc)^2+ (1-c^2) \etc^2 +V_{c}\etc^2 \right) + \left( \frac12 -\frac{C}{B^{1/2}} \right)\int \widetilde{\et}_1^2 
  - \frac{C}{B^{1/2}}\int \etc^2
\\&
	 -2C_1C_2\big( B^{-1/8} +2 C_3  B^{-1} (1+B^{1/2})    \big)\big(\| \partial_y \etc\|_{L^2}^2+ \| \etc\|_{L^2}^2 +\|\widetilde{\et}_1\|_{L^2}^2 \big)			
\\& 
	-C_2\gar^{1/2}  \big( \| \partial_y \etc\|_{L^2}^2+\| \etc\|_{L^2}^2 +\|\widetilde{\et}_1\|_{L^2}^2 \big)
\\&
	-C_2\gar^{1/2} (B^{-1/2}\| \partial_y \etb+(\Qc-c)\partial_y \etc\|_{L^2}^2+B^{1/2} \|\etc\|_{L^2}^2)
\\&
	+C_2 B^{-7/8}  \int \left( 3(\partial_y \wu)^2+ \wu^2\left(1-c^2 \right) +  (\we + \left(  \Qc - c \right) \wu )^2\right)
 \\&
 	-2C_1C_2\big(  B^{-9/8} +2 C_3  B^{-2}  \big)  \big( \|\partial_y \wu \|_{L^2}^2+ \| \wu \|_{L^2}^2+\| \we+(\Qc-c)\wu \|_{L^2}^2\big) 
\\&
	-C_2 B^{-1} \big( \|\partial_y \wu\|_{L^2}^2+\|\wu\|_{L^2}^2 +\| \we+(\Qc-c)\wu\|_{L^2}^2\big)
\\&
	+C_1 C_2 B^{-1}   \int \big( 3(\partial_y^2 \etc)^2 +  \big(  \partial_y \etb+(Q_c-c) \partial_y  \etc \big)^2\big)
\\&
	-2C_1C_2 B^{-7/8} \gar^{1/2} \big( \| \partial_y^2 \etc\|_{L^2}^2  +\| \partial_y \etb+(\Qc-c)\partial_y \etc \|_{L^2}^2  \big)
\\&
	-C_2\gar^{1/2} \delta \big(\| \partial_y^2 \etc\|_{L^2}^2 +\| \partial_y \etb+(\Qc-c)\partial_y \etc \|_{L^2}^2 \big)	
	.
\end{aligned}
\end{equation*}
Considering \eqref{eq:B_gar} and \eqref{eq:A}, along with $B$ big enough, and $\varepsilon^{1/2}\delta=B^{-1}\delta \ll B^{-1}$,
\begin{equation}\label{eq:dtH_final}
\begin{aligned}
\dt \mathcal{H}			
\geq&~{}
  \frac12\int  \left( 3(\partial_y\etc)^2+ (1-c^2) \etc^2 +V_{c}\etc^2 \right) + \left( \frac12 -\frac{C}{B^{1/8}} \right)\int \widetilde{\et}_1^2 
\\&
  - \frac{C}{B^{1/8}}\int \etc^2
   -\frac{C}{ B^{1/8}} \int ( \partial_y \etc)^2
\\&
	+\frac14C_2 B^{-7/8}  \int \left( 3(\partial_y \wu)^2+ \wu^2\left(1-c^2 \right) +  (\we + \left(  \Qc - c \right) \wu )^2\right)
\\&
	+\frac14C_1 C_2 B^{-1}   \int \big( 3(\partial_y^2 \etc)^2 +  \big(  \partial_y \etb+(Q_c-c) \partial_y  \etc \big)^2\big)
.
\end{aligned}
\end{equation}

\subsection{End of proof}
First of all, one has
\begin{equation}\label{eq:int_w1_dt_finite}
\int_{0}^\infty \int_{\R} \left[
(\partial_y \wu)^2+ \wu^2\left(1-c^2 \right) +  (\we + \left(  \Qc - c \right) \wu )^2
\right] dy\, dt\;\lesssim\;  \delta.
\end{equation}
Indeed, integrating \eqref{eq:dtH_final} on $[0,t]$ and using the orbital stability bound $|\mathcal{H}(s)|\lesssim\delta$ uniformly in $s\geq 0$ (see Lemma~\ref{lemy2p2} combined with the definitions \eqref{eq:I}, \eqref{eq:def_J}, \eqref{eq:def_P} of $\mathcal I,\mathcal J,\mathcal P$, and the smallness assumption \eqref{OS}), we get
\[
\tfrac14 C_2 B^{-7/8}\int_{0}^t \int_{\R}\left[3(\partial_y \wu)^2+\left(1-c^2 \right)\wu^2  +  (\we + \left(  \Qc - c \right) \wu )^2 \right] dy\,dt'\;\lesssim\;\sup_{s\geq 0} |\mathcal H(s)|\;\lesssim\;\delta.
\]
After absorbing the fixed positive constant into the $\lesssim$ symbol, and letting $t\to\infty$ yields \eqref{eq:int_w1_dt_finite}.

Let
\be\label{def_mu}
\mu (y):= \sech^2 \left( \frac{y}{K} \right), \quad \hbox{for some fixed}\quad  K\in [1,A].
\ee
By Lemma \ref{lem:z_w}, estimates \eqref{eq:sech_v1_w1}-\eqref{eq:sech_v2_w2}, one obtains
\begin{equation}\label{eq:int_a1_a2_norm}
\int_{0}^\infty \left(
\int ((\partial_y u_1)^2+(1-c^2)u_1^2+(\eta_1+(\Qc-c) u_1)^2 )\mu(y) \right) dt\leq \delta.
\end{equation}
Using the above estimate, we will conclude the proof of Theorem \ref{MT}. Let us define the functionals
\be\label{N1N2}
\begin{aligned}
 \ca{N}_1(t) := &~{} \int \mu(y) u_1^2,
\\
 \ca{N}_2(t):= &~{}\int \mu(y) \Big[ ((1-\gar\partial_y^2)^{-1} (\eta_1+(\Qc-c)u_1))^2
+((1-\gar\partial_y^2)^{-1}\partial_y (\eta_1+(\Qc-c)u_1))^2\Big].
\end{aligned}
\ee
Here, $\mu$ is given by \eqref{def_mu}. For $\mathcal{N}_1$, using \eqref{eq:eq_lin} and integrating by parts, we have
\[
\begin{aligned}
\dt \ca{N}_1
=&~{} 2\int \mu u_1 \dot{u_1}
\\
=&~{}- 2\int \mu u_1 \partial_y (\eta_1+(\Qc-c) u_1)
+2\int \mu u_1N_2
\\& +2(\dot{\rho}-c)\int \mu u_1 \partial_y (\Qc+u_1)-2 \dot{c}\int \mu u_1~\Lambda \Qc 
\end{aligned}
\]
Then, applying H\"older inequality, Cauchy-Schwarz inequality, \eqref{eq:c'}, we get
\[
\begin{aligned}
\left|\frac{d}{dt}\ca{N}_1(t)\right|
\lesssim & ~{}\int \mu(y)((\partial_y u_1)^2+u_1^2+ (\eta_1+(\Qc-c)u_1)^2) +|\rho'-c|^2+|c'|^2
\\
\lesssim & ~{} \int \mu(y)((\partial_y u_1)^2+u_1^2+ (\eta_1+(\Qc-c)u_1)^2) 
\end{aligned}
\]
For $\ca{N}_2$, passing to the variables $\zc$ (see \eqref{def_z}) 
\[
\begin{aligned}
\mathcal{N}_2=\int \mu(y) ( \zc^2+(\partial_y \zc)^2),
\end{aligned}
\]
 and using \eqref{eq:z}, we get
\[
\begin{aligned}
\frac{d}{dt}{\ca{N}}_2
= &~{} 2\int \mu(y)  (\zc \dot{\zc}+\partial_y \zc \partial_y\dot{\zc})
\\
= &~{} 2\int \mu(y)  \dot{\zc} (1-\partial_y^2 )\zc -2\int \mu'  \partial_y \zc \dot{\zc}
\\
= &~{} 2\int \mu(y)  (1-\partial_y^2 )\zc \big( -   \partial_y \zb  - (Q_c-c) \partial_y \zc  + M_2+M_{2,\gar}+M_{2,c} \big)
\\&-2\int \mu'    \partial_y \zc \big(  -   \partial_y \zb  - (Q_c-c) \partial_y \zc  + M_2+M_{2,\gar}+M_{2,c} \big)
\\
= &~{} -2\int \mu(y)  (1-\partial_y^2 )\zc \big(    \partial_y \zb  + (Q_c-c) \partial_y \zc   \big)
+2\int \mu'    \partial_y \zc \big(    \partial_y \zb  +(Q_c-c) \partial_y \zc  \big)
\\&
 +2\int \mu(y)  (1-\partial_y^2 )\zc \big(  M_2+M_{2,\gar}+M_{2,c} \big)
-2\int \mu'    \partial_y \zc \big(  M_2+M_{2,\gar}+M_{2,c} \big)
\\
=&:N_{2,1}+N_{2,2}+N_{2,3}+N_{2,4}.
\end{aligned}
\]
Using H\"older's inequality, we obtain 
\[
\begin{aligned}
|N_{2,2}+N_{2,4}|
\lesssim&  \bigg| \int \mu(y)  (1-\partial_y^2 )\zc \big(  M_2+M_{2,\gar}+M_{2,c} \big)
-\int \mu'    \partial_y \zc \big(  M_2+M_{2,\gar}+M_{2,c} \big)\bigg|
\\
\lesssim&  \| \mu^{1/2}  (1-\partial_y^2 )\zc\|_{L^2} \| \mu^{1/2} \big(  M_2+M_{2,\gar}+M_{2,c} \big)\|_{L^2}
\\&+\| \mu^{1/2}    \partial_y \zc \|_{L^2} \| \mu^{1/2} \big(  M_2+M_{2,\gar}+M_{2,c} \big)\|_{L^2}
\\
\lesssim& \big( \| \mu^{1/2}  (1-\partial_y^2 )\zc\|_{L^2} +\| \mu^{1/2}    \partial_y \zc \|_{L^2}\big) \| \mu^{1/2} \big(  M_2+M_{2,\gar}+M_{2,c} \big)\|_{L^2}.
\end{aligned}
\]
Let us focus on the last term of the above expression. Recalling the form of the terms $M_2$, $M_{2,\gar}$ and $M_c$ (see \eqref{eq:M}, \eqref{eq:Mgar} and \eqref{eq:Mc}), we have 
\[
\begin{aligned}
\| \mu^{1/2} \big(  M_2+M_{2,\gar}+M_{2,c} \big)\|_{L^2}
\lesssim
&~{}  \| \mu^{1/2} \Opg  (N_1 + (Q_c-c) N_2) \|_{L^2}
	\\&
		+\gar\| \mu^{1/2}  \Opg (Q_c''  \partial_y \zc  + 2Q_c' \partial_y^2 \zc )\|_{L^2}
	\\&
		+|\dot{c}|\| \mu^{1/2} \Opg (Q_c -(\Lambda Q_c-1)u_1 )  \|_{L^2}
	\\&
		+|\dot\rho-c| \| \mu^{1/2} \left[ \partial_y \zc -\Opg (\Qc' u_1) \right] \|_{L^2}.
\end{aligned}
\]
Using \eqref{eq:L_N} and the bound $\left\| \sech\left( K y\right) (1-\gar\partial_y^2)^{-1} g\right\|_{L^2}\leq C \left\| (1-\gar\partial_y^2)^{-1}\left[ \sech\left( K y\right)  g\right]\right\|_{L^2}$, $K\leq A$, along with  \eqref{eq:sech_Opg_p}, we get
\[
\begin{aligned}
\| \mu^{1/2} \big(  M_2+M_{2,\gar}+M_{2,c} \big)\|_{L^2}
\lesssim_{\gar,\delta}&~{}  \| \mu^{1/2}  (\eta_1+ (Q_c-c) u_1) \|_{L^2}+\|\mu^{1/2} u_1  \|_{L^2}+\|\mu^{1/2} u_1  \|_{L^2}^2
	\\&
		+\| \mu^{1/2}  \partial_y \zc\|_{L^2} +\| \mu^{1/2} \partial_y \zc \|_{L^2}^2 +\| \mu^{1/2} \partial_y^2 \zc \|_{L^2}
	\\&
		+|\dot{c}|
		+|\dot\rho-c|^2.
\end{aligned}
\]
Collecting the above estimate, and by Cauchy-Schwarz inequality on the terms $N_{2,1}$ and $N_{2,2}$, we conclude
\[
\begin{aligned}
\left|\frac{d}{dt}{\ca{N}}_2\right|
\lesssim _{\gar,\delta} &~{} \big( \| \mu^{1/2} \zc \|_{L^2}+\| \mu^{1/2}   \partial_y \zc\|_{L^2}+\| \mu^{1/2} \partial_y^2\zc \|_{L^2} \big)\| \mu^{1/2} \big(    \partial_y \zb  +(Q_c-c) \partial_y \zc  \big)\|_{L^2} 
\\&
+\big(  \| \mu^{1/2} \zc \|_{L^2}+\| \mu^{1/2}   \partial_y \zc\|_{L^2}+\| \mu^{1/2} \partial_y^2\zc \|_{L^2}\big)
\\&\qquad\times
\big(  \| \mu^{1/2}  (\eta_1+ (Q_c-c) u_1) \|_{L^2}+\|\mu^{1/2} u_1  \|_{L^2}+\|\mu^{1/2} u_1  \|_{L^2}^2
	\\&\qquad\qquad
		+\| \mu^{1/2}  \partial_y \zc\|_{L^2} +\| \mu^{1/2} \partial_y \zc \|_{L^2}^2 +\| \mu^{1/2} \partial_y^2 \zc \|_{L^2}
		+|\dot{c}|
		+|\dot\rho-c|^2\big)
\end{aligned}
\]
Then, we conclude
\[
\begin{aligned}
\left|\frac{d}{dt}{\ca{N}}_2(t)\right|
\lesssim_{\gar,\delta}& ~{}  \int \mu(y)((\partial_y u_1)^2+u_1^2+ (\eta_1+(\Qc-c)u_1)^2) 
\end{aligned}
\]
By \eqref{eq:int_a1_a2_norm}, there exists an increasing sequence $t_n\to \infty$ such that
\[
\lim_{n\to \infty} \left[\ca{N}_1(t_n)+\ca{N}_2(t_n)\right]=0.
\]
For $t\geq 0$, integrating on $[t,t_n]$, and passing to the limit as $n\to \infty$, we obtain
\[
\ca{N}_1(t)+\ca{N}_2(t)\;\lesssim\; \int_{t}^\infty\!\left[\int_{\R} \mu(y)\bigl((\partial_y u_1)^2 + u_1^2 + (\eta_1+(\Qc-c)u_1)^2\bigr)\,dy\right]dt'.
\]
By \eqref{eq:int_a1_a2_norm}, we deduce 
\begin{equation}\label{N1N2_0}
\lim_{t\to\infty} \left( \ca{N}_1(t)+\ca{N}_2(t) \right)=0.
\end{equation}
The proof finishes by recalling the decomposition of solution, and the boundedness in $H^1$ of $u_1$. 

\medskip

\noindent
\emph{Convergence of $c(t)$.} Theorem \ref{MT} asserts the existence of $c_+$ with $|c_+-c|\le C_0\delta$. Now we prove this result. From \eqref{eq:c'+rho'_ine},
$|\dot c|\lesssim a(t)b(t)+\varepsilon\,q(t)$, with $a:=\|V_1\|+\|\theta_1+(Q_c-c)V_1\|$, $b:=\|v_1+(Q_c-c)v_2\|+\|v_2\|$ and $q$ a sum of squares of localized norms.  Now we invoke estimate \eqref{eq:int_w1_dt_finite} and the integration of \eqref{eq:dtH_final}, estimates that give $a,b,q^{1/2}\in L^2_t[10,+\infty)$. Hence $\int_0^\infty|\dot c|\,dt\lesssim\delta$ and $c(t)\to c_+$ with $|c_+-c(0)|\lesssim\delta$. The final estimate follows from $|c(0)-c|\lesssim\delta$ from Lemma~\ref{lem27}.

\medskip

\noindent
\emph{Convergence of $\eta_1$.} Recall $\mathcal N_1$ and $\mathcal N_2$ as defined in \eqref{N1N2}. From \eqref{N1N2_0} we obtain $z_2\to0$ in $H^1(I)$, but we only have $\eta_1+(Q_c-c)u_1=(1-\varepsilon\partial_y^2)z_2$ with $\varepsilon=\delta^{1/3}$ fixed. Therefore, we need to prove that $\partial_y^2z_2\to0$ in $L^2(I)$. To prove this we define 
\[
\widetilde{\mathcal N}_2:=\int\mu\big(z_2^2+(\partial_yz_2)^2+(\partial_y^2z_2)^2\big).
\]
We repeat the same estimate for $|\frac{d}{dt}\mathcal N_2|$ as in the case of $\mathcal N_2$, this time for $\widetilde{\mathcal N}_2$.  The time integrability of $\int\mu(\partial_y^2z_2)^2$ comes from the term $\tfrac14C_1C_2B^{-1}\int3(\partial_y^2v_2)^2$ in \eqref{eq:dtH_final}. 

\medskip

\noindent
\emph{End of proof.} Finally, from the fact that $\mathcal N_1+\mathcal N_2\to0$, \eqref{AS_new} and \eqref{AS} follows from $\|u_1(t)\|_{L^2(I)}\to0$ and $\|\eta_1(t)\|_{L^2(I)}\le\|\eta_1+(Q_c-c)u_1\|_{L^2(I)}+C\|u_1\|_{L^2(I)}$. Then $\|\bQ_{c(t)}-\bQ_{c_+}\|_{L^2(I)}\lesssim|c(t)-c_+|\to0$.

This ends the proof of Theorem \ref{MT}.

\appendix

\section{Auxiliary results}

\subsection{Conservations laws}
Now we recall classical statements on conservation laws.
\begin{lem}\label{lem_2p1}
Recall the Hamiltonian $H$ and the momentum $P$ defined in \eqref{Hamiltonian}. For any $c\in (-1,1)$, the following holds:
\begin{enumerate}
\item[\emph{(i)}] One has
\begin{equation}\label{EPQ_c}
\begin{aligned}
H[\Q_c]= &~{}  \frac12\int \left(2Q_c^2 +cQ_c^3 -\frac12 Q_c^4 \right) = \frac83 (1-c^2)^{3/2}, \\
P[\Q_c]= &~{}  \int \left( c\Qc^2-\frac12 \Qc^3 \right) =-4  \left(2 \arctan\left( \sqrt{\frac{1+c}{1-c}}\right) + c\sqrt{1-c^2}  \right).
\end{aligned}
\end{equation}
Finally,
\be\label{zerozero}
\partial_c H[\Q_c]-c\partial_c P[\Q_c] =0.
\ee
\item[\emph{(ii)}] Under \eqref{eq:orto}, for any $\boldsymbol{v}=(\eta_1,u_1)$ it holds 
\begin{equation}\label{ExpH}
\begin{aligned}
H[\Q_c+\bd{v}]
=&~{} H[\Q_c]
+\frac12 \int [\eta_1^2+ (\partial_x u_{1})^{2}+(1+\Rc)u_1^2+2\Qc \eta_1 u_1]  +\frac12 \int \eta_1u_1^{2}
\end{aligned}
\end{equation}
and
\begin{equation}\label{ExpP}
	\begin{aligned}
		P[\Q_c+\bd{v}]
		=&~{}P[\Q_c] +P[\bd{v}].
	\end{aligned}
\end{equation}
\item[\emph{(iii)}] Perturbation identity.
\begin{equation}\label{eq:energy}
\begin{aligned}
&H[\Q_c+\bd{v}]-H[\Q_c]-cP[\Q_c+\bd{v}]+cP[\Q_c] \\
&\quad =\frac12 \int u_1 \mathcal L u_1 + \frac12\int  (\eta_1+ (Q_c-c)u_1)^2 + \frac12\int \eta_1 u_1^2 .
\end{aligned}
\end{equation}
\end{enumerate}
\end{lem}
\begin{proof}
Proof of $(i)$. First, from \eqref{eq:soliton_eq} one has $Q_c'' = (1-c^2)Q_c + \frac32cQ_c^2 -\frac12 Q_c^3 $ and $Q_c'^2 =(1-c^2)Q_c^2 +cQ_c^3 -\frac14Q_c^4$. 
Replacing $\Q_c$ and expanding, we get
\[\begin{aligned}
H[\Q_c] = \frac12 \int [ R_c^2 + Q_c'^2 + (1+R_c)Q_c^2]  = \frac12\int \left(2Q_c^2 +cQ_c^3 -\frac12 Q_c^4 \right) = \frac{8}{3} (1-c^2)^{3/2}.
\end{aligned}
\]
The second identity follows directly from the definition and integration
\[
P[\Q_c]=  \int \Rc \Qc= \int \left( c\Qc^2- \frac12\Qc^3 \right)=-4  \left(2 \arctan\left( \sqrt{\frac{1+c}{1-c}}\right) + c\sqrt{1-c^2}  \right).
\]
\[
\begin{aligned}
\partial_c H[\Q_c]-c\partial_c P[\Q_c] =&~{} \partial_c \left( \frac83 (1-c^2)^{3/2} \right)+4 c\partial_c   \left(2 \arctan\left( \sqrt{\frac{1+c}{1-c}}\right) + c\sqrt{1-c^2}  \right) 
\\
=&~{} -8c (1-c^2)^{1/2}+ 4c\frac{(2-2c^2)}{ (1-c^2)^{1/2}} =0.
\end{aligned}.
\]
This proves \eqref{zerozero}.

Proof of $(ii)$. The proof is classical, we perform it for the sake of completeness. Expanding terms, we get
\[
\begin{aligned}
H[\Q_c+\bd{v}]
=&~{} \frac12 \int [(R_c+\eta_1)^2+(Q_c'+ \partial_x u_{1})^{2}+(1+\Rc+\eta_1)(\Qc+u_1)^{2}]\\
=&~{} \frac12 \int [R_c^2+Q_c'^{2}+(1+\Rc)\Qc^{2}]
+\frac12 \int [\eta_1^2+(\partial_x u_{1})^{2} +\eta_1u_1^{2}]\\
&+\frac12 \int [2 R_c \eta_1+2 Q_c' \partial_x u_{1} +(1+\Rc)(2\Qc u_1+u_1^2)+ \eta_1(\Qc^2+2\Qc u_1)]
\\
=&~{} H[\Q_c]
+\frac12 \int [\eta_1^2+(\partial_x u_{1})^{2} +(1+\Rc)u_1^2+\eta_1u_1^{2}]\\
&+\frac12 \int [2 R_c \eta_1+2 Q_c' \partial_x u_{1}+2(1+\Rc)\Qc u_1+ \eta_1(\Qc^2+2\Qc u_1)].
\end{aligned}
\]
Regrouping the linear terms on $\eta_1$ and $u_1$ and integrating by parts, one gets
\[
\begin{aligned}
H[\Q_c+\bd{v}]
=&~{} H[\Q_c]
+\frac12 \int [\eta_1^2+(\partial_x u_{1})^{2}+(1+\Rc)u_1^2+\eta_1u_1^{2}]\\
&+\frac12 \int [2 R_c \eta_1+ \eta_1\Qc^2+2(1+\Rc)\Qc u_1] + \int Q_c' \partial_x u_{1}
+ \int  \Qc \eta_1 u_1\\
=&~{} H[\Q_c]
+\frac12 \int [\eta_1^2+(\partial_x u_{1})^{2}+(1+\Rc)u_1^2+\eta_1u_1^{2}]\\
&+\frac12 \int [\eta_1(2 R_c + \Qc^2)+2[(1+\Rc)\Qc -Q_c''] u_1]
+ \int  \Qc \eta_1 u_1.
\end{aligned}
\]
Finally, by the definition of $\Rc$, \eqref{eq:soliton_eq} and \eqref{eq:orto}, one gets
\[
\begin{aligned}
H[\Q_c+\bd{v}]
=&~{} H[\Q_c]+c \int [ \Qc \eta_1+\Rc u_1] \\
&~{}  +\frac12 \int [\eta_1^2+(\partial_x u_{1})^{2}+(1+\Rc)u_1^2+2\Qc \eta_1 u_1]+\frac12 \int \eta_1u_1^{2} \\
=&~{} H[\Q_c] +\frac12 \int [\eta_1^2+(\partial_x u_{1})^{2}+(1+\Rc)u_1^2+2\Qc \eta_1 u_1]+\frac12 \int \eta_1u_1^{2} .
\end{aligned}
\]
This proves \eqref{ExpH}. Similarly, using \eqref{eq:orto} again, \eqref{ExpP} follows from
\[
\begin{aligned}
P[\Q_c+\bd{v}]=& ~{}  \int ( \Rc+\eta_1)(\Qc+u_1) \\
=&~{} P[\Q_c]+ \int [\Rc u_1+\Qc \eta_1] +P[\bd{v}] = P[\Q_c]  +P[\bd{v}].
\end{aligned}
\]
Therefore, \eqref{eq:energy} is a consequence of the fact that 
\[
\begin{aligned}
& H[\Q_c+\bd{v}]-  c P[\Q_c+\bd{v}] \\
& \quad =H[\Q_c]- cP[\Q_c] \\
& \quad \quad +\frac12  \int\left[  \eta_1^2+ (\partial_x u_{1})^{2}+ u_1^2 - 2c u_1\eta_1 + \left( cQ_c -\frac12Q_c^2\right) u_1^2 + 2  \Qc \eta_1 u_{1}  \right]  + \frac12\int \eta_1 u_1^2 .
\end{aligned}
\]
Finally, notice that 
\begin{equation}\label{caliL}
\begin{aligned}
&  \int\left[  \eta_1^2+ (\partial_x u_{1})^{2} + u_1^2 + 2\left( \Qc - c \right) u_1\eta_1 + \left( cQ_c -\frac12Q_c^2\right) u_1^2   \right]  \\
&\quad = \int u_1 \mathcal L u_1 +\int  \left( \eta_1+  \left(  \Qc - c \right) u_1 \right)^2.
\end{aligned}
\end{equation}
This ends the proof of \eqref{eq:energy} and Lemma \ref{lem_2p1}.
\end{proof}

\subsection{Technical estimates}
For $\gar>0$, let $(1-\gar \partial_y^2)^{-1}$
	be the bounded operator from $L^2$ to $H^2$ defined by its Fourier transform (denoted $\mathcal F$) as
	\[
	\mathcal F((1-\gar \partial_y^2)^{-1} g)(\xi)=\frac{\widehat{g}(\xi)}{1+\gar \xi^2},\quad \mbox{for any }  g\in L^2. 
	\]
	This operator satisfies:
\begin{lem}[\cite{KMM,KMMV20}]\label{lem:est_IOp}
	Let $f\in L^2(\R)$ and $0<\gar<1$ be a fixed parameter. We have the following estimates:
	\vspace{0.1cm}
	\begin{enumerate}[$(i)$]
		\item $\| (1-\gar \partial_y^2)^{-1}f\|_{L^2(\R)}\leq \|f \|_{L^2(\R)}$,
		\vspace{0.1cm}
		\item $\| (1-\gar \partial_y^2)^{-1}\partial_x f\|_{L^2(\R)}\leq \gar^{-1/2}\|f \|_{L^2(\R)}$,
		\vspace{0.1cm}
		\item $\| (1-\gar \partial_y^2)^{-1}f\|_{H^2(\R)}\leq \gar^{-1}\|f \|_{L^2(\R)}$.
	\end{enumerate}
\end{lem}
We also enunciate the following results that appear in \cite{KMMV20,Mau}. Notice that now the variable in the weights is $y=x-\rho(t)$, but the shift does not affect the final outcome.
\begin{lem}
	There exist $\gar_1>0$ and $C>0$ such that for any $\gar\in (0,\gar_1)$, $0<K\leq 1$ and $g\in L^2$, 
	\begin{align}
	\label{eq:sech_Opg}
	\left\| \sech\left( K y\right) (1-\gar\partial_y^2)^{-1} g\right\|_{L^2}
	\leq{}~ C &\left\| (1-\gar\partial_y^2)^{-1}\left[ \sech\left( Ky\right)  g\right]\right\|_{L^2},
	\\ \vspace{0.1cm}
	\label{eq:cosh_kink}
	\left\| \cosh\left( Ky\right) (1-\gar\partial_y^2)^{-1} \left[\sech\left( Ky\right) g\right]\right\|_{L^2}
	\leq& {}~ C \left\| (1-\gar\partial_y^2)^{-1} g\right\|_{L^2},\\
	\vspace{0.1cm}
\label{eq:sech_Opg_p}
	\left\| \sech(Ky)(1-\gar \partial_y^2)^{-1}\partial_y g \right\|_{L^2} 
	\leq&{}~ C \gar^{-1/2} \left\| \sech(Ky) g \right\|_{L^2},
	\end{align}
\begin{equation}\label{eq:sech_Opg_1pp}
	\left\| \sech(Ky)(1-\gar \partial_y^2)^{-1}(1-\partial_y^2)g \right\|_{L^2} \leq {}~ C \gar^{-1} \| \sech(Ky) g \|_{L^2}.
	\end{equation}
\end{lem}
For future use we shall also need the following classical estimate.
\begin{cor}
There exist $\gar_1>0$ and $C>0$ such that, for any $\gar\in (0,\gar_1)$, $0<K\leq 1$ and $g\in L^2$, we have
\begin{equation}\label{eq:cosh_X_x}
\begin{aligned}
	\left\| \cosh\left( Ky\right) (1-\gar\partial_y^2)^{-1} \partial_y \left[\sech\left( Ky\right) g\right]\right\|_{L^2}
	\leq& {}~ C\gar^{-1/2} \left\|  g\right\|_{L^2},\\
\end{aligned}
\end{equation}
\end{cor}
\begin{proof}
Notice that for $\phi=\cosh(Ky)$, we have
\[
\left\| \phi^{-1} (1-\gar\partial_y^2)^{-1} \partial_y \left[\phi g\right]\right\|_{L^2}=\left\| \phi^{-1} (1-\gar\partial_y^2)^{-1} \phi \phi^{-1}\partial_y \left[\phi g\right]\right\|_{L^2}.
\]
Therefore, using \eqref{eq:cosh_kink} and $\phi'/\phi=-\tanh(y)$, one gets
\[
\begin{aligned}
\left\| \phi^{-1} (1-\gar\partial_y^2)^{-1} \partial_y \left[\phi g\right]\right\|_{L^2}
	\leq&~{}~ C \left\|  (1-\gar\partial_y^2)^{-1}  \phi^{-1} \partial_y \left[\phi g\right]\right\|_{L^2}
	\\
	=&~{}C \left\|  (1-\gar\partial_y^2)^{-1}   \left[ \phi^{-1} \phi' g+\partial_y g\right]\right\|_{L^2}
	\\
	\lesssim &~{}C \gar^{-1/2}\left\|  g\right\|_{L^2}+\left\|  (1-\gar\partial_y^2)^{-1}   \left[ \phi^{-1} \phi' g\right]\right\|_{L^2}
	\\
	\lesssim &~{}C \gar^{-1/2}\left\|  g\right\|_{L^2}.
\end{aligned}
\]
The proof of \eqref{eq:cosh_X_x} is complete.
\end{proof}

\subsection{Technical identities related to a linear operator}
Recall that $L=-\partial_{x}^{2} +V_0$, with $V_0=1+R_c$. The next lemma will be useful on the first computations related to virials identities, which allows us to prove the asymptotic stability of the solitary wave.

\begin{lem}[\cite{MaMu}]
Let $\varphi$ be a smooth bounded function with bounded derivatives, and $(f,g)\in H^1(\R)\times  H^{1}(\R)$. The following identities hold
\begin{align}
\Jap{ \vA L(f)}{g}=&~{} \int  \vA [\partial_x f \partial_x g+V_0 fg]+\Jap{ \vA' \partial_x f}{g}, \nonumber \\
\Jap{ \vA \partial_x L(f)}{f}=&~{} -\frac12  \int \vA' [ 3 (\partial_x f)^2 +V_0 f^2 ]+\frac12 \int  \vA V_0'  f^2+\frac12 \int  \vA''' f^2,\label{eq:PL}
\end{align}
and
\begin{align}
\Jap{ \vA  L(\partial_x f)}{f}=& -\frac12  \int \vA' [ 3 (\partial_x f)^2 +V_0 f^2 ]-\frac12 \int  \vA V_0'  f^2+\frac12 \int  \vA''' f^2, \label{eq:LP}\\
\Jap{ \vA \partial_x  L(\partial_x f)}{f}=&-\int \vA [(\partial_x^2 f)^2 +V_0 (\partial_x f)^2]+2 \int \varphi'' (\partial_x f)^2  \nonumber \\ 
&+\frac12  \int\varphi''  V_0 f^2 +\frac12 \int  \vA' V_0'  f^2-\frac12 \int \varphi^{(4)} f^2.\nonumber
\end{align}
\end{lem}

\section{Numerical verification of results in Section~\ref{Sec:6}}\label{Sec:NumApp}

Given the complexity of the KBK solitary wave, and its uneven behavior for different speeds $c$, a transversal rigorous spectral method validated for a broad range of parameters $c$ is still unknown. Indeed, several steps in the proofs of Lemmas~\ref{lem:yL} and~\ref{lemy2p2} reduce to either quickly checked pointwise inequalities, or to more involved positivity of integrals and computation of eigenvalues for the explicit but unusually complex profiles $Q_{c,0},R_{c,0},\Lambda Q_{c,0},\widetilde Q_{c,0},\widehat Q_{c,0}$ and the spectrum of $\widetilde{\mathcal L}_0$. These quantities have no closed form (meaning that there is no known explicit representation), but the integrands decay exponentially, so they are well approximated numerically.

\subsection{Pointwise nonnegativity verification} We first verify the use of certain inequalities for $\widetilde{\mathcal L}_0$.

\medskip

\noindent
\emph{Lower bound \texorpdfstring{\eqref{operator}}{(4.15)} for \texorpdfstring{$c\in(-1,0]$}{c in (-1,0]}}. We verify the pointwise inequality
\[
(zR_{c,0}(z))'-\tfrac13(1-c^2)(zQ_{c,0}'(z))^2 \;\geq\; -\tfrac{7}{2(1-c)\lambda^2}\sech^2(z/\lambda),\quad \lambda=1.3,
\]
on a uniform grid $c\in[-0.999,0] \times\, z\in[-30,30]$, with 270 nodes in $c$, concentrated toward $c=-1$, and 12001 nodes in $z$. The global minimum margin is $\approx 7.5\times 10^{-20}$, attained near $c\sim -1$ where both sides vanish exponentially. The central margin, restricted to $|z|\leq 10$, is $\approx 9.4\times 10^{-7}>0$. The inequality is therefore verified for the entire range $c\in(-1,0]$.

\medskip

\noindent
\emph{Lower bound for \texorpdfstring{$c\in(0,5/6)$}{c in (0, 5/6)}}.
We verify the pointwise inequality
\[
(zR_{c,0}(z))'-\tfrac13(1-c^2)(zQ_{c,0}'(z))^2 \;\geq\; -\frac{1}{(1-c)}\left(\frac{\sech^2(z/\lambda_1)}{\lambda_1^2}+ \frac{6\sech^2(z/\lambda_2)}{\lambda_2^2}\right),
\]
with $\lambda_1=7/10$, $\lambda_2=5$, on a grid $c\in[10^{-3},\,5/6-10^{-4}] \times\,z\in[-30,30]$, with 350 nodes in $c$ and 12001 nodes in $z$. The global minimum margin is $\approx 6\times 10^{-6}$, the central region minimum $\approx 1.7\times 10^{-2}>0$.

\subsection{Smallest eigenvalue of the operator \texorpdfstring{$\mathcal M(c)$}{M(c)} for \texorpdfstring{$c\in(0,0.95]$}{c in (0, 0.95]}}

Here we proceed by using two alternative numerical methods. 

\medskip

\noindent
\emph{Direct method (in the $y$-variable).} For each $c$ in the proposed range we build a $2n\times 2n$ matrix discretizing $\langle\bd{\widetilde L}\bd{\widetilde v},\bd{\widetilde v}\rangle$ on a uniform grid in the $y$ variable. The considered operator is block-diagonal, in the sense that it is the identity for $\widehat\et_1$, and it is a finite-difference for $\widetilde{\mathcal L}_c\,\upsilon_2$.  We then discretized the constraint vectors $\bd{\widetilde T}_c,\bd{\widetilde D}_c$, project them onto the orthogonal complement of their span by the classical SVD method, and compute the smallest eigenvalue of the projected matrix.

\medskip

\noindent
\emph{Reduced method (in the $z$-variable).} In this case we numerically build the matrix operator \eqref{Mc-operator}
\[
\mathcal M(c)=3(1-c^2)\widetilde{\mathcal L}_0 + \mathcal I_1(c)^{-1}\widetilde Q_{c,0}  \Jap{\widetilde Q_{c,0}}{\cdot~{}}+\mathcal I_2(c)^{-1}\widehat Q_{c,0}  \Jap{\widehat Q_{c,0}}{\cdot}
\]
on a uniform $z$-grid (finite-difference $\widetilde{\mathcal L}_0$, plus two outer products), and compute its smallest eigenvalue. By parity, we also restrict to even / odd subspaces and report $\lambda_{\min}^{e,o}(c)$ separately.

\medskip

In order to ensure the highest possible certainty, we run the two previous methods by independent codes. We report that the two routes agree to discretization accuracy and confirm the picture summarized below (Table~\ref{table:11}). First of all, we discretize $\widetilde{\mathcal L}_0$ in \eqref{L000} by second-order finite differences on a uniform grid of the form $[-z_{\max},z_{\max}]$ and compute the lowest eigenvalues of the resulting symmetric tridiagonal matrix; the pointwise inequalities are checked on uniform grids in the parameters $(c,z)$. 

\begin{table}[h]
\begin{center}
\renewcommand{\arraystretch}{1.05}
\begin{tabular}{c|c|c|c|c|c}
$c$ & \#\,neg.\ ($\#e,\#o$) & $\mu_e$ & $\lambda_{\min}^e(c)$ & $\mu_o$ & $\lambda_{\min}^o(c)$ \\
\hline
$0.00$ & $1$ ($1,0$) & $-0.163$ & $+0.914$ & --- & $+1.08$ \\
$0.10$ & $1$ ($1,0$) & $-0.196$ & $+0.753$ & --- & $+1.05$ \\
$0.30$ & $1$ ($1,0$) & $-0.292$ & $+0.304$ & --- & $+0.928$ \\
$0.40$ & $1$ ($1,0$) & $-0.367$ & $+3.69\!\times\!10^{-2}$ & --- & $+0.820$ \\
$\mathbf{0.41327}$ & $1$ ($1,0$) & $-0.378$ & $\boldsymbol{\approx 0}$ (bisection) & --- & $+0.804$ \\
$0.42$ & $1$ ($1,0$) & $-0.384$ & $-1.90\!\times\!10^{-2}$ & --- & $+0.795$ \\
$0.45$ & $1$ ($1,0$) & $-0.410$ & $-0.104$ & --- & $+0.755$ \\
$0.50$ & $1$ ($1,0$) & $-0.460$ & $-0.249$ & --- & $+0.681$ \\
$0.6589$ & $1$ ($1,0$) & $-0.731$ & $-0.725$ & --- & $+0.403$ \\
$0.847$ & $2$ ($1,1$) & $-1.65$ & $\approx -1.0$ & $\approx 0$ & $+0.05$ \\
$0.906$ & $3$ ($2,1$) & $-3.43$ & $\approx -1.6$ & $-0.307$ & $\approx 0$  \\ 
\hline
\hline 
\end{tabular}
\end{center}
\vspace{0.1cm}
\caption{Numerical spectral information of the operators $\widetilde{\mathcal L}_0$ and $\mathcal M(c)$, for a list of different speeds, obtained by methods placed in the $y$ and $z$ variables, as explained above. For brevity, $\mu_e$ (resp.\ $\mu_o$) denotes the smallest even (resp.\ odd) negative eigenvalue of $\widetilde{\mathcal L}_0$ when present, and $\lambda_{\min}^{e,o}(c)$ the smallest eigenvalue of $\mathcal M_{e,o}(c)$.}
\label{table:11}
\end{table}

From Table~\ref{table:11} we mention that a bisection of $\lambda_{\min}^e$ on $[0.40,0.42]$ yields the critical value
\[
c^{\ast\ast} \;=\; 0.41327\pm 5\!\times\!10^{-5},
\]
which identifies as the unique numerical root of $\lambda_{\min}^e(c)=0$ in this interval. For $c\in(0,c^{\ast\ast})$ both $\lambda_{\min}^e(c)>0$ and $\lambda_{\min}^o(c)>0$, so $\mathcal M(c)\geq 0$ on $L^2(\R)$ and the equivalence \eqref{chequeo2-sharp} establishes the non-negativity of $\langle\bd{\widetilde L}\bd{\widetilde v},\bd{\widetilde v}\rangle$ on the orthogonality \eqref{ortho_final}.  Additionally, we identify two thresholds at which additional negative eigenvalues of $\widetilde{\mathcal L}_0$ appear. These are the speeds
\[
c_{2,\rm neg} \;\approx\; 0.847,\qquad c_{3,\rm neg} \;\approx\; 0.906,
\]
in the odd and even sectors, respectively. These are different to the obstruction present at the speed $c^{\ast\ast}$, which is way smaller. Therefore, we do not consider these obstructions here, but they need to be informed in case of further works at higher speeds. Additionally, but not in Table~\ref{table:11}, $\Lz$ acquires an \emph{odd} eigenvalue below $1/3$ (but $>0$) at $c\approx0.2805$ and a \emph{second even eigenvalue} below $1/3$ (but $>0$) at $c\approx0.4447$, i.e.\ at distance $0.03$ from $c^{**}$. 

\section{Numerical spectrum of the operators at the solitary wave}\label{Sec:InternalModes}

 This appendix collects a complete numerical description of the spectrum of every operator that appears in the analysis of the KBK solitary wave. Four operators are studied:
\begin{enumerate}
\item[$\bullet$] $\bd{L}=\bd{L}_c$, the natural self-adjoint matricial operator at $\bd{Q}_c$, arising from the second variation of $H-cP$, see \eqref{eq:LL};
\item[$\bullet$] $\mathcal A_c := -\partial_y\,\bd{L}_c$, the (non self-adjoint) generator of the linearized flow;
\item[$\bullet$] $\widetilde{\mathcal L}_c$ and its rescaled version $\widetilde{\mathcal L}_0$, the twisted scalar operator obtained from the virial identity in Section~\ref{Sec:6};
\item[$\bullet$] Finally, 
\[
\mathcal M(c) = 3(1-c^2)\,\widetilde{\mathcal L}_0 + \mathcal I_1^{-1}\widetilde Q_{c,0}  \Jap{\widetilde Q_{c,0}}{\cdot~{}} + \mathcal I_2^{-1}\widehat Q_{c,0}  \Jap{\widehat Q_{c,0}}{\cdot},
\]
the reduced operator of rank-2 whose positivity is equivalent to the coercivity in Lemma~\ref{lemy2p2} (see \eqref{Mc-operator}).
\end{enumerate}

\subsection{The operator \texorpdfstring{$\bd{L}_c$}{L\_c}}\label{Subsec:Lc} 
\begin{figure}[h]
\centering
\includegraphics[width=0.9\textwidth]{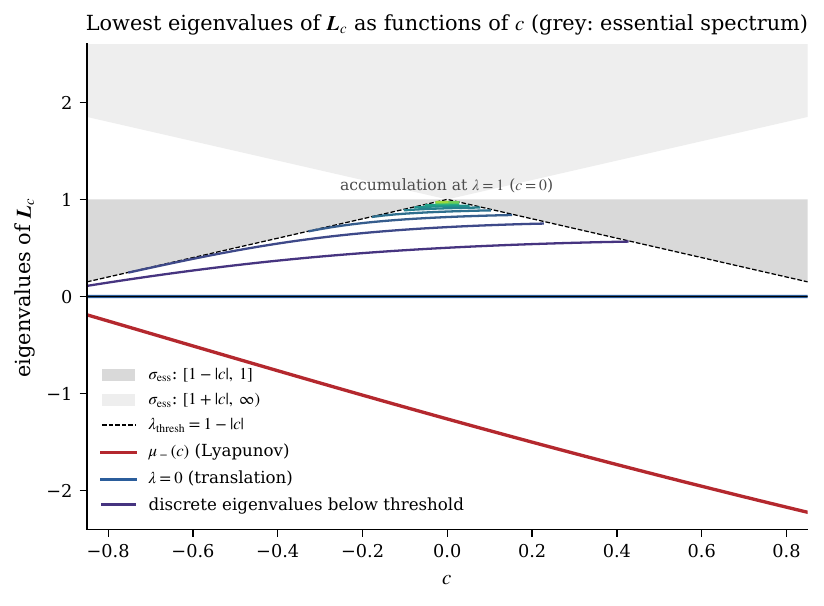}
\caption{Computed numerical representation of the smallest ten eigenvalues of $\bd{L}_c$ as continuous functions of the solitary wave speed $c\in[-0.85, 0.85]$. The two grey bands depict the essential spectrum \eqref{Lc-ess}. These are the lower branch $[1-|c|, 1)$ and the upper branch $[1+|c|,\infty)$. The red curve is the unique negative eigenvalue $\mu_-(c)$ (a.k.a. the Lyapunov negative direction). The blue curve at $0$ represents the translation zero mode present for all speeds $c\in(-1,1)$. The upper curves are the internal mode trajectories, which emerge from the lower essential threshold cone $\lambda_{\rm thresh}=1-|c|$ (represented in dashed black) and accumulate at $c=0$ ($\lambda=1$). Numerically, we quantify as many as eight internal modes lying below threshold. Mathematically, we know the existence of infinitely many eigenvalues (Lemma~\ref{C1}). As $c$ increases, the internal modes are re-absorbed into the essential band and the discrete spectrum reduces to $\{\mu_-, 0\}$ for $|c|\geq 0.5$. Notice that speeds above 0.85 and below -0.85 require finer numerical analysis, in view of \cite{DGM}.}
\label{fig:Lc-trajectories}
\end{figure}

Differentiating twice the conserved functional $H-cP$ at $\bd{Q}_c=(R_c, Q_c)$ (see Lemma~\ref{lem_2p1}\,(iii)), one obtains the natural matrix operator on $L^2(\R)\times L^2(\R)$,
\be\label{Lc-def}
\ba
& \bd{L}_c = \begin{pmatrix} 1 && Q_c-c \\ Q_c-c & & -\partial_y^2 + 1 + R_c\end{pmatrix},\\
& \langle \bd{L}_c\bd{v},\bd{v}\rangle = \int u_1\mathcal Lu_1 + \int(\eta_1 + (Q_c-c)u_1)^2,
\ea
\ee
where $\mathcal L=-\partial_y^2 + 1-c^2 + 3R_c$ and the second display is the quadratic form identity in \eqref{caliL}. Notice that \eqref{Lc-def} is nothing but \eqref{eq:LL}. The operator $\bd{L}_c$ is self-adjoint with domain $L^2\times H^2$ and bounded below. As $|y|\to\infty$ the profiles $Q_c, R_c$ decay exponentially, and $\bd{L}_c$ converges to the constant-coefficient operator
\[
\bd{L}_\infty = \begin{pmatrix} 1 && -c\\ -c & & -\partial_y^2 + 1\end{pmatrix}.
\]
Fourier-diagonalizing $\bd{L}_\infty$ yields the two branches
\be\label{lpm}
\lambda_\pm(\xi) \;=\; \tfrac12\!\left(2 + \xi^2 \pm \sqrt{\xi^4 + 4c^2}\right),\qquad \xi\in\R.
\ee
The lower branch $\lambda_-(\xi)$ is monotonically increasing in $\xi^2$ (its derivative, given by the expression $(1-\xi^2/\sqrt{\xi^4+4c^2})/2$, is strictly positive for $\xi\neq 0$), with $\lambda_-(0) = 1-|c|$ and $\lambda_-(\xi)\to 1^{-}$ as $|\xi|\to\infty$. The upper branch is bounded below by $1+|c|$ and unbounded above. Consequently
\be\label{Lc-ess}
\sigma_{\rm ess}(\bd{L}_c) = [1-|c|,\, 1) \cup [1+|c|,\, \infty),
\qquad \lambda_{\rm thresh}(c) := 1-|c|.
\ee
The two essential branches and the spectral gap $(1, 1+|c|)$ are shown as grey bands in Figure~\ref{fig:Lc-trajectories}.  

Two exact algebraic identities encode the action of the translation and scaling symmetries:
\be\label{Lc-symmetries}
\bd{L}_c\,(R_c',\,Q_c')^T \;=\; (0,\,0)^T,\qquad \bd{L}_c\,\Lambda \bd{Q}_c \;=\; (Q_c,\,R_c)^T,
\ee
where $\Lambda\bd{Q}_c = (\Lambda R_c,\,\Lambda Q_c) = \partial_c\bd{Q}_c$. 

\subsection{Explicit computation in the case $c=0$} We start out with the case $c=0$:

\begin{lem}\label{C1}
Assume $c=0$, $Q=2\sech y$, $R=-2\sech^2y$, and
\[
\bL_0=\begin{pmatrix}1&Q\\Q&-\partial_y^2+1+R\end{pmatrix}.
\]
Then $\bL_0$ has infinitely many eigenvalues accumulating at 1.
\end{lem}

\begin{proof}
 If $\bL_0\Psi=\lambda\Psi$ with $\lambda\ne1$, then $\Psi_1=Q\Psi_2/(\lambda-1)$ and
\[
\Big(-\partial_y^2+(1-\lambda)-\big(2+\tfrac{4}{1-\lambda}\big)\sech^2y\Big)\Psi_2=0 ,
\]
a P\"oschl--Teller problem with $b(\lambda)=2+4/(1-\lambda)$. With $s:=\sqrt{1-\lambda}$ and $m_1(b)=\tfrac12(-1+\sqrt{1+4b})$, there is an $L^2$ solution if and only if $m_1-k=s$ for some integer $k\ge0$ with $k<m_1$, i.e.
\[
4s^4+4(2k+1)s^3+\big((2k+1)^2-9\big)s^2-16=0,\qquad \lambda_k=1-s_k^2 .
\]
The first roots are $k=0$: $s=1.50436$, $\lambda=-1.26311$ (namely, the negative Lyapunov direction $\mu_-$ of Table~1); and $k=1$: $s=1$, $\lambda=0$ (the translation mode). Notice that the  sequence is infinite, since $s_k\sim 2/k$ and $\lambda_k\to1^-$. Consequently, the discrete spectrum of $\bL_0$ accumulates at the essential threshold $1$ because the effective potential blows up as $\lambda\to1$. 
\end{proof}

\subsection{General case}
Below $\lambda_{\rm thresh}(c)$ \eqref{Lc-ess}, $c\neq 0$, computing the discrete spectrum seems not possible anymore and the operator $\bd{L}_c$ exhibits a non-trivial discrete spectrum that we numerically identified by two independent tests.
\begin{itemize}
\item \emph{Grid-refinement.} Numerical eigenvalues that stabilize to an error better than $10^{-5}$ across the set of increasing refinements on the number of points $n$ and the domain size $Y$
\[
(n,Y)\in\{(601,20), (801,20), (1001,25), (1201,30)\}
\]
 are considered ``genuine''. Those that drift toward $\lambda_{\rm thresh}=1-|c|$ are considered artificial radiation modes discretized by the finite grid.
\item \emph{Eigenfunction localization.} The width $\sigma$ of the $L^2$-density (assuming unit norm) of an eigenvector serves as a useful localization diagnostic. We assume that $\sigma<3$ corresponds to a true localized bound state, while $\sigma>8$ to a continuum sample on $[-Y,Y]$ (discarded).
\end{itemize}

\begin{figure}[h]
\centering
\includegraphics[width=1\textwidth]{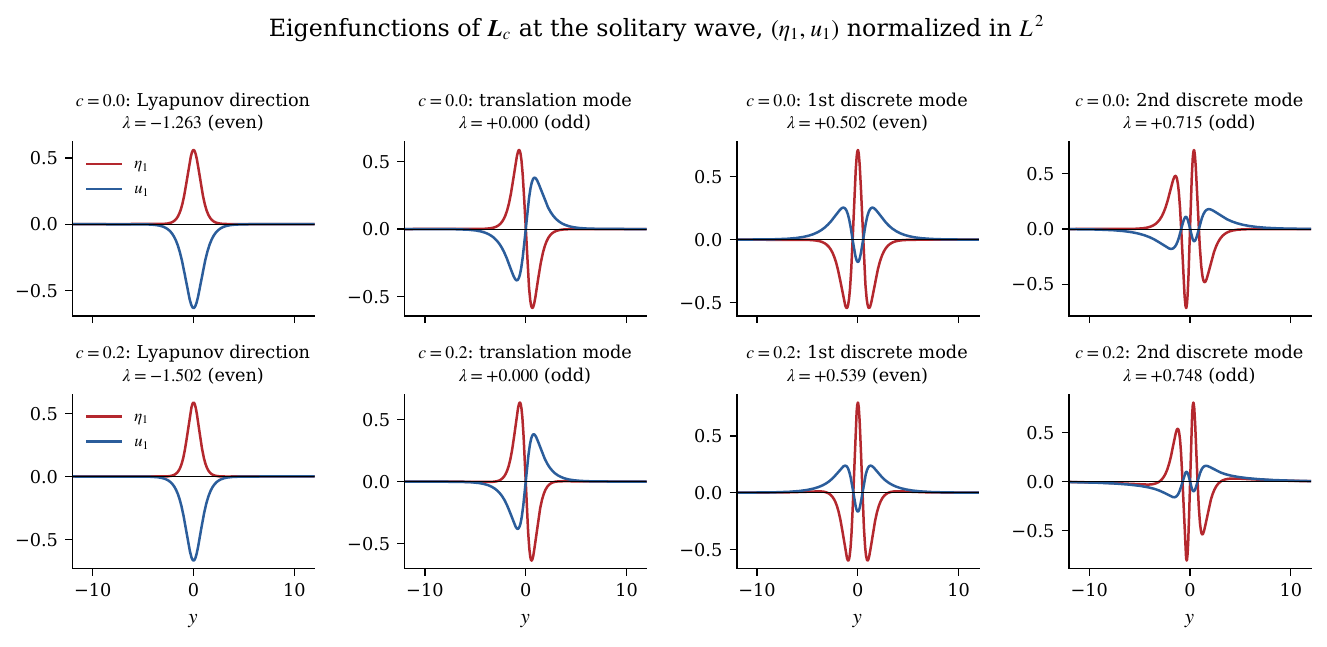}
\caption{Sample eigenfunctions of $\bd{L}_c$ at $c=0$ (top row) and $c=0.2$ (bottom row), shown as the pair $(\eta_1, u_1)$ on $y\in[-12,12]$. Columns from left to right: the Lyapunov direction ($\mu_-$, even), the translation zero mode ($\lambda=0$, odd), and the first two internal modes. All discrete eigenfunctions decay exponentially (the $L^2$-density width is $\sigma\sim 1$ throughout). The parity alternates between consecutive modes, in line with a Sturm--Liouville--type picture for matricial Schr\"odinger operators.}
\label{fig:Lc-eigenfuncs}
\end{figure}

Under these settings, Table~\ref{table:Lc-internal-modes} summarizes the picture at $Y=25$, $n=801$. In Fig.~\ref{fig:Lc-eigenfuncs} we present a series of numerically computed eigenfunctions. 

\begin{table}[h]
\renewcommand{\arraystretch}{1.05}
\centering
\begin{tabular}{c|c|c|p{0.4\textwidth}}
$c$ & $\lambda_{\rm thresh}$ & $\mu_-$ & Internal modes \\
speed & $=1-|c|$ & (Lyapunov) &  in $(0, 1-|c|)$ \\
\hline
$-0.80$ & $0.20$ & $-0.254$ & (none) \\
$-0.50$ & $0.50$ & $-0.639$ & $+0.321$ ($\sigma=2.6$) \\
$-0.30$ & $0.70$ & $-0.893$ & $+0.410$, $+0.605$ \\
$\phantom{-}0.00$ & $1.00$ & $-1.263$ & $+0.501$, $+0.714$, $+0.818$, $+0.874\ldots$ \\  
$+0.10$ & $0.90$ & $-1.384$ & $+0.522$, $+0.734$, $+0.833$, $+0.886$ \\
$+0.20$ & $0.80$ & $-1.502$ & $+0.539$, $+0.748$ \\
$+0.30$ & $0.70$ & $-1.619$ & $+0.552$ \\
$+0.40$ & $0.60$ & $-1.734$ & $+0.562$ \\
$+0.50$ & $0.50$ & $-1.846$ & (none) \\
$+0.65$ & $0.35$ & $-2.012$ & (none) \\
$+0.80$ & $0.20$ & $-2.173$ & (none) \\
\hline
\hline 
\end{tabular}
\vspace{0.1cm}
\caption{Discrete spectrum of $\bd{L}_c$ below the essential threshold $\lambda_{\rm thresh}=1-|c|$. For every $c\in(-1,1)$ there is a unique negative eigenvalue $\mu_-(c)$ (Lyapunov direction), a translation zero mode $\lambda=0$ (omitted from the table), and a variable number of internal modes that decreases monotonically with $|c|$ and vanishes for $|c|\geq 0.5$ approximately.}
\label{table:Lc-internal-modes}
\end{table}

The presence of many ``internal modes'' (or discrete eigenvalues of the Hessian operator) of $\bd{L}_c$ near $c=0$ is a non-trivial spectral feature that is absent from the asymptotically free linearization. Although KBK is completely integrable and the linear semigroup of $\mathcal A_c$ remains spectrally stable (see Subsection~\ref{Subsec:Ac}), ``internal modes'' are classical obstructions to asymptotic stability in non-integrable settings, as in the $\phi^4$ kink \cite{KMM2017,KMM,KMMV20}. In the present case they have no influence since $\mathcal A_c$ remains spectrally stable for an important set of speeds $c$.

\subsection{The dynamical operator \texorpdfstring{$\mathcal A_c=-\partial_y\,\bd{L}_c$}{A\_c}}\label{Subsec:Ac}
The linearized KBK system around $\bd{Q}_c$ in the moving frame, and after subtracting all the modulation terms, reduces to linear system $\partial_t\bd{v} = \mathcal A_c\bd{v}$ with
\[
\mathcal A_c = -\partial_y J\bd{L}_c\quad\text{on}\ L^2(\R)\times L^2(\R).
\]
The spectrum of $\mathcal A_c$ is generated by the eigenvalue equation $\mathcal A_c \bd{v} = \lambda \bd{v}$. $\mathcal A_c$ is formally $\bd{L}_c$-skew-symmetric. There is a natural limiting operator $\mathcal A_\infty$ associated with $\mathcal A_c$ and obtained by approaching spatial infinity. Fourier-diagonalizing $\mathcal A_\infty$ at $|y|\to\infty$ gives the purely imaginary continuum 
\[
\sigma_{\rm ess}(\mathcal A_c) = \{-i\xi\,  (-c \pm \sqrt{1+\xi^2}) \,:\,\xi\in\R\}.
\]
For each $\xi$, the corresponding eigenvalue is purely imaginary and the union of the two branches forms two curves in $i\R$ passing through the origin.

\medskip

\begin{figure}[h]
\centering
\includegraphics[width=1\textwidth]{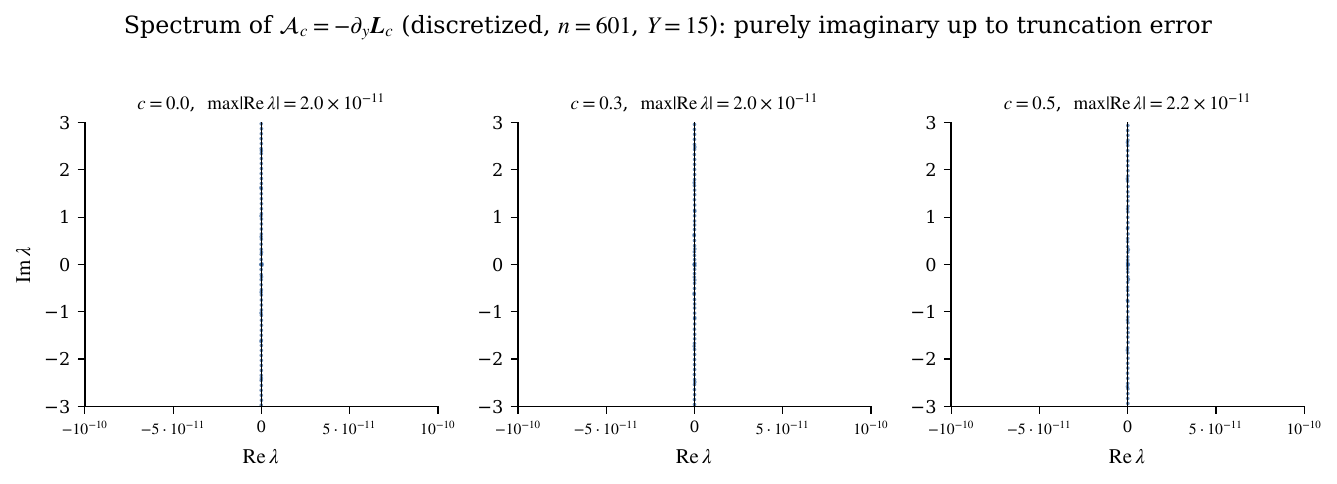}
\caption{Spectrum of $\mathcal A_c = -\partial_y\,\bd{L}_c$ in the complex plane, computed by direct diagonalization of the discretized operator, for $c\in\{0,\,0.3,\,0.5\}$. The largest observed $|\mathrm{Re}(\lambda)|$ is shown in each panel. The dense imaginary axis is the discretized radiation continuum.}
\label{fig:Lc-dynamical}
\end{figure}

Now we provide a numerical description of the spectrum associated to $\mathcal A_c$. Numerical diagonalization of the discretized $\mathcal A_c$ at $c\in\{0,\,0.3,\,0.5\}$ on grids of size $n=401$, $Y=15$ yields
\[
\max_{\lambda\in\sigma(\mathcal A_c)}|\mathrm{Re}(\lambda)| \;\sim\; 10^{-11}, 
\]
providing strong numerical evidence that $\sigma(\mathcal A_c)\subset i\R$ at every tested $c$. Within this regime, the KBK solitary wave is therefore spectrally stable in the linearized flow, with no exponentially growing perturbations. Figure~\ref{fig:Lc-dynamical} shows the resulting numerical analysis, which lie along the imaginary axis to numerical precision.

The translation symmetry implies $\mathcal A_c(\partial_y\bd{Q}_c)=0$, so $\lambda=0$ is an eigenvalue. The scaling identity \eqref{Lc-symmetries} gives
\[
\mathcal A_c \Lambda\bd{Q}_c = -\partial_y\,(R_c,Q_c)^T = -\mathbf{T}_c.
\]
Direct numerical diagonalization of the discretized $\mathcal A_c$ produces a dense imaginary cluster that includes both the radiation continuum and any (a~priori embedded) discrete eigenvalues. To separate these rigorously, we construct the Evans function $E(\lambda)$ for $\mathcal A_c$ by recasting the linearized eigenvalue problem $\mathcal A_c \bd v = \lambda \bd v$ as a first-order $4\times 4$ system in $y$, and computing the Wronskian at $y=0$ of the two-dimensional subspaces that decay at $\pm\infty$. The Evans function is analytic on the resolvent set $\mathbb C\setminus i\R$ and its zeros there correspond to discrete eigenvalues of $\mathcal A_c$.

Two independent tests using this Evans function yield:
\begin{enumerate}
\item[(i)] \emph{No instability.} A scan of $|E(\sigma+i\omega)|$ on $\sigma\in[0.05,1]$, $\omega\in[0,2]$, at every tested $c\in\{0, 0.3, 0.5, 0.7\}$, shows $|E(\lambda)|>5\times 10^{-2}$ uniformly on the right half plane. There are no zeros of the Evans function in $\{\mathrm{Re}\,\lambda>0\}$, confirming the spectral stability of $\mathcal A_c$.
\item[(ii)] \emph{No embedded eigenvalues.} For each tested speed $c\in\{0,0.3,0.5\}$ and $\omega\in\{0.5,1.0,1.5,2.0\}$, the limit $\lim_{\sigma\to 0^+}|E(\sigma+i\omega)|$ converges to a strictly positive value of order $10^{-1}$, monotonically and rapidly (e.g.\ for $c=0.5$, $\omega=0.5$, $|E|$ at $\sigma=0.5,0.2,0.1,0.05,0.02,0.01,0.005$ takes the successive values $0.14,0.091,0.081$, $0.078,0.076,0.076,0.076$). This rules out embedded eigenvalues of $\mathcal A_c$ on the imaginary axis.
\end{enumerate}

Combining the two tests with the direct diagonalization result $\max|\mathrm{Re}(\lambda)|\sim 10^{-11}$ from Figure~\ref{fig:Lc-dynamical}, the point spectrum of $\mathcal A_c$ reduces to $\{0\}$ for every $c\in(-1,1)$ tested: only the rank-$2$ Jordan block at $\lambda=0$ generated by the translation and scaling symmetries survives. Then, the KBK solitary wave seems to admit no discrete dynamical internal modes, in agreement with the integrability of the underlying system.

\begin{figure}[h]
\centering
\includegraphics[width=0.85\textwidth]{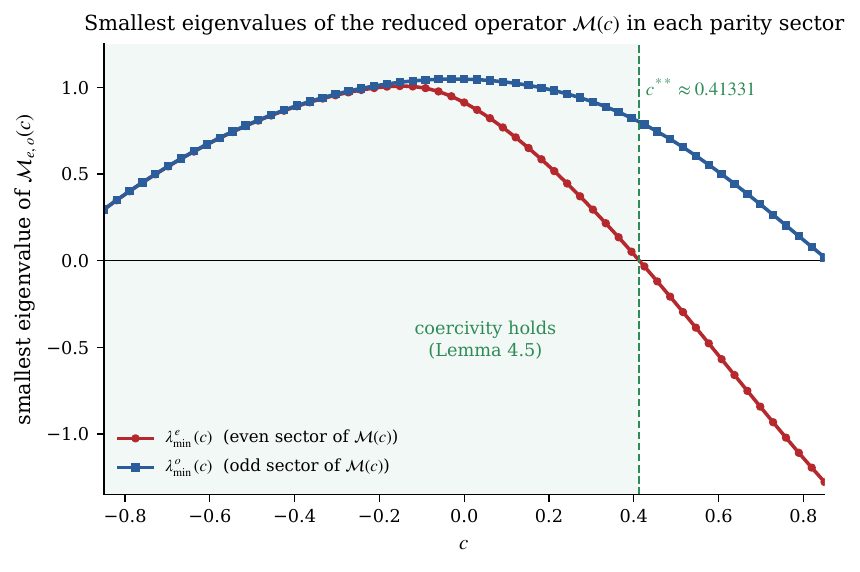}
\caption{Smallest eigenvalues $\lambda_{\min}^{e}(c)$ (red, even sector) and $\lambda_{\min}^{o}(c)$ (blue, odd sector) of the rank-2 reduced operator $\mathcal M(c)$ as functions of $c\in[-0.85, 0.85]$. The odd sector is uniformly positive; the even sector crosses zero at $c=c^{\ast\ast}\approx 0.41$ (green dashed), which is the sharp coercivity threshold of Lemma~\ref{lemy2p2}. 
}
\label{fig:Mc-smallest}
\end{figure}

Section~\ref{Sec:6} and Appendix~\ref{Sec:NumApp} presented a detailed analysis of two further operators, derived from $\bd{L}_c$ by the virial change of variables of Section~\ref{Sec:6}: the twisted scalar operator $\widetilde{\mathcal L}_c$ defined in \eqref{eq:yL} and its rescaled form $\widetilde{\mathcal L}_0$ in \eqref{L000}, together with the rank-2 perturbation $\mathcal M(c)$ in \eqref{Mc-operator}. We briefly summarize the spectral picture for $\mathcal M(c)$ in Figure~\ref{fig:Mc-smallest}, which makes clear the coercivity threshold $c^{\ast\ast}\approx 0.41$. In addition, the root of $S(c):=1+\mathcal I_1^{-1}\big\langle(3(1-c^2)\Lz)^{-1}\Qt,\Qt\big\rangle_{\rm even}$ is at $c\approx 0.41$ (coinciding with $c^{**}$, and confirming the equivalence \eqref{Mc-operator}). We also confirm that the first odd eigenvalue of $\Lz$ below $1/3$ is at $c\approx 0.28$. The second even eigenvalue below $1/3$ is at $c\approx 0.44$. 

\subsection*{Acknowledgments} 
Ch. Ma. would like to thank the CMM and DIM at University of Chile, for their support and hospitality during research stays while this work was written. Cl. Mu. would like to thank supports by Prof. Sebastian Herr and U. Bielefeld in Germany, IMAG-BIRS and Departamento de Matem\'atica Aplicada in Granada Spain, and DIM UdeC in Concepci\'on, Chile, where part of this work was written.
This result was also presented in the SIAM Nonlinear Waves conference held in Montreal in May 2026. Support from SIAM is greatly acknowledged. We also thank Jean-Claude Saut for many enlightening discussions on Boussinesq models.

\subsection*{AI statement} AI methods were used to polish some parts of the text and to provide improved numerical codes for Appendix~\ref{Sec:NumApp} and \ref{Sec:InternalModes}. The authors verified these codes and take full responsibility of the written statements.

\subsection*{Author contributions statement}
Both authors prepared the manuscript in joint collaboration, including mathematics, texting, proofreading, final modifications and reviewing.

\subsection*{Data availability statement}
This research has produced data outside the submitted manuscript file. These data are numerical codes available upon request. 

\subsection*{Competing Interests declaration}
The authors declare that no competing interests are associated to this work.

\end{document}